\documentclass[a4paper, reqno, 10pt]{amsart}
\usepackage{amssymb}
\usepackage{bm}
\usepackage[centering]{geometry}
\usepackage{enumitem}
\usepackage{longtable}
\usepackage{multirow}
\usepackage{array}
\usepackage{graphics}

\usepackage[all]{xy}
\usepackage[svgnames]{xcolor}
\usepackage[colorlinks=true,linkcolor=SteelBlue,citecolor=SteelBlue, bookmarks=true]{hyperref}
\numberwithin{equation}{section}
\theoremstyle{definition}
\newtheorem{defn}{Definition}[section]
\newtheorem{rem}[defn]{Remark}
\newtheorem{irem}[defn]{Important Remark}

\newtheorem{condition}[defn]{Condition}
\theoremstyle{plain}
\newtheorem{cor}[defn]{Corollary}
\newtheorem{thm}[defn]{Theorem}
\newtheorem{thm*}{Theorem}
\newtheorem{lem}[defn]{Lemma}

\newtheorem{prop}[defn]{Proposition}
\newtheorem{defn-lem}[defn]{Definition-Lemma}

\newtheorem{defn-thm}[defn]{Definition-Theorem}

\title[weak classical model structures]{weak classical model structures \\ without weakly idempotent completeness}
\author[Shun-Jie Li, Rui-Xiao Geng] {Shun-Jie Li$^*$, Rui-Xiao Geng \\ \\  School of Mathematical Sciences \\
Shanghai Jiao Tong University,  \ Shanghai \ 200240, \ China }
\thanks{$^*$ Corresponding author}
\thanks{lishunjie$\symbol{64}$sjtu.edu.cn \ \ \ \ sjtu\_math\_grx$\symbol{64}$sjtu.edu.cn}

\begin{document}
\begin{abstract} \ We introduce weak classical model structure by replacing the axioms (M3) and (M4) in Quillen's original definition of classical model structures with the axioms (M3$'$) and (M4$'$). 
The Fundamental Theorem of Model Structure is extended to weak classical model structures.
The Additive Quotient Theorem $\mathrm{Ho}(\mathcal{A})\cong \frac{(\mathcal{C}\cap \mathcal{F})}{(\mathcal{C}\cap \mathcal{F}\cap \mathcal{W})}$ is extended to weak classical model structures on arbitrary additive categories.
Our main result generalizes the Nakaoka--Palu theorem \cite[Theorem~6.20]{NP}, by showing that the homotopy category of an exact weak classical model structure on an arbitrary extriangulated category is triangulated. 
On arbitrary extriangulated categories, the Hovey's Correspondence between exact weak classical model structures and Hovey $\mathrm{Ext}$-triples is established. 
On arbitrary extriangulated categories, we construct a weak classical model structure from one hereditary complete cotorsion pair with contravariantly finite core. 
Moreover, we show that any Frobenius extriangulated category admits a natural exact weak classical model structure, which is not classical model structure in general. This, together with our main result, provide a unified proof of Happel's theorem and Nakaoka--Palu theorem \cite[Theorem~6.20]{NP}.
All of these results do not assume the weakly idempotent complete condition on the categories.

\vskip5pt


\vskip5pt


\end{abstract}
\maketitle

% \tableofcontents
\vspace{-20pt} 
\section {\bf Introduction}
A (closed) model structure, introduced by D. Quillen \cite[I.5]{Q1}, on a category $\mathcal{M}$ is a triple of classes $(\mathrm{CoFib}, \mathrm{Fib}, \mathrm{Weq})$ satisfying the Lifting Axiom, the Factorization Axiom, the Retracts Axiom and the Two-out-of-Three Axiom, see Definition~\ref{defn_closed_model_structure}. 
Quillen's original definition of a model structure \cite[I.1]{Q1}, which we call a classical (or, not necessarily closed) model structure, does not require the full statement of the Retract Axiom, see Definition~\ref{defn_classical_model_structure}. 
In this paper, we introduce weak classical model structures (see Definition~\ref{defn_weakly_classical_model_structure}, Important Remark~\ref{rem_weakly_classical_model_structure}), which do not require cofibrations, trivial cofibrations to be closed under pushout or fibrations, trivial fibrations to be closed under pullback. This definition fits well with (not necessarily weakly idempotent complete) extriangulated categories introduced by Nakaoka--Palu \cite{NP}.

\vskip5pt

This paper includes three parts.

\vskip5pt

The first part is to study the homotopy category of weak classical model structures. We extend the Fundamental Theorem of Model Structure in \cite[I.1, Theorem~1]{Q1}, to weak classical model structures on pointed categories with finite coproducts and finite products. Moreover, we extend the Additive Quotient Theorem in \cite[Theorem~1.1]{LuZ}, which asserts that $\mathrm{Ho}(\mathcal{A})\cong (\mathcal{C}\cap \mathcal{F})/(\mathcal{C}\cap \mathcal{F}\cap \mathcal{W})$, to weak classical model structures on additive categories without assuming the weakly idempotent complete condition. 

\vskip5pt

The second part is to study exact weak classical model structures on extriangulated categories. 
We generalize the Hovey's Correspondence to arbitrary extriangulated categories as a one-to-one correspondence between exact weak classical model structures and Hovey $\mathrm{Ext}$-triples. 
As a corollary, we obtain Hovey's Correspondence on exact categories as a one-to-one correspondence between classical model structures and Hovey $\mathrm{Ext}$-triples, and this strengthens the result of Gillespie \cite[Theorem~A.2]{Gil}. 
Our main result shows that the homotopy category of exact weak classical model structures on extriangulated categories is triangulated, without assuming the weakly idempotent complete condition. This generalizes the result of \cite[Section~5, Section~6]{NP}.

\vskip5pt

The third part is to construct weak classical model structures from one hereditary complete cotorsion pair on extriangulated categories without assuming the weakly idempotent complete condition, which extends the result of \cite[Theorem~1.1]{HZZZ}.

\vskip5pt

As an application, we show that any Frobenius extriangulated category admits an exact weak classical model structure, and it is a closed model structure if and only if the Frobenius extriangulated category is weakly idempotent complete.

\subsection{\bf Classical model structures and homotopy categories} \ For a weak classical model structure $(\mathrm{CoFib}, \ \mathrm{Fib}, \ \mathrm{Weq})$ on a category $\mathcal{M}$,
Quillen's {\it homotopy category} $\mathrm{Ho}(\mathcal{M})$ is by definition the localization category $\mathcal{M}[\mathrm{Weq}^{-1}]$ of $\mathcal{M}$
with respect to the class $\mathrm{Weq}$ of weak equivalences. Denote by $\gamma: \mathcal{M}\longrightarrow \mathrm{Ho}(\mathcal{M})$ the localization functor. 

\vskip5pt

Quillen introduced the (left, right) homotopy relation on a pointed model category $\mathcal{M}$ (i.e., a pointed category $\mathcal{M}$ with finite projective and inductive limits). 
It is proved that the homotopy relation is an equivalence relation on $\mathcal{C}\cap \mathcal{F}$, and the quotient category $(\mathcal{C}\cap \mathcal{F})/_{\sim}$ is $\mathrm{Ho}(\mathcal{M})$ (up to isomorphism), see \cite[I.1, Theorem~1']{Q1}. 
J. M. Egger \cite{Egg} obtained $\mathrm{Ho}(\mathcal{M})=(\mathcal{C}\cap \mathcal{F})/_{\sim }$ for (closed) model structures on pointed category  $\mathcal{M}$ with finite coproducts and finite products. 
Using the method of Egger and carefully checking the original proof of Quillen \cite[I.1, Theorem~1']{Q1} and the proof of Hovey \cite[Theorem~1.2.10]{H1}, one obtains the following theorem.

\begin{thm*}[see Theorem~\ref{thm_FTOCMS}]\label{thm_intro_FTOCMS} \ Let $\mathcal{M}$ be a pointed category with finite coproducts and finite products, $(\mathrm{CoFib}, \mathrm{Fib}, \mathrm{Weq})$ a weak classical model structure on $\mathcal{M}$. Then the compositions of the embedding $\mathcal{C}\cap\mathcal{F}\hookrightarrow \mathcal{M}$ and the localization functor $\mathcal{M}\longrightarrow \mathrm{Ho}(\mathcal{M})$ induces an equivalence $\mathcal{C}\cap\mathcal{F}/_\sim \cong \mathrm{Ho}(\mathcal{M})$.
\end{thm*}

The following theorem is originally obtained by Lu and Zhang \cite[Theorem~1.1]{LuZ}. 
A different proof is given by Zhang and Zhang \cite[Corollary~5.5]{ZZ}.
We give a further proof to remove the weakly idempotent complete condition and extend it to weak classical model structures.

\begin{thm*}[see Corollary~\ref{cor_add_quotient_conjecture}]\label{thm_intro_Add_conj} \ Let $(\mathrm{CoFib}, \mathrm{Fib}, \mathrm{Weq})$ be a weak classical model structure on an additive category $\mathcal{A}$. 
Then the composition of the embedding $(C\cap \mathcal{F})\hookrightarrow \mathcal{A}$ and the localization functor $\mathcal{A}\longrightarrow \mathrm{Ho}(\mathcal{A})$ induces an equivalence
$\mathrm{Ho}(\mathcal{A})\cong(\mathcal{C}\cap \mathcal{F})/(\mathcal{C}\cap \mathcal{F}\cap \mathcal{W})$
of additive categories.
\end{thm*}

\subsection{\bf Exact classical model structures} \ Hovey \cite{H1} has proposed abelian model structures and discovered a one-to-one correspondence between abelian model structures
and Hovey triples.
Hovey's Correspondence has been extended to weakly idempotent complete exact categories by J. Gillespie \cite{G1}, and to triangulated categories with a proper class by X. Y. Yang \cite{Y}.
Nakaoka--Palu \cite{NP} have introduced extriangulated categories as a simultaneous generalization of exact categories and triangulated categories, and extended Hovey's Correspondence to weakly idempotent complete extriangulated categories as a bijective correspondence between exact (closed) model structures and Hovey triples.

\vskip5pt

As is noticed by J. Gillespie \cite[Remark~A.3]{Gil}, to develop the theory of abelian model categories, the full statement of the Retracts Axiom is rarely needed. Hence it is reasonable to develop the theory of exact weak classical model structures (see Definition~\ref{def:exact_model}).

\vskip5pt

First, we extend the Hovey's Correspondence to extriangulated categories without assuming the weakly idempotent complete condition. 
A triple $(\mathcal{C},\mathcal{F},\mathcal{W})$ of classes of objects in an extriangulated category $\mathcal{A}$ is a \emph{Hovey $\mathrm{Ext}$-triple} (see Definition~\ref{defn_Ext_pair}, \ref{defn_Hovey_Ext_triple}) if $(\mathcal{C}\cap\mathcal{W},\mathcal{F})$ and $(\mathcal{C},\mathcal{F}\cap\mathcal{W})$ are complete $\mathrm{Ext}$-pairs and $\mathcal{W}$ satisfies the two-out-of-three property for $\mathbb{E}$-triangles. 

\begin{thm*}[see Theorem~\ref{thm_Hovey_Correspond_extri_cat}]\label{thm_Hovey_Cor_intro} \ Assume $(\mathcal{A},\mathbb{E}, \mathfrak{s})$ an extriangulated category.
Then there is a one-to-one correspondence between the class of all exact weak classical model structures on $\mathcal{A}$ and the class of all Hovey $\mathrm{Ext}$-triples in $\mathcal{A}$, given by
$$(\mathrm{CoFib},\ \mathrm{Fib},\ \mathrm{Weq})\mapsto (\mathcal C, \mathcal F, \mathcal W)$$
where $\mathcal C$, $\mathcal F$, and $\mathcal W$ are the classes of cofibrant objects, fibrant objects, and trivial objects, respectively; and the inverse is given by
$$(\mathcal{C},\ \mathcal{F},\ \mathcal{W})\mapsto (\mathrm{CoFib},\  \mathrm{Fib},\  \mathrm{Weq})$$
where 
\[\begin{aligned}\ 
\mathrm{CoFib}&=\{f\mid f\text{ is an $\mathbb{E}$-inflation with }\mathrm{Cone}(f)\in \mathcal{C}\}.\\
\mathrm{Fib} &=\{f\mid f\text{ is an $\mathbb{E}$-deflation with }\mathrm{CoCone}(f)\in \mathcal{F}\}.\\
\mathrm{Weq} &=\{pi\mid i \ \text{is an $\mathbb{E}$-inflation}\text{ with }\mathrm{Cone}(i)\in \mathcal{C}\cap \mathcal{W}, \text{ and } \\
& \hspace{14mm} p \text{ is an $\mathbb{E}$-deflation} \text{ with }\mathrm{CoCone}(p)\in \mathcal{F}\cap \mathcal{W}\}.
\end{aligned}\]
\end{thm*}

The following theorem is a direct corollary of Theorem~\ref{thm_Hovey_Cor_intro}. It strengthens Gillespie's theorem \cite[Theorem~A.2]{Gil}, which established the Hovey correspondence for exact classical model structures on arbitrary exact categories.
Here the novelty is that, in the ``if'' part, the Two-out-of-Three Axiom can be proved without even the weakly idempotent complete condition.

\begin{thm*}[see Corollary~\ref{cor_Hovey_Correspond_exact_cat}]\label{thm_Hovey_cor_exact_intro}\  Assume $(\mathcal{A},\mathbb{E}, \mathfrak{s})$ an exact category.
Then there is a one-to-one correspondence between the class of all exact classical model structures on $\mathcal{A}$ and the class of all Hovey $\mathrm{Ext}$-triples in $\mathcal{A}$, given by
$$(\mathrm{CoFib},\  \mathrm{Fib},\  \mathrm{Weq})\mapsto (\mathcal C, \mathcal F, \mathcal W)$$
where $\mathcal C$, $\mathcal F$, and $\mathcal W$ are the classes of cofibrant objects, fibrant objects, and trivial objects, respectively; and the inverse is given by
$$(\mathcal{C},\ \mathcal{F},\ \mathcal{W})\mapsto (\mathrm{CoFib},\  \mathrm{Fib},\  \mathrm{Weq})
$$
where $\mathrm{CoFib}=\{\text{inflation}\ f\mid \mathrm{Cone}(f)\in \mathcal{C}\}$, \ $\mathrm{Fib} =\{\text{deflation\ }f\mid \mathrm{CoCone}(f)\in \mathcal{F}\}$ and
$$\mathrm{Weq} =\{pi\mid i \ \text{is an inflation}, \mathrm{Cone}(i)\in \mathcal{C}\cap \mathcal{W}, \ p\ \text{is a deflation},  \mathrm{CoCone}(p)\in \mathcal{F}\cap \mathcal{W}\}.$$
\end{thm*}

Nakaoka and Palu \cite[Theorem~6.20]{NP} have proved that the homotopy category of an exact (closed) model structure on a weakly idempotent complete extriangulated category is triangulated, see \cite{LGZ} for a different proof.
This Nakaoka--Palu theorem is known as an important discovery. 
In this paper, we extend the Nakaoka--Palu theorem to exact weak classical model structures on extriangulated categories without assuming the weakly idempotent complete condition. The original proof of \cite{NP} uses many times the $3\times 3$ lemma, which is equivalent to the weakly idempotent complete condition by \cite[Proposition~7.1]{ZLZ}. We overcame the difficulties for lack of the $3\times 3$ lemma, modified the proof of Nakaoka--Palu and  obtained the following theorem

\begin{thm*}[see Theorem~\ref{thm_main}]\label{thm_intro_main} \ Let $(\mathrm{CoFib},\mathrm{Fib},\mathrm{Weq})$ be an exact weak classical model structure on an extriangulated category $\mathcal{A}$, $\Sigma:\mathrm{Ho}(\mathcal{A})\longrightarrow \mathrm{Ho}(\mathcal{A})$ the suspension functor in Proposition~\ref{prop_the_suspension_functor}, and $\Delta$ the class of triangles in Definition~\ref{def:standard_triangles}. Then $(\mathrm{Ho}(\mathcal{A}), \Sigma, \Delta)$ is a triangulated category.
\end{thm*}

\subsection{\bf Classical model structure from one hereditary complete cotorsion pair} \ In contrast with the Hovey correspondence of abelian model structures from two complete cotorsion pairs, Beligiannis and Reiten give a construction of model structures on abelian categories from one hereditary complete cotorsion pair with contravariantly finite core\cite[VIII, 4.2, 4.13]{BR}. 
It has been extended by Cui, Lu and Zhang \cite{CLZ} to weakly idempotent complete exact categories. 
Recently, Hu, Zhang, Zhang and Zhou \cite{HZZZ} extend it to  weakly idempotent complete extriangulated categories. 
This paper extends \cite[Theorem~1.1]{HZZZ} to weak classical model structures on extriangulated categories without assuming the weakly idempotent complete condition.

\vskip5pt

Let $\mathcal{A}$ be an extriangulated category, and let $\mathcal{X}$ and $\mathcal{Y}$ be full subcategories of $\mathcal{A}$ which are closed under direct summands and isomorphisms. 
Put $\omega:=\mathcal{X}\cap\mathcal{Y}$.
Define three classes of morphisms in $\mathcal{A}$ as follows.
\begin{equation}\label{eq_intro_omega_model_structure}\ 
\begin{aligned}
\mathrm{CoFib}_\omega &:=\{f\mid f\text{ is an }\mathbb{E}\text{-inflation with }\mathrm{Cone}(f)\in\mathcal{X}\}.\\
\mathrm{Fib}_\omega &:=\{f:A\longrightarrow B\mid \mathcal{A}(W,f):\mathcal{A}(W,A)\longrightarrow\mathcal{A}(W,B)\text{ is surjective for any }W\in\omega\}.\\
\mathrm{Weq}_\omega &:=\{f:A\longrightarrow B\mid \text{there is an }\mathbb{E}\text{-deflation }(f,t):A\oplus W\longrightarrow B\text{ such that }W \in \omega\\
&\hspace{24mm}\text{and }\mathrm{CoCone}(f,t)\in\mathcal{Y}\}.
\end{aligned}
\end{equation}

We have the following theorem. Our main contribution here is that, in the ``if'' part, the Two-out-of-Three Axiom can be proved without the weakly idempotent complete condition.

\begin{thm*}[see Theorem~\ref{thm_HZZZ_noWIC}]\label{thm_intro_HZZZ} \ Let $\mathcal{A}$ be an extriangulated category, let $\mathcal{X}$ and $\mathcal{Y}$ be full additive subcategories of $\mathcal{A}$ which are closed under direct summands and isomorphisms, and $\omega=\mathcal{X}\cap\mathcal{Y}$. Then $(\mathrm{CoFib}_{\omega},\mathrm{Fib}_{\omega},\mathrm{Weq}_{\omega})$ as defined in $\eqref{eq_intro_omega_model_structure}$ is a weak classical model structure on $\mathcal{A}$ if and only if $(\mathcal{X},\mathcal{Y})$ is a hereditary complete cotorsion pair in $\mathcal{A}$, and $\omega$ is contravariantly finite in $\mathcal{A}$.

If this is the case, then
\[\begin{aligned}
\mathrm{TCoFib}_\omega &=\{f\mid f\text{ is a splitting }\mathbb{E}\text{-inflation with }\mathrm{Cone}(f)\in\omega\},\\
\mathrm{TFib}_\omega &=\{p:A\longrightarrow B\mid \text{there is an }\mathbb{E}\text{-deflation }(p,0):A\oplus W\longrightarrow B\text{ such that }W \in \omega\\
&\hspace{24mm}\text{and }\mathrm{CoCone}(p,0)\in\mathcal{Y}\}.
\end{aligned}\]
the class $\mathcal{C}_{\omega}$ of cofibrant objects is $\mathcal{X}$, the class $\mathcal{F}_{\omega}$ of fibrant objects is $\mathcal{A}$, the class $\mathcal{W}_{\omega}$ of trivial objects is $\mathcal{Y}$; and the homotopy category $\mathrm{Ho}(\mathcal{A})$ is equivalent to the additive quotient $\mathcal{X}/\omega$.
\end{thm*}

As an application of this paper, we prove that the Frobenius extriangulated category (see Definition~\ref{defn_Frobenius_extri_cat}) admits an exact weak classical model structure. This result has been obtained by J. Gillespie \cite{G1} for weakly idempotent complete Frobenius exact categories; and has been generalized by Z.-W. Li \cite{Li} to arbitrary Frobenius exact categories. 

\begin{thm*}[see Theorem~\ref{thm_Frobenius_extri_cat}]\label{thm_Frobenius_intro}\ Let $\mathcal{F}$ be a Frobenius extriangulated category with $\mathcal{I}=\mathrm{Inj}(\mathcal{F})$. Define three classes of morphisms in $\mathcal{F}$ as follows
\[\begin{aligned}
\mathrm{CoFib}&=\{f\mid f\text{ is an }\mathbb{E}\text{-inflation}\}.\\
\mathrm{Fib}&=\{f\mid f\text{ is an }\mathbb{E}\text{-deflation}\}.\\
\mathrm{Weq}&=\{f\mid \underline{f}\text{ is an isomorphism in }\underline{\mathcal{F}}\}.
\end{aligned}\]
Then the triple of classes $(\mathrm{CoFib}, \mathrm{Fib}, \mathrm{Weq})$ is an exact weak classical model structure on $\mathcal{F}$ and the homotopy category $\mathrm{Ho}(\mathcal{F})=\mathcal{F}/_{\sim}$ is the stable category $\underline{\mathcal{F}}$.

\vskip5pt

Moreover, it is a closed model structure if and only if $\mathcal{F}$ is weakly idempotent complete.
\end{thm*}

Therefore, by Theorem~\ref{thm_Frobenius_intro} and Theorem~\ref{thm_intro_main}, the weak classical model structure on extriangulated categories (not assume the weakly idempotent complete condition) provide a unified framework for Happel's theorem \cite{Heller, Hap1, Hap2} and Nakaoka--Palu theorem.

\vskip5pt

Finally, we provide an example of a Frobenius extriangulated category where the model structure in Theorem~\ref{thm_Frobenius_intro} is weak classical but not classical.

\subsection{\bf The organization}
Section 2 recalls preliminaries on extriangulated categories, including the diagram lemmas, the weakly idempotent completeness, (hereditary) complete cotorsion pairs and $\mathrm{Ext}$-pairs.
Section 3 defines weak classical model structures, provides a detailed proof of Theorem~\ref{thm_intro_FTOCMS}, and proves Theorem~\ref{thm_intro_Add_conj}.
In Section 4 exact weak classical model structure is studied, and Theorem~\ref{thm_Hovey_Cor_intro}, \ref{thm_Hovey_cor_exact_intro} and \ref{thm_intro_main} are proved. 
Section 5 is devoted to prove Theorem~\ref{thm_intro_HZZZ}. Section 6 contributes to Theorem~\ref{thm_Frobenius_extri_cat}.
We emphasize that all of the results of this paper do not assume the weakly idempotent complete condition.

\section{\bf Preliminaries}
\subsection{\bf Extriangulated categories} \ Let $\mathcal{A}$ be an additive category with a biadditive functor $\mathbb{E}:\mathcal{A}^{\mathrm{op}}\times \mathcal{A} \longrightarrow \mathrm{Ab}$.
An element $\delta\in\mathbb{E}(Z,X)$ is called an $\mathbb{E}$-{\it extension}, and the zero element $0\in \mathbb{E}(Z,X)$ is called the {\it split $\mathbb{E}$-extension}.
For $\delta\in\mathbb{E}(Z,X)$, $f:X\longrightarrow X'$, $g:Z'\longrightarrow Z$,
one has $\mathbb{E}$-extensions $f_*\delta: =\mathbb{E}(Z,f)(\delta)\in\mathbb{E}(Z,X')$ and $g^*\delta: = \mathbb{E}(g,X)(\delta)\in\mathbb{E}(Z',X)$. Since $\mathbb{E}$ is a bifunctor, by definition
one has  $g^*f_*\delta=f_*g^*\delta \in \mathbb{E}(Z',X').$

\vskip5pt

Let $\delta_1\in \mathbb{E}(Z,X)$ and $\delta_2\in \mathbb{E}(Z',X')$. By the additivity of $\mathbb{E}$, one has a natural isomorphism
$$\mathbb{E}(Z\oplus Z', X\oplus X')\cong \mathbb{E}(Z,X)\oplus \mathbb{E}(Z,X')\oplus\mathbb{E}(Z',X)\oplus\mathbb{E}(Z',X').$$
Denote by $\delta_1\oplus\delta_2\in\mathbb{E}(Z\oplus Z', X\oplus X')$ the element corresponding to $(\delta_1,0,0,\delta_2)$ through this isomorphism. 

Two sequences  $X \overset{f}{\longrightarrow} Y \overset{g}{\longrightarrow} Z$ and $X \overset{f'}{\longrightarrow} Y' \overset{g'}{\longrightarrow} Z$ of morphisms in $\mathcal{A}$ are  {\it equivalent}, if there is an isomorphism $\varphi:Y \longrightarrow Y'$ such that $f' = \varphi f, \ g = g'\varphi$.
Denote by $[X \overset{f}{\longrightarrow} Y \overset{g}{\longrightarrow} Z]$ the equivalence class of $X \overset{f}{\longrightarrow} Y \overset{g}{\longrightarrow} Z$. Put
$$[X \overset{f}{\longrightarrow} Y \overset{g}{\longrightarrow} Z]\oplus[X' \overset{f'}{\longrightarrow} Y' \overset{g'}{\longrightarrow} Z'] = [X\oplus X'\overset{f\oplus f'}{\longrightarrow }Y\oplus Y'\overset{g\oplus g'}{\longrightarrow }Z\oplus Z'].$$

\begin{defn}[{\cite[2.9]{NP}}] \ Let $\mathcal{A}$ be an additive category with a biadditive functor $\mathbb{E}: \mathcal{A}^{\mathrm{op}}\times \mathcal{A} \longrightarrow \mathrm{Ab}$.
An {\it additive realization} $\mathfrak{s}$ of $\mathbb{E}$ is a correspondence, which maps any $\mathbb{E}$-extension $\delta\in \mathbb{E}(Z,X)$ to an equivalence class
$\mathfrak{s}(\delta) = [X\overset{f}{\longrightarrow}Y\overset{g}{\longrightarrow}Z]$, satisfying the following conditions:

\vskip5pt

$(1)$ \ Let $\delta\in \mathbb{E}(Z,X)$ and $\delta'\in \mathbb{E}(Z',X')$ be $\mathbb{E}$-extensions with $\mathfrak{s}(\delta)=[X\overset{f}{\longrightarrow}Y\overset{g}{\longrightarrow}Z]$ and $\mathfrak{s}(\delta')=[X'\overset{f'}{\longrightarrow}Y'\overset{g'}{\longrightarrow}Z']$. Then for any morphism $u:X \longrightarrow X'$ and $w:Z \longrightarrow Z'$ with $u_*\delta=w^*\delta'$, there exists a morphism $v:Y \longrightarrow Y'$ such that the following diagram commutes.
$$\xymatrix@R=0.6cm{X \ar[r]^{f} \ar[d]_{u} & Y \ar[r]^{g} \ar@{.>}[d]_{v} & Z \ar[d]^{w} \\X' \ar[r]^{f'} & Y' \ar[r]^{g'} & Z'}$$
In this case, the sequence $X\overset{f}{\longrightarrow}Y\overset{g}{\longrightarrow}Z$ of morphism is called a {\it realization} of $\delta\in \mathbb{E}(Z,X)$, and denoted by $X\overset{f}{\longrightarrow}Y\overset{g}{\longrightarrow}Z\overset{\delta}{\dashrightarrow}$.

$(2)$ \ For the split $\mathbb{E}$-extension $0\in \mathbb{E}(Z,X)$,   $\mathfrak{s}(0)=[X\overset{\binom{1}{0}}{\longrightarrow}X\oplus Z\overset{(0,1) }{\longrightarrow}Z].$

\vskip5pt

$(3)$ \ For $\mathbb{E}$-extensions $\delta_1\in \mathbb{E}(Z,X)$, $\delta_2\in \mathbb{E}(Z',X')$, one has $\mathfrak{s}(\delta_1\oplus \delta_2)=\mathfrak{s}(\delta_1)\oplus \mathfrak{s}(\delta_2)$.
\end{defn}

\begin{defn} [{\cite[Definition 2.12]{NP}}] \ Let $\mathcal{A}$ be an additive category. A triple $(\mathcal{A}, \ \mathbb{E}, \ \mathfrak{s})$ is an {\it extriangulated category}, if it satisfies the following conditions $(\mathrm{ET} 1)$, $(\mathrm{ET} 2)$, $(\mathrm{ET} 3)$, $(\mathrm{ET} 3)^{\mathrm{op}}$, $(\mathrm{ET} 4)$, $(\mathrm{ET} 4)^{\mathrm{op}}$.

\vskip5pt

$(\mathrm{ET} 1)$ \ \ $\mathbb{E}:\mathcal{A}^{\mathrm{op}} \times \mathcal{A} \longrightarrow \mathrm{Ab}$ is a biadditive functor.

\vskip5pt

$(\mathrm{ET} 2)$ \ \ $\mathfrak{s}$ is an additive realization of $\mathbb{E}$.

\vskip5pt

$(\mathrm{ET} 3)$ \ \ For any realizations of $\mathbb{E}$-extensions $\delta\in\mathbb{E}(Z,X)$ and $\delta'\in\mathbb{E}(Z',X')$:
$$\xymatrix@R=0.4cm{X \ar[r]^{f} \ar[d]_{u} & Y \ar[r]^{g} \ar[d]_{v} & Z \ar@{-->}[r]^{\delta} \ar@{.>}[d]_{w} & \\
					X' \ar[r]^{f'} & Y' \ar[r]^{g'} & Z' \ar@{-->}[r]^{\delta'} &}$$
if $vf=f'u$, then there exists $w:Z \longrightarrow Z'$ such that $wg=g'v$ and $u_*\delta=w^*\delta'$.

\vskip5pt

$(\mathrm{ET} 3)^{\mathrm{op}}$ \ \ The dual of $\rm (ET3)$.

\vskip5pt

$(\mathrm{ET} 4)$ \ \ For any realizations of $\mathbb{E}$-extensions $\delta\in\mathbb{E}(Z',X)$ and  $\varepsilon\in\mathbb{E}(X',Y)$:
$$ \xymatrix@R=0.6cm{
X \ar[r]^{f} \ar@{=}[d] & Y \ar[r]^{f'} \ar[d]_{g} & Z' \ar@{-->}[r]^{\delta} \ar@{.>}[d]^{d} & \\
X \ar@{.>}[r]^{h} & Z \ar@{.>}[r]^{h'} \ar[d]_{g'} & Y' \ar@{.>}[d]^{e} \ar@{-->}[r]^{\zeta} & \\
& X' \ar@{=}[r] \ar@{-->}[d]_{\varepsilon} & X' \ar@{-->}[d]^{\eta} & \\
& & & }$$
there are realizations of $\mathbb{E}$-extensions $\zeta\in\mathbb{E}(Y',X)$ and $\eta\in\mathbb{E}(X',Z')$, such that the diagram commutes and $d^*\zeta=\delta$, $f'_*\varepsilon=\eta$, $f_*\zeta=e^*\varepsilon$.

\vskip5pt

$(\mathrm{ET} 4)^{\mathrm{op}}$ \ \  The dual of $\rm (ET4)$. 

\vskip5pt

If this is the case, a realization $X\overset{f}{\longrightarrow}Y\overset{g}{\longrightarrow}Z\overset{\delta}{\dashrightarrow}$ of an $\mathbb{E}$-extension $\delta\in \mathbb{E}(Z,X)$ is called an {\it $\mathbb{E}$-triangle},  
$f$  an {\it $\mathbb{E}$-inflation}, and $g$ an {\it $\mathbb{E}$-deflation}.
\end{defn}

\begin{thm}[{\rm \cite[Corollary 3.12]{NP}}]\label{thm_homology_fundamental}   \ Let $(\mathcal{A},\mathbb{E}, \mathfrak{s})$ be an extriangulated category. For any $\mathbb{E}$-triangle $X\overset{f}{\longrightarrow}Y\overset{g}{\longrightarrow}Z\overset{\delta}{\dashrightarrow}$ and object $W\in \mathcal{A}$, there are exact sequences of abelian groups$:$
$$
\mathcal{A}(W,X) \overset{\mathcal{A}(W,f)}{\longrightarrow}\mathcal{A}(W,Y)\overset{\mathcal{A}(W,g)}{\longrightarrow}\mathcal{A}(W,Z)\overset{(\delta_{\#})_W}{\longrightarrow}\mathbb{E}(W,X)\overset{\mathbb{E}(W,f)}{\longrightarrow}\mathbb{E}(W,Y)
\overset{\mathbb{E}(W,g)}{\longrightarrow}\mathbb{E}(W,Z)
$$
and $$
\mathcal{A}(Z,W) \overset{\mathcal{A}(g,W)}{\longrightarrow}\mathcal{A}(Y,W)\overset{\mathcal{A}(f,W)}{\longrightarrow}\mathcal{A}(X,W)\overset{(\delta^{\#})_W}{\longrightarrow}\mathbb{E}(Z,W)\overset{\mathbb{E}(g,W)}
{\longrightarrow}\mathbb{E}(Y,W)\overset{\mathbb{E}(f,W)}{\longrightarrow}\mathbb E(X,W)
$$
where $(\delta_{\#})_W \varphi:=\varphi^*\delta$ and $(\delta^{\#})_W \psi:=\psi_*\delta$.
\end{thm}

\begin{cor}\label{cor_extri_factorization}\ Let $X\overset{f}{\longrightarrow}Y\overset{g}{\longrightarrow}Z \overset{\delta}{\dashrightarrow}$ be an $\mathbb{E}$-triangle in an extriangulated category $\mathcal{A}$.

\vskip5pt

$(1)$ \ For any morphism $\varphi:W\longrightarrow Z$ in $\mathcal{A}$, \  $\varphi^*\delta=0$ if and only if $\varphi$ factors through $g$.

\vskip5pt

$(2)$ \ For any morphism $\psi:X\longrightarrow W$ in $\mathcal{A}$, \  $\psi_*\delta=0$ if and only if $\psi$ factors through $f$.
\end{cor}

\begin{cor}[\rm {\cite[3.6]{NP}}]\label{cor:iso 2 of 3}  \ Let $(\mathcal{A},\mathbb{E}, \mathfrak{s})$ be an extriangulated category. Suppose that there is a commutative diagram of $\mathbb{E}$-triangles
$$\xymatrix@R=0.4cm{X \ar[r]^{f} \ar[d]_{u} & Y \ar[r]^{g} \ar[d]_{v} & Z \ar@{-->}[r]^{\delta} \ar[d]_{w} & \\
X' \ar[r]^{f'} & Y' \ar[r]^{g'} & Z' \ar@{-->}[r]^{\delta'} &}$$
with $u_*\delta=w^*\delta'$. If any two of $u$, $v$, $w$ are isomorphisms, then so is the third.
\end{cor}

Let $(\mathcal{A},\mathbb{E}, \mathfrak{s})$ be an extriangulated category. For any $\mathbb{E}$-triangle $X \overset{f}{\longrightarrow} Y \overset{g}\longrightarrow Z \dashrightarrow $ in $\mathcal{A}$, denote $Z$ by $\mathrm{Cone}(f)$, and 
$X$ by $\mathrm{CoCone}(g)$. By Corollary \ref{cor:iso 2 of 3}, $\mathrm{Cone}(f)$ and $\mathrm{CoCone}(g)$ are unique up to isomorphism.

\vskip5pt

By $\rm (ET4)$ and $\rm (ET4)^{op}$ one has 
\begin{lem}\cite[Lemma~2.5]{HZZZ}\label{lem_two_inflations_composition}\ Let $(\mathcal{A}, \mathbb{E},\mathfrak{s})$ be an extriangulated category. Then the following statements hold.

\vskip5pt

\emph{(1)} If $f$ and $g$ are $\mathbb{E}$-inflations, then $gf$ is an $\mathbb{E}$-inflation, and there is an $\mathbb{E}$-triangle
$$\xymatrix@C=0.6cm{{\rm Cone}(f)\ar[r]&{\rm Cone}(gf)\ar[r]&{\rm Cone}(g)\ar@{-->}[r]&}$$

\vskip5pt

\emph{(2)} If $f$ and $g$ are $\mathbb{E}$-deflations, then $gf$ is an $\mathbb{E}$-deflation, and there is an $\mathbb{E}$-triangle
$$\xymatrix@C=0.6cm{{\rm CoCone}(f)\ar[r]&{\rm CoCone}(gf)\ar[r]&{\rm CoCone}(g)\ar@{-->}[r]&}$$
\end{lem}

\begin{lem}[{\cite[Lemma~2.11]{HZZZ}}]\label{lem_deflation_circ_inflation_is_deflation} \ Let $(\mathcal{A},\mathbb{E}, \mathfrak{s})$ be an extriangulated category, with morphisms $f:A\longrightarrow B$ and $g:B\longrightarrow C$. If $f$ is an $\mathbb{E}$-inflation and $gf$ is an $\mathbb{E}$-deflation, then $g$ is an $\mathbb{E}$-deflation, and there is an $\mathbb{E}$-triangle
\[\xymatrix{\mathrm{CoCone}(gf)\ar[r] & \mathrm{CoCone}(g)\ar[r] & \mathrm{Cone}(f)\ar@{-->}[r]& }\]
\end{lem}

\begin{lem}[The Extension-lifting lemma, cf.\ \cite{HZZZ}]\label{lem_Ext_Lifting} \ Let $(\mathcal{A},\mathbb{E},\mathfrak{s})$ be an extriangulated category and $X,\ Y\in \mathcal{A}$. Then $\mathbb{E}(X,Y)=0$ if and only if for any commutative diagram with $\mathbb{E}$-triangles 
\[\xymatrix@R=0.5cm{& A \ar[r]^i \ar[d]_f & B \ar[d]^g \ar[r]^d & X \ar@{-->}[r]^{\eta} & \\
Y \ar[r]^c & C\ar[r]^p & D \ar@{-->}[r]^{\delta} &}\]
there exists a morphism $h:B\longrightarrow C$ such that $f=hi$ and $g=ph$.
 
\end{lem}

We need many diagram lemmas in extriangulated categories.

\begin{prop}[{\cite[Proposition~3.15]{ZLZ}}]\label{prop_ET4op_version3}\  Let $(\mathcal{A},\mathbb{E},\mathfrak{s})$ be an extriangulated category, $X\overset{f}{\longrightarrow}Y\overset{f'}{\longrightarrow}Z'\overset{\delta}{\dashrightarrow}$, \ $X\overset{h}{\longrightarrow}Z\overset{h'}{\longrightarrow}Y'\overset{\zeta}{\dashrightarrow}$ and $Z'\overset{d}{\longrightarrow}Y'\overset{e}{\longrightarrow}X'\overset{\eta}{\dashrightarrow}$ be $\mathbb{E}$-triangles with $d^* \zeta=\delta$. Then there is a commutative diagram of $\mathbb{E}$-triangles   
\[\xymatrix@R=0.4cm{
X \ar[r]^{f} \ar@{=}[d]
  & Y \ar[r]^{f'} \ar@{.>}[d]_{g}
  & Z' \ar@{-->}[r]^{\delta} \ar[d]^{d} & {} \\X \ar[r]^{h}
  & Z \ar[r]^{h'} \ar@{.>}[d]_{g'}
  & Y' \ar[d]^{e} \ar@{-->}[r]^{\zeta} & {} \\{}
  & X' \ar@{=}[r] \ar@{-->}[d]_{\varepsilon}
  & X' \ar@{-->}[d]^{\eta} & {} \\{} & {} & {} & {}}\]
such that $h=gf$, $g'=eh'$, $(f')_*\varepsilon=\eta$ and $f_*\zeta=e^*\varepsilon$.
\end{prop}

\begin{prop}[{\cite[Proposition 3.15]{NP}}]\label{prop_pullback} \ Let $(\mathcal{A},\mathbb{E},\mathfrak{s})$ be an extriangulated category,  $X_1\overset{f_1}{\longrightarrow}Y_1\overset{g_1}{\longrightarrow}Z\overset{\delta_1}{\dashrightarrow}$ and $X_2\overset{f_2}{\longrightarrow}Y_2\overset{g_2}{\longrightarrow}Z\overset{\delta_2}{\dashrightarrow}$ be $\mathbb{E}$-triangles. Then there is a commutative diagram of $\mathbb{E}$-triangles
$$ \xymatrix@R=0.6cm{& X_2 \ar@{=}[r] \ar@{.>}[d]^{d_2} & X_2 \ar[d]^{f_2} & \\
X_1 \ar@{.>}[r]^{d_1} \ar@{=}[d] & W \ar@{.>}[r]^{e_1} \ar@{.>}[d]^{e_2} & Y_2 \ar@{-->}[r]^{\varepsilon_1} \ar[d]^{g_2} & \\
X_1 \ar[r]^{f_1} & Y_1 \ar[r]^{g_1} \ar@{-->}[d]^{\varepsilon_2} & Z \ar@{-->}[r]^{\delta_1} \ar@{-->}[d]^{\delta_2} & \\& & & \\}$$
such that $(g_2)^*\delta_1=\varepsilon_1$, $(g_1)^*\delta_2=\varepsilon_2$, $(d_1)_*\delta_1+(d_2)_{*}\delta_2=0$.
\end{prop}

We also need the dual of Proposition \ref{prop_pullback}.

\begin{prop}[{\cite[Proposition 3.15]{NP}}]\label{prop: pushout version 1} \
Let $(\mathcal{A},\mathbb{E},\mathfrak{s})$ be an extriangulated category, and $X\overset{f_1}{\longrightarrow}Y_1\overset{g_1}{\longrightarrow}Z_1\overset{\delta_1}{\dashrightarrow},\ X\overset{f_2}{\longrightarrow}Y_2\overset{g_2}{\longrightarrow}Z_2\overset{\delta_2}{\dashrightarrow}$ be $\mathbb{E}$-triangles. Then there is a commutative diagram of $\mathbb{E}$-triangles
$$\xymatrix@R=0.6cm{X \ar[r]^{f_1} \ar[d]_{f_2} & Y_1 \ar[r]^{g_1} \ar@{.>}[d]^{d_2} & Z_1 \ar@{-->}[r]^{\delta_1} \ar@{=}[d] & \\
Y_2 \ar@{.>}[r]^{d_1} \ar[d]_{g_2} & W \ar@{.>}[r]^{e_1} \ar@{.>}[d]^{e_2} & Z_1 \ar@{-->}[r]^{\varepsilon_1} &\\
Z_2 \ar@{=}[r] \ar@{-->}[d]_{\delta_2} & Z_2 \ar@{-->}[d]^{\varepsilon_2}&& \\
& & & } $$
such that $ (f_2)_*\delta_1=\varepsilon_1$, $(f_1)_*\delta_2=\varepsilon_2$, $(e_1)^*\delta_1+(e_2)^{*}\delta_2=0. $
\end{prop}

\begin{prop}[{\cite[the dual of Proposition 3.17]{NP}}]\label{prop_pullback_right_comp} \ Let $(\mathcal{A},\mathbb{E},\mathfrak{s})$ be an extriangulated category,
and $X_1\overset{f_1}{\longrightarrow}Y_1\overset{g_1}{\longrightarrow}Z\overset{\delta_1}{\dashrightarrow}$, \ $X_2\overset{d_2}{\longrightarrow}W\overset{e_2}{\longrightarrow}Y_1\overset{\varepsilon_2}{\dashrightarrow}$ and  $X_1\overset{d_1}{\longrightarrow}W\overset{e_1}{\longrightarrow}Y_2\overset{\varepsilon_1}{\dashrightarrow}$ be  $\mathbb{E}$-triangles with $f_1=e_2d_1$. Then there is a commutative diagram of $\mathbb{E}$-triangles
$$ \xymatrix@R=0.6cm{& X_2 \ar@{=}[r] \ar[d]^{d_2} & X_2 \ar@{.>}[d]^{f_2} & \\
X_1 \ar[r]^{d_1} \ar@{=}[d] & W \ar[r]^{e_1} \ar[d]^{e_2} & Y_2 \ar@{-->}[r]^{\varepsilon_1} \ar@{.>}[d]^{g_2} & \\
X_1 \ar[r]^{f_1} & Y_1 \ar[r]^{g_1} \ar@{-->}[d]^{\varepsilon_2} & Z \ar@{-->}[r]^{\delta_1} \ar@{-->}[d]^{\delta_2} & \\& & & \\}$$
such that $(g_1)^*\delta_2=\varepsilon_2$, $(g_2)^*\delta_1=\varepsilon_1$, $(d_1)_*\delta_1+(d_2)_{*}\delta_2=0$.
\end{prop}

\begin{prop}[{\cite[Proposition 3.17]{NP}}]\label{prop_pushout_left_comp} \ Let $(\mathcal{A},\mathbb{E},\mathfrak{s})$ be an extriangulated category,
and $X\overset{f_1}{\longrightarrow}Y_1\overset{g_1}{\longrightarrow}Z_1\overset{\delta_1}{\dashrightarrow}$, \ $Y_1\overset{d_2}{\longrightarrow}W\overset{e_2}{\longrightarrow}Z_2\overset{\varepsilon_2}{\dashrightarrow}$ and $Y_2\overset{d_1}{\longrightarrow}W\overset{e_1}{\longrightarrow}Z_1\overset{\varepsilon_1}{\dashrightarrow}$ be $\mathbb{E}$-triangles with $g_1=e_1d_2$. Then there is a commutative diagram of $\mathbb{E}$-triangles
$$ \xymatrix@R=0.6cm{
X \ar[r]^{f_1} \ar@{.>}[d]_{f_2} & Y_1 \ar[r]^{g_1} \ar[d]^{d_2} & Z_1 \ar@{-->}[r]^{\delta_1} \ar@{=}[d] & \\
Y_2 \ar[r]^{d_1} \ar@{.>}[d]_{g_2} & W \ar[r]^{e_1} \ar[d]^{e_2} & Z_1 \ar@{-->}[r]^{\varepsilon_1} & \\
Z_2 \ar@{=}[r] \ar@{-->}[d]_{\delta_2} & Z_2 \ar@{-->}[d]^{\varepsilon_2} & & \\
& & &
}$$
such that $(f_2)_*\delta_1=\varepsilon_1$, $(f_1)_*\delta_2=\varepsilon_2$, $(e_1)^*\delta_1+(e_2)^*\delta_2=0$.
\end{prop}

Similar to the homotopy cartesian squares in triangulated categories (\cite[Definition 1.4.1]{N}), one has

\begin{defn}[{\cite[Definition 3.1]{HJ}}] \  A commutative square in extriangulated category $\mathcal{A}$
$$\xymatrix@R=0.4cm{X \ar[r]^f \ar[d]_a & Y \ar[d]^-b \\ W \ar[r]^g & Z}$$
is {\it homotopy cartesian}, if $X\overset{\binom{f}{a}}{\longrightarrow}Y\oplus W\overset{(b, -g)}{\longrightarrow}Z\overset{\delta}{\dashrightarrow}$ is an $\mathbb{E}$-triangle.
\end{defn}

\begin{prop}[{{\cite[3.2]{HJ} or \cite[1.20]{LN}}}] \label{prop: pushout mid complete homotopy square} \ Let $(\mathcal{A},\mathbb{E},\mathfrak{s})$ be an extriangulated category. If the both rows in the  diagram below are $\mathbb{E}$-triangles with $u_*\delta=\delta'$
$$\xymatrix@R=0.4cm{X \ar[r]^{f} \ar[d]_{u} & Y \ar[r]^{g} \ar@{.>}[d]_{v} & Z \ar@{-->}[r]^{\delta} \ar@{=}[d] & \\
X' \ar[r]^{f'} & Y' \ar[r]^{g'} & Z \ar@{-->}[r]^{\delta'} &} $$
then there exists a morphism $v$ such that the diagram commutes, and $X\overset{\left(\begin{smallmatrix} f \\ -u \\\end{smallmatrix}\right)}{\longrightarrow} Y\oplus X'\overset{(v, f')}{\longrightarrow}Y'\overset{(g')^*\delta}{\dashrightarrow}$ is an $\mathbb{E}$-triangle.
\end{prop}

\begin{prop}[{\cite[Proposition~2.13]{LGZ}}]\label{prop: pullback mid complete homotopy square} \ Let $(\mathcal{A},\mathbb{E},\mathfrak{s})$ be an extriangulated category. If the both rows in the diagram below are $\mathbb{E}$-triangles with  $w^*\delta'=\delta$
$$\xymatrix@R=0.4cm{X \ar[r]^{f} \ar@{=}[d] & Y \ar[r]^{g} \ar@{.>}[d]_{v} & Z \ar@{-->}[r]^{\delta} \ar[d]_{w} & \\
X \ar[r]^{f'} & Y' \ar[r]^{g'} & Z' \ar@{-->}[r]^{\delta'} &} $$
then there exists a morphism $v$ such that the diagram commutes, and $Y\overset{\binom{g}{v}}{\longrightarrow} Z\oplus Y'\overset{(-w, g')}{\longrightarrow}Z'\overset{f_*\delta'}{\dashrightarrow}$ is an $\mathbb{E}$-triangle.
\end{prop}

\begin{cor}[{\cite[3.16]{NP}}]\label{cor_inflation_and_deflation_matrix} \ Let $(\mathcal{A},\mathbb{E},\mathfrak{s})$ be an extriangulated category. Then

\vskip5pt

 $(1)$ \ For an $\mathbb{E}$-inflation $f:X \longrightarrow Y$ and a morphism $a:X \longrightarrow X'$,  $\binom{f}{a}$ is an $\mathbb{E}$-inflation.

\vskip5pt

 $(2)$ \ For an $\mathbb{E}$-deflation $g:Y \longrightarrow Z$ and a morphism $b:Z' \longrightarrow Z$,  $(g, b)$ is an $\mathbb{E}$-deflation.
\end{cor}

\begin{prop}[{\cite[Proposition~2.15]{LGZ}}]\label{prop: ET4 version homotopy}\  Let $(\mathcal{A},\mathbb{E},\mathfrak{s})$ be an extriangulated category,  and $X\overset{f}{\longrightarrow}Y\overset{f'}{\longrightarrow}Z'\overset{\delta}{\dashrightarrow}$, \ $X\overset{h}{\longrightarrow}Z\overset{h'}{\longrightarrow}Y'\overset{\zeta}{\dashrightarrow}$ and $Y\overset{g}{\longrightarrow}Z\overset{g'}{\longrightarrow}X'\overset{\varepsilon}{\dashrightarrow}$ be $\mathbb{E}$-triangles with $h=gf$. Then there is a commutative diagram of $\mathbb{E}$-triangles
$$ \xymatrix@R=0.6cm{
X \ar[r]^{f} \ar@{=}[d] & Y \ar[r]^{f'} \ar[d]_{g} & Z' \ar@{-->}[r]^{\delta} \ar@{.>}[d]^{d} & \\
X \ar[r]^{h} & Z \ar[r]^{h'} \ar[d]_{g'} & Y' \ar@{.>}[d]^{e} \ar@{-->}[r]^{\zeta} & \\
& X' \ar@{=}[r] \ar@{-->}[d]_{\varepsilon} & X' \ar@{-->}[d]^{\eta} & \\
& & & }$$
such that $d^*\zeta=\delta$, $f'_*\varepsilon=\eta$, $f_*\zeta=e^*\varepsilon$. Moreover $Y\overset{\binom{f'}{g}}{\longrightarrow} Z'\oplus Z\overset{(-d,  h')}{\longrightarrow}Y'\overset{f_*\zeta}{\dashrightarrow}$ is an $\mathbb{E}$-triangle.
\end{prop}

The following is a stronger version of Proposition \ref{prop: pushout version 1}.

\begin{prop}[{\cite[Proposition~2.16]{LGZ}}]\label{prop: pushout homotopy}\ Let $(\mathcal{A},\mathbb{E},\mathfrak{s})$ be an extriangulated category, and $X\overset{f_1}{\longrightarrow}Y_1\overset{g_1}{\longrightarrow}Z_1\overset{\delta_1}{\dashrightarrow}$, $X\overset{f_2}{\longrightarrow}Y_2\overset{g_2}{\longrightarrow}Z_2\overset{\delta_2}{\dashrightarrow}$ be $\mathbb{E}$-triangles. Then there is a commutative diagram of $\mathbb{E}$-triangles
$$\xymatrix@R=0.6cm{X \ar[r]^{f_1} \ar[d]_{f_2} & Y_1 \ar[r]^{g_1} \ar@{.>}[d]^{d_2} & Z_1 \ar@{-->}[r]^{\delta_1} \ar@{=}[d] & \\
Y_2 \ar@{.>}[r]^{d_1} \ar[d]_{g_2} & W \ar@{.>}[r]^{e_1} \ar@{.>}[d]^{e_2} & Z_1 \ar@{-->}[r]^{\varepsilon_1} &\\
Z_2 \ar@{=}[r] \ar@{-->}[d]_{\delta_2} & Z_2 \ar@{-->}[d]^{\varepsilon_2}&& \\
& & & } $$
such that $(f_2)_*\delta_1=\varepsilon_1$, $(f_1)_*\delta_2=\varepsilon_2$, $(e_1)^*\delta_1+(e_2)^{*}\delta_2=0$. Moreover,  $X\overset{\binom{f_1}{f_2} }{\longrightarrow}Y_1\oplus Y_2\overset{(d_2, -d_1) }{\longrightarrow}{W}\overset{e_1^*\delta_1}{\dashrightarrow}$ is an $\mathbb{E}$-triangle.
\end{prop}

The composition of two homotopy cartesian squares is also homotopy cartesian.

\begin{prop}[{\cite{HXZ}}]\label{prop: composition of homotopy squares}\ Let $(\mathcal{A},\mathbb{E},\mathfrak{s})$ be an extriangulated category. Consider the following commutative diagram in $\mathcal{A}$
$$\xymatrix@R=0.4cm{X \ar[r]^{f} \ar[d]_{u} & Y \ar[r]^{g} \ar[d]_{v} &Z \ar[d]_{w} \\
X' \ar[r]^{f'} & Y' \ar[r]^{g'} & Z'.} $$
If the two squares are homotopy cartesian in $\mathcal{A}$, then the outside rectangle is  homotopy cartesian.
\end{prop}
\subsection{\bf Weakly idempotent completeness} \ A morphism $\varphi:A\longrightarrow B$ is a \emph{section} (respectively, a \emph{retraction}) if there is a morphism $\psi:B\longrightarrow A$ such that $\psi\varphi=1_A$ (respectively, $\varphi\psi=1_B$).

\vskip5pt

An additive category $\mathcal{A}$ is \emph{weakly idempotent complete}, provided that any section has a cokernel, or equivalently, any retraction has a kernel (see e.g.\cite[Lemma~7.1, Definition~7.2]{Buh}). A triangulated category is always weakly idempotent complete. For weakly idempotent complete exact categories one refers to \cite[Section~7]{Buh}.

\vskip5pt

\begin{condition}[{\cite[Condition~5.8]{NP}}] \ An extriangulated category $(\mathcal{A},\mathbb{E},\mathfrak{s})$ satisfies WIC condition, if for any composable morphisms $f:X\longrightarrow Y$ and $g:Y\longrightarrow Z$

\vskip5pt

$(1)$ \ If $gf$ is an $\mathbb{E}$-inflation, then so is $f$.

\vskip5pt

$(2)$ \ If $gf$ is an $\mathbb{E}$-deflation, then so is $g$.

\end{condition}

An extriangulated category is weakly idempotent complete if and only if it satisfies WIC condition (\cite[Proposition~C]{K}). The following proposition provides more equivalent conditions

\begin{prop}[{\cite[Proposition~7.1]{ZLZ}}]\label{prop_WIC_condition} \ Let $(\mathcal{A},\mathbb{E},\mathfrak{s})$ be an extriangulated category. Then the following statements are equivalent:

\vskip5pt
$(1)$ \ $\mathcal{A}$ is weakly idempotent complete.
\vskip5pt
$(2)$ \ For $f:X\longrightarrow Y$ and $g:Y\longrightarrow Z$, if $gf$ is an $\mathbb{E}$-inflation, then so is $f$.
\vskip5pt
$(2)'$ \ For $f:X\longrightarrow Y$ and $g:Y\longrightarrow Z$, if $gf$ is an $\mathbb{E}$-deflation, then so is $g$.
\vskip5pt
$(3)$ \ The class of $\mathbb{E}$-inflations is closed under retracts.
\vskip5pt
$(3)'$ \ The class of $\mathbb{E}$-deflations is closed under retracts.
\vskip5pt
$(4)$ \ For $i:X\longrightarrow Y$, $Z\in\mathcal{A}$, if $\binom{i}{0}:X\longrightarrow Y\oplus Z$ is an $\mathbb{E}$-inflation, then so is $i$.
\vskip5pt
$(4)'$ \ For $p:X\longrightarrow Y$, $Z\in\mathcal{A}$, if $(p,0):X\oplus Z\longrightarrow Y$ is an $\mathbb{E}$-deflation, then so is $p$.
\vskip5pt

$(5)$ \ \textup{($3\times 3$ Lemma)} \ Suppose that there are four $\mathbb{E}$-triangles $A_1\overset{f_A}{\longrightarrow}A_2\overset{g_A}{\longrightarrow}A_3\overset{\delta_A}{\dashrightarrow}$, $B_1\overset{f_B}{\longrightarrow}B_2\overset{g_B}{\longrightarrow}B_3\overset{\delta_B}{\dashrightarrow}$, $A_2\overset{i_2}{\longrightarrow}B_2\overset{p_2}{\longrightarrow}C_2\overset{\varepsilon_2}{\dashrightarrow}$ and $A_3\overset{i_3}{\longrightarrow}B_3\overset{p_3}{\longrightarrow}C_3\overset{\varepsilon_3}{\dashrightarrow}$ such that $g_Bi_2=i_3g_A$. Then there is a $3\times 3$ diagram of $\mathbb{E}$-triangles
$$\xymatrix@R=0.4cm{
A_1 \ar[r]^{f_A} \ar@{.>}[d]_{i_1} & A_2 \ar[r]^{g_A} \ar[d]^{i_2} & A_3 \ar@{-->}[r]^{\delta_A} \ar[d]^{i_3} & {}\\
B_1 \ar[r]^{f_B} \ar@{.>}[d]_{p_1} & B_2 \ar[r]^{g_B} \ar[d]^{p_2} & B_3 \ar@{-->}[r]^{\delta_B} \ar[d]^{p_3} & {}\\
C_1 \ar@{.>}[r]^{f_C} \ar@{.>}[d]_{\varepsilon_1} & C_2 \ar@{.>}[r]^{g_C} \ar@{-->}[d]^{\varepsilon_2} & C_3 \ar@{-->}[r]^{\delta_C} \ar@{-->}[d]^{\varepsilon_3} & {}\\
{} & {} & {} & {}}$$
\end{prop}

\subsection{\bf Cotorsion pairs and \texorpdfstring{$\mathrm{Ext}$}{Ext}-pairs in extriangulated categories} \ For a class $\mathcal X$ of objects of an extriangulated category $(\mathcal{A},\mathbb{E}, \mathfrak{s})$,  put $\mathcal X^{\bot}: = \{Y\in \mathcal{A}\mid \mathbb{E}(\mathcal{X}, Y)=0\}$, where
$\mathbb{E}(\mathcal{X}, Y)=0$ means that $\mathbb{E}(X, Y)=0$ for all $X\in \mathcal{X}.$ Similarly for $\mathbb{E}(Y, \mathcal{X})=0$ and  ${}^{\bot}\mathcal{X}$.

\begin{defn}\ Let $(\mathcal{A},\mathbb{E},\mathfrak{s})$ be an extriangulated category and $\mathcal{Z}$ a class of objects in $\mathcal{A}$.

\vskip5pt

$(1)$ \ $\mathcal{Z}$ is \emph{closed under cocones of $\mathbb{E}$-deflations}, if for any $\mathbb{E}$-triangle $A\overset{x}{\longrightarrow}B\overset{y}{\longrightarrow}C\overset{\delta}{\dashrightarrow}$ with $B\in\mathcal{Z}$ and $C\in\mathcal{Z}$, one has $A\in\mathcal{Z}$.

\vskip5pt

$(2)$ \ $\mathcal{Z}$ is \emph{closed under cones of $\mathbb{E}$-inflations}, if for any $\mathbb{E}$-triangle $A\overset{x}{\longrightarrow}B\overset{y}{\longrightarrow}C\overset{\delta}{\dashrightarrow}$ with $A\in\mathcal{Z}$ and $B\in\mathcal{Z}$, one has $C\in\mathcal{Z}$.

\vskip5pt

$(3)$ \ $\mathcal{Z}$ is \emph{closed under extensions}, if for any $\mathbb{E}$-triangle $A\overset{x}{\longrightarrow}B\overset{y}{\longrightarrow}C\overset{\delta}{\dashrightarrow}$ with $A\in\mathcal{Z}$ and $C\in\mathcal{Z}$, one has $B\in\mathcal{Z}$.
\end{defn}

\begin{defn}[{\cite[Definition 4.1]{NP}}] \ Let $(\mathcal{A},\mathbb{E}, \mathfrak{s})$ be an extriangulated category. A pair $(\mathcal{X}, \mathcal{Y})$  of classes of objects is a {\it cotorsion pair}, if
$\mathcal{X}={}^{\bot}\mathcal{Y}$ and $\mathcal{Y}=\mathcal{X}^{\bot}$.

\vskip5pt

A cotorsion pair $(\mathcal{X},\mathcal{Y})$ is {\it complete} if for any object $A\in \mathcal{A}$, there are $\mathbb{E}$-triangles
$$
A \longrightarrow Y \longrightarrow X \dashrightarrow,\qquad Y' \longrightarrow  X' \longrightarrow  A\dashrightarrow,
$$
where $Y \in \mathcal{Y},\ X \in \mathcal{X},\ X'\in \mathcal{X}, \ Y'\in \mathcal{Y}$.

\vskip5pt

A cotorsion pair $(\mathcal{X},\mathcal{Y})$ is {\it hereditary} if $\mathcal{X}$ is closed under cocones of $\mathbb{E}$-deflations and $\mathcal{Y}$ is closed under cones of $\mathbb{E}$-inflations.
\end{defn}

\begin{prop}[{\cite[Proposition~2.18]{HZZZ}}]\ Let $(\mathcal{A},\mathbb{E},\mathfrak{s})$ be an extriangulated category and $(\mathcal{X},\mathcal{Y})$ a complete cotorsion pair. Then the following conditions are equivalent:

\vskip5pt

$(1)$ \ $\mathcal{Y}$ is closed under cones of inflations.

\vskip5pt

$(2)$ \ $\mathcal{X}$ is closed under cocones of deflations.

\vskip5pt

$(3)$ \ $(\mathcal{X},\mathcal{Y})$ is hereditary.
\end{prop}

Gillespie has introduced $\mathrm{Ext}$-pairs in exact categories \cite[Definition~2.2]{Gil}. We extend this definition to extriangulated categories.

\begin{defn}\label{defn_Ext_pair} \ Let $(\mathcal{A},\mathbb{E}, \mathfrak{s})$ be an extriangulated category. A pair $(\mathcal{X}, \mathcal{Y})$  of classes of objects is an {\it $\mathrm{Ext}$-pair}, if it satisfies 

\vskip5pt

(1) \ $\mathbb{E}(\mathcal{X},\mathcal{Y})=0$, i.e., $\mathbb{E}(X,Y)=0$ for all $X \in \mathcal{X}$ and $Y \in \mathcal{Y}$.

\vskip5pt

(2) \ Both classes $\mathcal{X}$ and $\mathcal{Y}$ contain the zero object $0$.

\vskip5pt

(3) \ Both classes $\mathcal{X}$ and $\mathcal{Y}$ are closed under extensions. 

\vskip5pt

An $\mathrm{Ext}$-pair $(\mathcal{X},\mathcal{Y})$ is {\it complete} if for any object $A\in \mathcal{A}$, there are $\mathbb{E}$-triangles
$$
A \longrightarrow Y \longrightarrow X \dashrightarrow,\qquad Y' \longrightarrow  X' \longrightarrow  A\dashrightarrow,
$$
where $Y \in \mathcal{Y},\ X \in \mathcal{X},\ X'\in \mathcal{X}, \ Y'\in \mathcal{Y}$.
\end{defn}

The following proposition is well-known.

\begin{prop}\ Let $(\mathcal{A},\mathbb{E}, \mathfrak{s})$ be an extriangulated category. A complete $\mathrm{Ext}$-pair $(\mathcal{X},\mathcal{Y})$ is a cotorsion pair if and only if $\mathcal{X}$ and $\mathcal{Y}$ are closed under direct summands.
\end{prop}

\section{\bf weak classical model structures}

\subsection{\bf Definitions and properties}
\begin{defn}[{\cite[I.1]{Q1}}]\label{defn_classical_model_structure} A \emph{classical model structure}, which we also call a \emph{not necessarily closed} \emph{model structure}, on a category $\mathcal{M}$ is a triple $(\mathrm{CoFib},\mathrm{Fib},\mathrm{Weq})$ of classes of morphisms, in which the morphisms are called \emph{cofibrations, fibrations, weak equivalences}, respectively, satisfying the following axioms:

\vskip5pt

(M1) (Lifting Axiom) \  Given a commutative square
$$\xymatrix@R=0.4cm{A\ar[r]^-a \ar[d]_-i & X \ar[d]^-p \\
B\ar[r]^-b \ar@{.>}[ru]^-s & Y }$$
with  $i\in \mathrm{CoFib}$ and $p\in \mathrm{Fib}$, if either $i\in \mathrm{Weq}$ or $p\in\mathrm{Weq}$, then there exists a morphism $s: B\longrightarrow X$ such that $a=si,\ b=ps$.

\vskip5pt

(M2) (Factorization Axiom) \  Any morphism $f:X\longrightarrow Y$ has two factorizations  \ $f=pi = qj$, where $i\in \mathrm{CoFib}\cap\mathrm{Weq}, \ p\in \mathrm{Fib}$,   $j\in \mathrm{CoFib}$ and $q\in\mathrm{Fib}\cap\mathrm{Weq}$.

\vskip5pt

(M3) \ Both $\mathrm{Fib}$ and $\mathrm{CoFib}$ are closed under compositions. Isomorphisms are both fibrations and cofibrations.

\vskip5pt

Fibrations are closed under pullback, i.e., given a pullback square
\begin{equation}\label{eq_pullback}\ 
\xymatrix@R=0.5cm{\bullet \ar@{.>}[r] \ar@{.>}[d]_{p'} & \bullet \ar[d]^p \\ \bullet \ar[r] & \bullet}
\end{equation}
with $p\in \mathrm{Fib}$, then $p'\in \mathrm{Fib}$. Cofibrations are closed under pushout, i.e., given a pushout square
\begin{equation}\label{eq_pushout}\ 
\xymatrix@R=0.5cm{\bullet \ar[r]^i \ar[d] & \bullet \ar@{.>}[d] \\ \bullet \ar@{.>}[r]^{i'} & \bullet}
\end{equation}
with $i\in \mathrm{CoFib}$, then $i'\in \mathrm{CoFib}$. 

\vskip5pt

(M4) \ For any pullback square as \eqref{eq_pullback}, if $p \in \mathrm{Fib}\cap \mathrm{Weq}$, then $p' \in \mathrm{Fib}\cap \mathrm{Weq}$.

\vskip5pt

For any pushout square as \eqref{eq_pushout}, if $i \in \mathrm{CoFib}\cap \mathrm{Weq}$, then $i' \in \mathrm{CoFib}\cap \mathrm{Weq}$.

\vskip5pt

(M5) \ Let $X\stackrel f \longrightarrow Y\stackrel g \longrightarrow Z$ be morphisms in $\mathcal{M}$. If two of the morphisms $f,\ g,\ gf$ are weak equivalences, then so is the third (This is called the ``two out of three'' property of weak equivalences). Any isomorphism is a weak equivalence.

\vskip5pt
\end{defn}

We introduce the following notion of \emph{weak classical model structure}.
\begin{defn}[weak classical model structure]\label{defn_weakly_classical_model_structure}\ A \emph{weak classical model structure} on a category $\mathcal{M}$ is a triple $(\mathrm{CoFib},\mathrm{Fib},\mathrm{Weq})$ of classes of morphisms, in which the morphisms are called \emph{cofibrations, fibrations, weak equivalences}, respectively, satisfying the axioms (M1),(M2),(M5) above and the following axioms $\rm (M3')$ and $\rm (M4')$.

\vskip5pt

$\rm (M3')$ \ Both $\mathrm{Fib}$ and $\mathrm{CoFib}$ are closed under compositions. Isomorphisms are both fibrations and cofibrations.

\vskip5pt

Fibrations are closed under finite products, i.e., given morphisms $f:A \longrightarrow B$ and $g:X\longrightarrow Y$, if $A \times X$ and $B \times Y$ exists and $f,\ g \in \mathrm{Fib}$, then $f \times g:A \times X \longrightarrow B\times Y$ is a fibration.

\vskip5pt

Cofibrations are closed under finite coproducts, i.e., given morphisms $f:A \longrightarrow B$ and $g:X\longrightarrow Y$, if $A \oplus X$ and $B \oplus Y$ exists and $f,\ g \in \mathrm{CoFib}$, then $f \oplus g:A \oplus X \longrightarrow B\oplus Y$ is a cofibration.

\vskip5pt

$\rm (M4')$ \ $\mathrm{Fib}\cap \mathrm{Weq}$ are closed under finite products. $\mathrm{CoFib}\cap \mathrm{Weq}$ are closed under finite coproducts.

\vskip5pt

Set $\mathrm{TCoFib}:=\mathrm{CoFib}\cap \mathrm{Weq}$  and $\mathrm{TFib}:=\mathrm{Fib}\cap \mathrm{Weq}$. Morphisms in $\mathrm{TCoFib}$ and in $\mathrm{TFib}$ are respectively called {\it trivial cofibrations} and {\it trivial fibrations}.
\end{defn}

\begin{irem}\label{rem_weakly_classical_model_structure}\ The authors introduced the notion of weak classical model structure for three reasons.
First, Theorem~\ref{thm_FTOCMS}, Corollary~\ref{cor_add_quotient_conjecture} and Theorem~\ref{thm_main} all hold for weak classical model structures. 
Second, both of Theorem~\ref{thm_Hovey_Correspond_extri_cat} and Theorem~\ref{thm_HZZZ_noWIC} has nice formulation for weak classical model structure, and both of the constructions in the ``if'' direction of the two theorems can not obtain classical model structure in general.
Third, the authors have noticed that a Frobenius extriangulated category naturally admits an exact weak classical model structure (see Theorem~\ref{thm_Frobenius_extri_cat}), which is not classical model structure in general, see Example~\ref{sec_Frobenius}. Actually, we see that the axioms $\rm (M3')$, $\rm (M4')$ fits the extriangulated categories better than the axioms $\rm (M3)$ and $\rm (M4)$.
\end{irem}

The following proposition shows that a classical model structure is always weak classical. Conversely, a weak classical model structure is not necessarily classical, see Example~\ref{sec_Frobenius}.

\begin{prop}\label{lem_cofib_closed_coproduct} \ Let $(\mathrm{CoFib}, \mathrm{Fib}, \mathrm{Weq})$ be a classical model structure on category $\mathcal{M}$. Then
\vskip5pt
$(1)$ \ $\mathrm{CoFib}$ and $\mathrm{CoFib}\cap \mathrm{Weq}$ are closed under finite coproducts.
\vskip5pt
$(2)$ \ $\mathrm{Fib}$ and $\mathrm{Fib}\cap \mathrm{Weq}$ are closed under finite products.
\end{prop}
\begin{proof} \ Take $f:A\longrightarrow B$ and $g:X\longrightarrow Y$ in $\mathcal{M}$. Suppose that $A \oplus X$ and $B \oplus Y$ exist.  
By the universal property of coproduct, one has the following pushout squares
$$\xymatrix@R=0.5cm@C=0.8cm{ A \ar[r]^f \ar[d]_{e_A} & B \ar[d]^{e_B}\\ A\oplus X \ar[r]^{f \oplus \mathrm{Id}_X} & B\oplus X } 
\qquad \qquad
\xymatrix@R=0.5cm@C=0.8cm{ X \ar[r]^g \ar[d]_{e_X} & Y \ar[d]^{e_Y}\\ B\oplus X \ar[r]^{\mathrm{Id}_B \oplus g} & B\oplus Y}$$
If $f,\ g\in \mathrm{CoFib}$, by (M3), $f\oplus\mathrm{Id}_X$ and $\mathrm{Id}_B \oplus g$ are cofibrations. Since $f\oplus g=(\mathrm{Id}_B \oplus g) \circ(f\oplus\mathrm{Id}_X)$, by (M3), $f\oplus g\in \mathrm{CoFib}$. If $f,\ g\in \mathrm{CoFib}\cap \mathrm{Weq}$, by (M4), $f\oplus\mathrm{Id}_X, \ \mathrm{Id}_B \oplus g \in \mathrm{CoFib}\cap \mathrm{Weq}$. Since $f\oplus g=(\mathrm{Id}_B \oplus g) \circ(f\oplus\mathrm{Id}_X)$, by (M3) and (M5), $f\oplus g\in \mathrm{CoFib}\cap \mathrm{Weq}$.

\vskip5pt

Dually, $\mathrm{Fib}$ and $\mathrm{Fib}\cap \mathrm{Weq}$ are closed under finite products.
\end{proof}

A morphism $f:X\longrightarrow Y$ is a {\it retract} of a morphism $g:X'\longrightarrow Y'$, provided that there is a commutative diagram
\[\xymatrix@R=0.4cm{X \ar[r]^{\varphi_1} \ar[d]_{f} & X' \ar[r]^{\psi_1} \ar[d]_{g} & X \ar[d]^{f} \\ Y \ar[r]^{\varphi_2} & Y' \ar[r]^{\psi_2}& Y}\]
such that $\psi_1\varphi_1=\mathrm{Id}_X$, $\psi_2\varphi_2=\mathrm{Id}_Y$.

\vskip5pt

The modern definition of a model structure often refers to what Quillen called a \emph{closed model structure}, see the following definition.

\begin{defn}[{\cite{Q1, Q2}}]\label{defn_closed_model_structure} \ A (\emph{closed}) \emph{model structure} on a category $\mathcal{M}$ is a triple $(\mathrm{CoFib}, \mathrm{Fib}, \mathrm{Weq})$ of classes of morphisms, satisfying (M1), (M2), (M5) and  

\vskip5pt

(Retracts Axiom) \ Cofibrations, fibrations and weak equivalences are closed under retracts.

\end{defn}

It is known that a (closed) model structure is always a classical model structure \cite{Q1}, and hence is weak classical. 

\begin{prop}\label{prop_Wek_TFib_TCoFib} \ Let $(\mathrm{CoFib}, \mathrm{Fib}, \mathrm{Weq})$ be a weak classical model structure on category $\mathcal{M}$. Then $\mathrm{Weq}=\mathrm{TFib}\circ\mathrm{TCoFib}.$
\end{prop}
\begin{proof} \ By (M5), one has $\mathrm{TFib}\circ\mathrm{TCoFib}\subseteq \mathrm{Weq}$. If $f\in \mathrm{Weq}$, by (M2), $f=pi$ with $i\in\mathrm{TCoFib}$, $p\in\mathrm{Fib}$. Apply (M5), one gets $p\in\mathrm{Weq}$ and hence $p\in \mathrm{TFib}$.
\end{proof}

Let $(\mathrm{CoFib}, \mathrm{Fib}, \mathrm{Weq})$ be a weak classical model structure on a category $\mathcal{M}$ with zero object. 
An object $X$ is {\it cofibrant}, if $0 \longrightarrow X$ is a cofibration. Denote by $\mathcal{C}$ the class of cofibrant objects.
An object $Y$ is {\it fibrant}, if $Y \longrightarrow 0$ is a fibration. Denote by $\mathcal{F}$ the class of fibrant objects.
An object $W$ is a {\it trivial object} if $0 \longrightarrow W$ is a weak equivalence, or equivalently, $W \longrightarrow 0$ is a weak equivalence. Denote by $\mathcal{W}$ the class of trivial objects.

\begin{prop}\label{prop_objects_closed_coproduct}\ Let $(\mathrm{CoFib}, \mathrm{Fib}, \mathrm{Weq})$ be a weak classical model structure on category $\mathcal{M}$ with zero object. Then 
\vskip5pt
$(1)$ \ $\mathcal{C}$ and $\mathcal{C}\cap\mathcal{W}$ are closed under finite coproducts. 
\vskip5pt
$(2)$ \ $\mathcal{F}$ and $\mathcal{F}\cap\mathcal{W}$ are closed under finite products.
\end{prop}

\subsection{\bf Fundamental Theorem of Classical Model Structures} \ The \emph{homotopy category} $\mathrm{Ho}(\mathcal{M})$ of a weak classical model structure $(\mathrm{CoFib}, \mathrm{Fib}, \mathrm{Weq})$ on a category $\mathcal{M}$, is the localization category $\mathcal{M}[\mathrm{Weq}^{-1}]$. Denote by $\gamma:\mathcal{M}\longrightarrow \mathrm{Ho}(\mathcal{M})$ the localization functor.

\vskip5pt

The following theorem has been obtained by Quillen \cite{Q1} for classical model categories; and by Egger \cite{Egg} for (closed) model structures on pointed category with finite coproducts and finite products. Our proof here modifies the original proof of Quillen by using Egger's lemma.

\begin{thm}[Fundamental Theorem of weak classical Model Structures]\label{thm_FTOCMS}
Let $\mathcal{M}$ be a pointed category with finite coproducts and finite products, $(\mathrm{CoFib}, \mathrm{Fib}, \mathrm{Weq})$ a weak classical model structure on $\mathcal{M}$. Then the compositions of the embedding $\mathcal{C}\cap\mathcal{F}\hookrightarrow \mathcal{M}$ and the localization functor $\mathcal{M}\longrightarrow \mathrm{Ho}(\mathcal{M})$ induces an equivalence $\mathcal{C}\cap\mathcal{F}/_\sim \cong \mathrm{Ho}(\mathcal{M})$.
\end{thm}

Next we give a detailed proof of Theorem \ref{thm_FTOCMS}. Let $\mathcal{M}$ be a pointed category with finite coproducts and finite products, $(\mathrm{CoFib}, \mathrm{Fib}, \mathrm{Weq})$ a weak classical model structure on $\mathcal{M}$.

\begin{defn-lem}\cite[Definition~3, Definition~4, Lemma~1, Lemma~2]{Q1}\label{defn_left_homotopy} \ Let $f,\ g\in\operatorname{Hom}_{\mathcal{M}}(A,B)$. Then the following are equivalent.

\vskip5pt

$(1)$ \ There is a commutative diagram
\[\xymatrix@C=4em{
 A\oplus A\ar[r]^-{(f,g)}\ar[d]_{(1,1)}
       \ar[dr]^-{(\partial_0,\partial_1)} & B\\
 A & \widetilde A\ar[l]_{\sigma}\ar[u]_{h}
}\]
such that $\sigma$ is a weak equivalence.

\vskip5pt

$(2)$ \ There is a commutative diagram
\[\xymatrix@C=4em{
 A\oplus A\ar[r]^-{(f,g)}\ar[d]_{(1,1)}
       \ar[dr]^-{(\partial_0,\partial_1)} & B\\
 A & \widetilde A\ar[l]_{\sigma}\ar[u]_{h}
}\]
such that $\sigma$ is a weak equivalence and $(\partial_0,\partial_1)$ is a cofibration.

\vskip5pt

If this is the case, one says that $f$ is left homotopic to $g$, and denote it by $f\overset{l}{\sim}g$; and when $(\partial_0,\partial_1)$ is a cofibration, then $h:\widetilde A\longrightarrow B$ is called a left homotopy from $f$ to $g$.

\vskip5pt

Moreover, if $A$ is a cofibrant object and if $(\partial_0,\partial_1)$ is a cofibration, then $\partial_0$ and $\partial_1$ are trivial cofibrations.
\end{defn-lem}

\begin{proof}
It suffices to prove \textup{(1)}$\Longrightarrow$\textup{(2)}. Suppose that there is a commutative diagram
\[\xymatrix@C=4em{
 A\oplus A\ar[r]^-{(f,g)}\ar[d]_{(1,1)}
       \ar[dr]^-{(\partial_0,\partial_1)} & B\\
 A & \widetilde A\ar[l]_{\sigma}\ar[u]_{H}}\]
where $\sigma\in \mathrm{Weq}$. By (M2), factor $(\partial_0,\partial_1)$ as $A\oplus A\xrightarrow{(\partial'_0,\partial'_1)}A'\xrightarrow{\rho}\widetilde A$, where $(\partial'_0,\partial '_1)\in\mathrm{CoFib}$ and $\rho\in \mathrm{TFib}$. By (M5), $\sigma'=\sigma\rho$ is a weak equivalence. Hence there is a commutative diagram
\[\xymatrix@C=4em{
 A\oplus A\ar[r]^-{(f,g)}\ar[d]_{(1,1)}
       \ar[dr]^-{(\partial'_0,\partial'_1)} & B\\
 A & A'\ar[l]_{\sigma'}\ar[u]_{h=H\rho}}\]
where $\sigma'$ is a weak equivalence and $(\partial'_0,\partial'_1)$ is a cofibration.

\vskip5pt

If $A$ is a cofibrant object, then $0\longrightarrow A$ is a cofibration, and hence by $\rm (M3')$, $\binom{1}{0}:A\longrightarrow A\oplus A$ is also cofibration. Thus by $\rm (M3')$, $\partial_0=(\partial_0,\partial_1)\binom{1}{0}$ is also a cofibration. It follows from the commutative diagram
\[\xymatrix@C=3em{
 A\oplus A\ar[d]_{(1,1)}\ar[dr]^{(\partial_0,\partial_1)}&\\
 A&\widetilde A\ar[l]_{\sigma}}\] 
that $\sigma\partial_0=\operatorname{Id}_A$. By (M5), $\partial_0$ is a weak equivalence, and hence a trivial cofibration. Similarly, $\partial_1$ is also a trivial cofibration.
\end{proof}

Dually, one has the following Definition-Lemma.

\begin{defn-lem}\cite[Definition~3, Definition~4, Lemma~1, Lemma~2]{Q1}\label{lem_right_homotopy}\ Let $f,\  g\in\operatorname{Hom}_{\mathcal{M}}(A,B)$. Then the following are equivalent.

\vskip5pt

$(1)$ \ There is a commutative diagram
\[\xymatrix@C=4em{
 \widetilde B\ar[dr]^-{\binom{d_0}{d_1}}&
 B\ar[l]_{s}\ar[d]^-{\binom{1}{1}}\\
 A\ar[u]^{k}\ar[r]^-{\binom{f}{g}}&B\times B
}\]
such that $s$ is a weak equivalence.

\vskip5pt

$(2)$ \ There is a commutative diagram
\[\xymatrix@C=4em{
 \widetilde B\ar[dr]^-{\binom{d_0}{d_1}}&
 B\ar[l]_{s}\ar[d]^-{\binom{1}{1}}\\
 A\ar[u]^{k}\ar[r]^-{\binom{f}{g}}&B\times B }\]
such that $s$ is a weak equivalence and $\binom{d_0}{d_1}$ is a fibration.

\vskip5pt

If this is the case, one says that $f$ is right homotopic to $g$ and denote it by $f\overset{r}{\sim}g$; and when $\binom{d_0}{d_1}$ is a fibration, then $k:A\longrightarrow\widetilde B$ is called a right homotopy from $f$ to $g$.

\vskip5pt

Moreover, if $B$ is a fibrant object and if $\binom{d_0}{d_1}$ is a fibration, then $d_0$ and $d_1$ are trivial fibrations.
\end{defn-lem}

The following lemma is from J. M. Egger \cite{Egg}.

\begin{lem}[{\cite[Lemma~3.1]{Egg}}]\label{lem_Egg}
Let $\alpha, \ \beta,\ \gamma\in \mathrm{Hom}_{\mathcal{M}}(A, B)$. Suppose that $\alpha\overset{l}{\sim}\beta\overset{r}{\sim}\gamma$.  

\vskip5pt

$(1)$ \ If $B$ is a fibrant object, then $\alpha\overset{l}{\sim}\gamma.$

\vskip5pt

$(2)$ \ If $A$ is a cofibrant object, then $\alpha\overset{r}{\sim}\gamma$.

\end{lem}

\begin{proof}
(1) If $B$ is a fibrant object, since $\beta\overset{r}{\sim}\gamma$, there is a commutative diagram in $\mathcal{M}$
$$\xymatrix{\widetilde{C} \ar[rrd]^-{\binom{d_0}{d_1}} && B \ar[d]^-{\binom{1}{1}} \ar[ll]_{s}\\ A \ar[u]^{k}\ar[rr]^-{\binom{\beta}{\gamma}} && B\times B}$$
such that $s\in \mathrm{Weq}$, $\binom{d_0}{d_1}\in \mathrm{Fib}$, and $d_0,\ d_1 \in \mathrm{TFib}$. 
Since $\alpha \overset{l}{\sim} \beta$, there is a commutative diagram
$$\xymatrix{A\oplus A \ar[rr]^-{(\alpha,\beta)} \ar[d]_{(1,1)} \ar[rrd]^-{(\partial_0,\partial_1)} & & B\\ A & & C\ar[u]_{h}\ar[ll]_{\sigma}}$$
such that $\sigma \in \mathrm{Weq}$ and $(\partial_0,\partial_1)\in \mathrm{CoFib}$. Consider the diagram of morphisms in $\mathcal{M}$
$$
\xymatrix{A \oplus A \ar[r]^-{(s \alpha,k)}\ar[d]_{(\partial_0,\partial_1)} & \widetilde{C} \ar[d]^{d_0}\\ C \ar@{.>}[ru]^-{\delta} \ar[r]^h & B}$$
Since $d_0(s \alpha, k)=(d_0 s \alpha, d_0 k)=(\alpha,\beta)=h(\partial_0,\partial_1)$, $(\partial_0,\partial_1)\in \mathrm{CoFib}$, and $d_0\in \mathrm{TFib}$, it follows from (M1) that there exists a morphism $\delta: C \to \widetilde{C}$ such that the diagram above commutes. Since $d_1 \delta(\partial_0,\partial_1)=d_1 (s \alpha, k)=(d_1 s \alpha, d_1 k)=(\alpha, \gamma)$, one has the following commutative diagram
$$
\xymatrix{A\oplus A \ar[rr]^-{(\alpha,\gamma)} \ar[d]_{(1,1)} \ar[rrd]^-{(\partial_0,\partial_1)} & & B\\ A & & C\ar[u]_{d_1 \delta}\ar[ll]_{\sigma}}
$$
and hence $\alpha \overset{l}{\sim} \gamma$.

\vskip5pt

(2) If $A$ is a cofibrant object, since $\alpha\overset{l}{\sim}\beta$, there is a commutative diagram in $\mathcal{M}$
$$
\xymatrix{
 A\oplus A \ar[rr]^-{(\alpha,\beta)} \ar[d]_{(1,1)}
    \ar[rrd]^-{(\partial_0,\partial_1)} && B\\
 A && C\ar[u]_{h}\ar[ll]_{\sigma}
}
$$
such that $\sigma\in\mathrm{Weq}$, $(\partial_0,\partial_1)\in\mathrm{CoFib}$, and $\partial_1\in\mathrm{TCoFib}$. Since $\beta\overset{r}{\sim}\gamma$, there is a commutative diagram
$$
\xymatrix{
 \widetilde{C}\ar[rrd]^-{\binom{d_0}{d_1}}
 && B\ar[d]^-{\binom{1}{1}}\ar[ll]_{s}\\
 A\ar[u]^{k}\ar[rr]^-{\binom{\beta}{\gamma}}
 && B\times B
}
$$
such that $s\in\mathrm{Weq}$ and $\binom{d_0}{d_1}\in\mathrm{Fib}$. Consider the diagram of morphisms in $\mathcal{M}$
$$
\xymatrix{
 A\ar[rr]^-{k}\ar[d]_{\partial_1}
 && \widetilde{C}\ar[d]^-{\binom{d_0}{d_1}}\\
 C\ar[rr]^-{\binom{h}{\gamma\sigma}}
   \ar@{.>}[rru]^-{\delta}
 && B\times B
}
$$
Since
$\binom{h}{\gamma\sigma}\partial_1
=\binom{h\partial_1}{\gamma\sigma\partial_1}
=\binom{\beta}{\gamma}
=\binom{d_0}{d_1}k$,
$\partial_1\in\mathrm{TCoFib}$, and $\binom{d_0}{d_1}\in\mathrm{Fib}$, it follows from (M1) that there exists a morphism $\delta:C\to\widetilde{C}$ such that the diagram above commutes. Since
$\binom{d_0}{d_1}\delta\partial_0
=\binom{h}{\gamma\sigma}\partial_0
=\binom{h\partial_0}{\gamma\sigma\partial_0}
=\binom{\alpha}{\gamma}$,
one has the following commutative diagram
$$\xymatrix{
\widetilde{C}\ar[rrd]^-{\binom{d_0}{d_1}}
 && B\ar[d]^-{\binom{1}{1}}\ar[ll]_{s}\\
 A\ar[u]^{\delta\partial_0}
   \ar[rr]^-{\binom{\alpha}{\gamma}}
 && B\times B}$$
and hence $\alpha\overset{r}{\sim}\gamma$.
\end{proof}

\begin{lem}[{\cite[Lemma~5]{Q1}}]\label{lem_homotopy_relation_ideal}
$(1)$ \ Let $A$ be a cofibrant object and $f,\ g\in\operatorname{Hom}_{\mathcal{M}}(A,B)$. Then

\vskip5pt

$(\rm i)$ \ $f\overset{l}{\sim}g\Longrightarrow f\overset{r}{\sim}g$.

\vskip5pt

$(\rm ii)$ \ If $f\overset{r}{\sim}g$, then there is a right homotopy $k: A
\longrightarrow \widetilde{B}$ from $f$ to $g$ such that $s: B\longrightarrow \widetilde{B}$ is a trivial cofibration, see the following commutative diagram
\[\xymatrix@C=3em{
 \widetilde B\ar[dr]^-{\binom{d_0}{d_1}}&
 B\ar[l]_{s}\ar[d]^-{\binom{1}{1}}\\
 A\ar[u]^{k}\ar[r]^-{\binom{f}{g}}&B\times B }\]

\vskip5pt
$(\rm iii)$ \ If $u\in\operatorname{Hom}_{\mathcal{M}}(B,C)$, then 
$f\overset{r}{\sim}g\Longrightarrow uf\overset{r}{\sim}ug$.

\vskip5pt
$(\rm iv)$ \ If $v\in\operatorname{Hom}_{\mathcal{M}}(C,A)$, then $f\overset{r}{\sim}g\Longrightarrow fv\overset{r}{\sim}gv$ $($here ``$A$ is cofibrant'' is not necessary$)$.

\vskip5pt
$(1')$ \ Let $B$ be a fibrant object and $f,\ g\in\operatorname{Hom}_{\mathcal{M}}(A,B)$. Then

\vskip5pt
$(\rm i)$ \ $f\overset{r}{\sim}g\Longrightarrow f\overset{l}{\sim}g$.

\vskip5pt
$(\rm ii)$ \ If $f\overset{l}{\sim}g$, then there is a left homotopy $h:\widetilde{A}\longrightarrow B$ from $f$ to $g$ such that $\sigma:\widetilde{A}\longrightarrow A$ is a trivial fibration, see the following commutative diagram
\[\xymatrix@C=4em{
 A\oplus A\ar[r]^-{(f,g)}\ar[d]_{(1,1)}
       \ar[dr]^-{(\partial_0,\partial_1)} & B\\
 A & \widetilde A\ar[l]_{\sigma}\ar[u]_{h}
}\]

\vskip5pt
$(\rm iii)$ \ If $u\in\operatorname{Hom}_{\mathcal{M}}(C,A)$, then
$f\overset{l}{\sim}g\Longrightarrow fu\overset{l}{\sim}gu$.

\vskip5pt
$(\rm iv)$ \ If $v\in\operatorname{Hom}_{\mathcal{M}}(B,C)$, then $f\overset{l}{\sim}g\Longrightarrow vf\overset{l}{\sim}vg$ $($here ``$B$ is fibrant'' is not necessary$)$.
\end{lem}
\begin{proof} \ $(1)(\rm i)$ is direct from Lemma~\ref{lem_Egg}. 

\vskip5pt
$(\rm ii)$ \ If $f\overset{r}{\sim}g$, then by Definition--Lemma~\ref{defn_left_homotopy}(2), there is a commutative diagram
\[\xymatrix@C=4em{
 B_1\ar[dr]^-{\binom{d_0'}{d_1'}}&
 B\ar[l]_{s'}\ar[d]^-{\binom{1}{1}}\\
 A\ar[u]^{k'}\ar[r]^-{\binom{f}{g}}&B\times B }\]
such that $s\in\mathrm{Weq}$, $\binom{d_0'}{d_1'}\in\mathrm{Fib}$. By Proposition~\ref{prop_Wek_TFib_TCoFib}, factor $s'$ by $B\overset{s}{\longrightarrow}\widetilde{B}\overset{\rho}{\longrightarrow}B_1 $, where $s\in \mathrm{TCoFib}$ and $\rho\in\mathrm{TFib}$. Let $\binom{d_0}{d_1}=\binom{d_0'}{d_1'}\rho:\widetilde{B}\longrightarrow B\times B$. By $\rm (M3')$, $\binom{d_0}{d_1}$ is a fibration. By (M1) there exists a morphism $k:A\longrightarrow\widetilde{B}$ such that the following diagram commutes
\[\xymatrix@R=0.4cm{0 \ar[r] \ar[d] & \widetilde{B} \ar[d]^{\rho} \\ A \ar@{.>}[ur]^{k} \ar[r]^{k'} & B_1} \]
Hence there is a commutative diagram 
\[\xymatrix@C=3em{
 \widetilde B\ar[dr]^-{\binom{d_0}{d_1}}&
 B\ar[l]_{s}\ar[d]^-{\binom{1}{1}}\\
 A\ar[u]^{k}\ar[r]^-{\binom{f}{g}}&B\times B }\]
such that $s\in \mathrm{TCoFib}$.

\vskip5pt
$(\rm iii)$ \ It follows from (ii) that there is a commutative diagram
\[\xymatrix@C=3em{
 \widetilde B\ar[dr]^-{\binom{d_0}{d_1}}&
 B\ar[l]_{s}\ar[d]^-{\binom{1}{1}}\\
 A\ar[u]^{k}\ar[r]^-{\binom{f}{g}}&B\times B
}\]
such that $s\in \mathrm{TCoFib}$. By (M2), factor $\binom{1}{1}:C\longrightarrow C\times C$ as $\binom{1}{1}=\binom{d_0'}{d_1'}s'$, where $s':C\longrightarrow\widetilde C$ is a trivial cofibration and $\binom{d_0'}{d_1'}:\widetilde C\longrightarrow C\times C$ is a fibration. Since $s$ is a trivial cofibration, by (M1) there exists a morphism $\varphi:\widetilde B\longrightarrow\widetilde C$ making the following diagram commute.
\[\xymatrix@C=4em{
 B\ar[r]^{s'u}\ar[d]_{s}&\widetilde C\ar[d]^-{\binom{d_0'}{d_1'}}\\
 \widetilde B\ar[r]^-{\binom{ud_0}{ud_1}}\ar@{.>}[ur]^{\varphi}&C\times C
}\]
Hence there is a commutative diagram
\[\xymatrix@C=3em{
 \widetilde C\ar[dr]^-{\binom{d_0'}{d_1'}}&
 C\ar[l]_{s'}\ar[d]^-{\binom{1}{1}}\\
 A\ar[u]^{\varphi k}\ar[r]^-{\binom{uf}{ug}}&C\times C}\]
that is, $uf\overset{r}{\sim}ug$.

\vskip5pt
$(\rm iv)$ follows directly from the definition.

\vskip5pt
$(1')$ \ $(\rm i)(\rm ii)(\rm iii)(\rm iv)$ can all be proved dually.
\end{proof}

Let $\mathcal{C}$, $\mathcal{F}$ and $\mathcal{C}\cap \mathcal{F}$ be the full subcategories of $\mathcal{M}$ consisting of cofibrant objects, fibrant objects and cofibrant-fibrant objects, respectively. 

\vskip5pt

By Lemma~\ref{lem_homotopy_relation_ideal}(1)$(\rm iii)(\rm iv)$, the equivalence relation generated by the right homotopy relation $\overset{r}{\sim}$ is an equivalence relation ideal of $\mathcal{C}$. Denote the corresponding quotient category by $\mathcal{C}/_{\overset{r}{\sim}}$. 

\vskip5pt

By Lemma~\ref{lem_homotopy_relation_ideal}$(1')(\rm iii)(\rm iv)$, the equivalence relation generated by the left homotopy relation $\overset{l}{\sim}$ is an equivalence relation ideal of $\mathcal{F}$. Denote the corresponding quotient category by $\mathcal{F}/_{\overset{l}{\sim}}$.

\vskip5pt

By Lemma~\ref{lem_Egg}, $\overset{l}{\sim}$ and $\overset{r}{\sim}$ coincide and is an equivalence relation on $\mathcal{C}\cap \mathcal{F}$, which is denoted by $\sim$. By Lemma~\ref{lem_homotopy_relation_ideal}, the equivalence relation $\sim$ is an equivalence relation ideal of $\mathcal{C}\cap \mathcal{F}$.  Denote the corresponding quotient category by $\mathcal{C}\cap \mathcal{F}/_\sim$. Denote by $\pi(A,B)$ the Hom sets of $\mathcal{C}\cap \mathcal{F}/_\sim$.

\begin{lem}\label{lem_functor_sends_weq_to_iso}\cite[Lemma~8]{Q1} \ Let $F:\mathcal{M}\longrightarrow\mathcal{B}$ be a functor that sends weak equivalences to isomorphisms in $\mathcal{B}$. 
If $f\overset{l}{\sim}g$ or $f\overset{r}{\sim}g$, then $F(f)=F(g)$.
\end{lem}

\begin{proof} \ If $f\overset{l}{\sim}g$, then there is a commutative diagram
\[\xymatrix@C=4em{
 A\oplus A \ar[r]^-{(f,g)} \ar[d]_{(1,1)}
    \ar[dr]^-{(\partial_0,\partial_1)} & B\\
 A & \widetilde A\ar[l]_{\sigma}\ar[u]_{h}}\]
where $\sigma\in \mathrm{Weq}$ and $(\partial_0,\partial_1)\in \mathrm{CoFib}$. 
Thus $F(\sigma)$ is an isomorphism. 
Since $F(\sigma)F(\partial_0)=F(\sigma)F(\partial_1)=\operatorname{Id}_{F(A)}$, one has $F(\partial_0)=F(\partial_1)$ and then $F(f)=F(h)F(\partial_0)=F(h)F(\partial_1)=F(g)$.

\vskip5pt

If $f\overset{r}{\sim}g$, then $F(f)=F(g)$ follows similarly.
\end{proof}

By Lemma~\ref{lem_functor_sends_weq_to_iso}, the composition of the embedding $(\mathcal{C}\cap\mathcal{F})\hookrightarrow \mathcal{M}$ and the localization functor $\gamma:\mathcal{M}\longrightarrow\operatorname{Ho}(\mathcal{M})$ induces the canonical functor $\overline\gamma:\mathcal{C}\cap\mathcal{F}/_\sim\longrightarrow\operatorname{Ho}(\mathcal{M})$. To prove Theorem~\ref{thm_FTOCMS}, which asserts that $\overline{\gamma}$ is an equivalence, we need the following lemma.

\begin{lem}\cite[Lemma~7]{Q1}\label{lem_homotopy_lifting}\ $(1)$ \ Let $A$ be a cofibrant object and $p:X\longrightarrow Y$ a trivial fibration. Then $p$ induces a bijection $p_*:\pi^l(A,X)\xrightarrow{\cong}\pi^l(A,Y)$

\vskip5pt

$(1')$ \ Let $B$ be a fibrant object and $p:X\longrightarrow Y$ a trivial cofibration. Then $p$ induces a bijection
$p^*:\pi^r(Y,B)\xrightarrow{\cong}\pi^r(X,B).$

\vskip5pt

$(2)$ \ The canonical functor $\pi:\mathcal{C}\cap\mathcal{F}\longrightarrow\mathcal{C}\cap\mathcal{F}/_\sim$ sends trivial fibrations in $\mathcal{C}\cap\mathcal{F}$ to isomorphisms in $\mathcal{C}\cap\mathcal{F}/_\sim$.

\vskip5pt
$(2')$ \ The canonical functor $\pi:\mathcal{C}\cap\mathcal{F}\longrightarrow\mathcal{C}\cap\mathcal{F}/_\sim$ sends trivial cofibrations in $\mathcal{C}\cap\mathcal{F}$ to isomorphisms in $\mathcal{C}\cap\mathcal{F}/_\sim$.

\vskip5pt
$(3)$ \ The canonical functor $\pi:\mathcal{C}\cap\mathcal{F}\longrightarrow\mathcal{C}\cap\mathcal{F}/_\sim$ sends weak equivalences in $\mathcal{C}\cap\mathcal{F}$ to isomorphisms in $\mathcal{C}\cap\mathcal{F}/_\sim$.
\end{lem}
\begin{proof} \ $(1)$ \ By definition, $f\overset{l}{\sim}g\Longrightarrow pf\overset{l}{\sim}pg$, so the map $p_*$ is well defined. For any morphism $g:A\longrightarrow Y$, by (M1), there is a morphism $f:A\longrightarrow X$ making the following diagram commute
\[\xymatrix@R=0.5cm{0\ar[r]\ar[d]&X\ar[d]^{p}\\
 A\ar[r]_{g}\ar@{.>}[ur]^{f}&Y}\]
Thus $p_*$ is surjective. Suppose that $f,\ g\in\operatorname{Hom}_{\mathcal{M}}(A,X)$ and $pf\overset{l}{\sim}pg$. By Definition--Lemma~\ref{defn_left_homotopy}, there is a commutative diagram
\[\xymatrix@C=3em{
 A\oplus A\ar[r]^-{(pf,pg)}\ar[d]_{(1,1)}
       \ar[dr]^-{(\partial_0,\partial_1)}&Y\\
 A&\widetilde A\ar[l]_{\sigma}\ar[u]_{h}}\]
where $(\partial_0,\partial_1)$ is a cofibration and $\sigma$ is a weak equivalence. Hence by (M1) there is a morphism $H:\widetilde A\longrightarrow X$ making the following diagram commute
\[\xymatrix@C=3em{
 A\oplus A\ar[r]^-{(f,g)}\ar[d]_{(\partial_0,\partial_1)}&X\ar[d]^{p}\\
 \widetilde A\ar[r]^{h}\ar@{.>}[ur]^{H}&Y}\]
Therefore one has the commutative diagram
\[\xymatrix@C=3em{
 A\oplus A\ar[r]^-{(f,g)}\ar[d]_{(1,1)}
        \ar[dr]^-{(\partial_0,\partial_1)}&X\\
 A&\widetilde A\ar[l]_{\sigma}\ar[u]_{H}
}\]
and hence $f\overset{l}{\sim}g$, that is, $p_*$ is injective.

\vskip5pt
$(1')$ is the dual of (1).

\vskip5pt
(2) \ Let $f:X\longrightarrow Y$ be a trivial fibration in $\mathcal{C}\cap\mathcal{F}$ (that is, $f$ is a trivial fibration and $X,Y\in\mathcal{C}\cap\mathcal{F}$). 
By $(1)$, $f$ induces a bijection $f_*:\pi(Y,X)\longrightarrow\pi(Y,Y)$. Thus there exists a morphism $g:Y\longrightarrow X$ such that $fg\sim\operatorname{Id}_Y$.
Also, $f$ induces a bijection $f_*:\pi(X,X)\longrightarrow\pi(X,Y)$. Thus $f(gf)\sim(fg)f\sim f\sim f\operatorname{Id}_X$. Therefore $gf\sim\operatorname{Id}_X$, that is, $f$ is an isomorphism in $\mathcal{C}\cap\mathcal{F}/_\sim$.

\vskip5pt
$(2')$ is the dual of (2).

\vskip5pt
(3) \ Let $f:X\longrightarrow Y$ be a weak equivalence in $\mathcal{C}\cap\mathcal{F}$ (that is, $f\in \mathrm{Weq}$ and $X,Y\in\mathcal{C}\cap\mathcal{F}$). 
By Proposition \ref{prop_Wek_TFib_TCoFib}, $f$ can be factored as $X\xrightarrow{g}Z\xrightarrow{h}Y$, where $g\in \mathrm{TCoFib}$ and $h\in \mathrm{TFib}$. 
Since $X\in \mathcal{C}$ and $g\in \mathrm{CoFib}$, by $\rm (M3')$ one has $0\longrightarrow Z$ is a cofibration, and hence $Z\in \mathcal{C}$. Similarly, $Z\in \mathcal{F}$. 
Thus $g$ and $h$ are morphisms in $\mathcal{C}\cap\mathcal{F}$. Therefore (3) follows from (2) and $(2')$.
\end{proof}

\noindent\textbf{Proof of Theorem~\ref{thm_FTOCMS}.}

\vskip5pt

\textbf{Step 1. Construct the functors $\overline Q:\mathcal{M}\longrightarrow\mathcal{C}/_{\overset{r}{\sim}}$ and $\overline R:\mathcal{M}\longrightarrow\mathcal{F}/_{\overset{l}{\sim}}$.} \ For each  $X \in \mathcal{M}$, fix a factorization of the morphism
$$(0\longrightarrow X) = (QX\xrightarrow{p_X}X)\circ(0\longrightarrow QX)$$
where $QX\in\mathcal{C}$ and $p_X\in\mathrm{TFib}$, such that if $X\in\mathcal{C}$, then $QX=X$ and $p_X=\operatorname{Id}_X$.
Also, fix a factorization $$(X\longrightarrow 0) = (RX\longrightarrow 0)\circ(X\xrightarrow{i_X}RX)$$
where $RX\in\mathcal{F}$ and $i_X\in\mathrm{TCoFib}$, such that if $X\in\mathcal{F}$, then $RX=X$ and $i_X=\operatorname{Id}_X$.
For any morphism $g:X\longrightarrow Y$, by (M1) there exists $Qg:QX\longrightarrow QY$ making the diagram commute
\[\xymatrix@C=3em{ 0\ar[r]\ar[d]&QY\ar[d]^{p_Y}\\QX\ar[r]_{g\circ p_X}\ar@{.>}[ur]^{Qg}&Y}\]
Since $QX \in \mathcal{C}$ and $p_Y\in\mathrm{TFib}$, by Lemma~\ref{lem_homotopy_lifting}(1), $Qg$ is unique up to left homotopy. Hence by Lemma~\ref{lem_homotopy_relation_ideal}(1)(i), $Qg$ is unique up to right homotopy. Note that
\[Q\operatorname{Id}_X\overset{r}{\sim}\operatorname{Id}_{QX},
 \qquad Q(gf)\overset{r}{\sim}Q(g)Q(f).\]
Thus $X\mapsto QX$, $g\mapsto\overline{Qg}$ gives a functor
$\overline Q:\mathcal{M}\longrightarrow\mathcal{C}/_{\sim^r}$,
where $\overline{Qg}$ denotes the equivalence class of $Qg$ (with respect to the equivalence relation generated by $\overset{r}{\sim}$).

\vskip5pt

Similarly, we obtain a functor $\overline R:\mathcal{M}\longrightarrow\mathcal{F}/_{\sim^l}$, $X\mapsto RX$; $g\mapsto\overline{Rg}$, where $\overline{Rg}$ denotes the equivalence class of $Rg$ (with respect to the equivalence relation generated by $\overset{l}{\sim}$). See
\[\xymatrix@C=3em{
 X\ar[r]^{i_Y\circ g}\ar[d]_{i_X}&RY\ar[d]\\
 RX\ar[r]\ar@{.>}[ur]^{Rg}&0
}\]

\vskip5pt

\noindent\textbf{Step 2. Construct the functor $\overline{R}'\circ\overline Q:\mathcal{M}\longrightarrow\mathcal{C}\cap\mathcal{F}/_\sim$,$X\mapsto RQX$, $f\mapsto\overline{RQf}$.}

\vskip5pt

The restriction of $\overline R$ to $\mathcal{C}$ gives a functor $\mathcal{C}\longrightarrow\mathcal{F}/_{\sim^l}$, still denoted by $\overline R$. If $X\in\mathcal{C}$, then $0\longrightarrow X$ and $i_X:X\longrightarrow RX$ are both cofibrations, so by $\rm (M3')$, $0\longrightarrow RX$ is a cofibration and hence $RX\in\mathcal{C}$. Since $RX \in \mathcal{F}$, $RX\in\mathcal{C}\cap\mathcal{F}$. Thus one has a functor
$\overline R:\mathcal{C}\longrightarrow\mathcal{C}\cap\mathcal{F}/_\sim$.

\vskip5pt

If $f,g\in\operatorname{Hom}_{\mathcal{C}}(X,Y)$ and $f\overset{r}{\sim}g$, then by Lemma~\ref{lem_homotopy_relation_ideal}(1)(iii) one has $i_Yf\overset{r}{\sim}i_Yg$, and hence $(Rf)i_X \overset{r}{\sim}(Rg)i_X$. By Lemma~\ref{lem_homotopy_lifting}$(1')$, one has $Rf\overset{r}{\sim}Rg$. Note that on $\mathcal{C}\cap\mathcal{F}$, $\overset{r}{\sim}$ is $\sim$. 
Therefore $\overline R:\mathcal{C}\longrightarrow\mathcal{C}\cap\mathcal{F}/_\sim$ induces a functor $\overline{R}':\mathcal{C}/_{\sim^r}\longrightarrow\mathcal{C}\cap\mathcal{F}/_\sim$.

\vskip5pt

Composing $\overline Q$ with $\overline{R}'$ gives the functor
$\overline{R}'\circ\overline Q:\mathcal{M}\longrightarrow\mathcal{C}\cap\mathcal{F}/_\sim$,
$X\mapsto RQX$, $f\mapsto\overline{RQf}$.

\vskip5pt

\noindent\textbf{Step 3. Construct the homotopy category of $\mathcal{M}$.}

\vskip5pt

Let $H\mathcal{M}$ be the category having the same objects as $\mathcal{M}$ with
\[\operatorname{Hom}_{H\mathcal{M}}(X,Y):=\operatorname{Hom}_{\mathcal{C}\cap\mathcal{F}/_\sim}(RQX,RQY)=\pi(RQX,RQY).\]
Consider the functor
\[\gamma':\mathcal{M}\longrightarrow H\mathcal{M},\qquad
\gamma'X=X,\qquad \gamma'f=\overline{RQf}.\]
Then $\gamma'$ restricts to a functor $\mathcal{C}\cap\mathcal{F}\longrightarrow H\mathcal{M}$, $X\mapsto X$, $f\mapsto\overline{RQf}=\overline{f}$, still denoted by $\gamma'$.

\vskip5pt

If $f,\ g\in\operatorname{Hom}_{\mathcal{C}\cap\mathcal{F}}(X,Y)$ and $f\sim g$, then by Lemma~\ref{lem_homotopy_relation_ideal}, one has $fp_X\sim gp_X:QX\longrightarrow Y$ (note that $QX$ is both cofibrant and fibrant), and hence $p_Y(Qf)\sim p_Y(Qg)$. 
Then by Lemma~\ref{lem_homotopy_lifting}(1) one has $Qf\sim Qg$. Further, $RQf\sim RQg$, so $\gamma'f=\gamma'g$ in $H\mathcal{M}$. Hence $\gamma'$ induces a functor
\[\overline{\gamma'}:\mathcal{C}\cap\mathcal{F}/_\sim\longrightarrow H\mathcal{M},
 \qquad \overline{\gamma'}X=X,\qquad \overline{\gamma'}\,\overline{f}=\overline{f}.\]
 
We now show that $\overline{\gamma'}$ is an equivalence. When $X\in\mathcal{C}\cap\mathcal{F}$, $RQX=X$, so $\overline{\gamma'}$ is fully faithful. Let $f:X\longrightarrow Y$ be a weak equivalence in $\mathcal{M}$. Since $fp_X=p_Y(Qf)$, by (M5), $Qf$ is a weak equivalence in $\mathcal{C}$, and further $RQf$ is a weak equivalence in $\mathcal{C}\cap\mathcal{F}$. By Lemma~\ref{lem_homotopy_lifting}(3), $\overline{RQf}$ is an isomorphism in $\mathcal{C}\cap\mathcal{F}/_\sim$. Hence $\gamma'f=\overline{RQf}$ is an isomorphism from $X$ to $Y$ in $H\mathcal{M}$. For any $X \in \mathcal{M}$, from morphisms $X\xleftarrow{p_X}QX\xrightarrow{i_{Q(X)}}RQX$ in $\mathcal{M}$ where $p_X,\ i_{QX}\in \mathrm{Weq}$, one has $X\cong RQX$ in $H\mathcal{M}$. Therefore $\overline{\gamma'}$ is dense. 

\vskip5pt

We now prove that $H\mathcal{M}$ is the homotopy category of $\mathcal{M}$ up to isomorphism, with $\gamma':\mathcal{M}\longrightarrow H\mathcal{M}$ the localization functor. 
We have already shown that $\gamma'$ sends weak equivalences to isomorphisms in $H\mathcal{M}$. 
Let $F:\mathcal{M}\longrightarrow\mathcal{B}$ be a functor sending weak equivalences in $\mathcal{M}$ to isomorphisms in $\mathcal{B}$. 
Define a functor $\theta:H\mathcal{M}\longrightarrow\mathcal{B}$ as follows. 
For $X \in \mathcal{M}$, let $\theta X=FX$. 
For $ \overline{f}\in\operatorname{Hom}_{H\mathcal{M}}(X,Y)=\pi(RQX,RQY)$, where $f$ is a morphism $RQX\longrightarrow RQY$ in $\mathcal{C}\cap\mathcal{F}$, define $\theta\,\overline{f}$ by the following diagram
\[\xymatrix@C=4em@R=2em{
 FX\ar@{.>}[r]^{\theta\,\overline f}&FY\\
 FQX\ar[u]^{Fp_X}_{\cong}\ar[d]_{Fi_{QX}}^{\cong}
     &FQY\ar[u]_{Fp_Y}^{\cong}\ar[d]^{Fi_{QY}}_{\cong}\\
 FRQX\ar[r]_{Ff}&FRQY}\]
That is,
\[\theta\,\overline f=Fp_Y\circ(Fi_{QY})^{-1}\circ Ff\circ Fi_{QX}\circ(Fp_X)^{-1}.\]
If $\overline{f}=\overline{g}$ in $\pi(RQX,RQY)$, since $F$ sends weak equivalences in $\mathcal{M}$ to isomorphisms in $\mathcal{B}$ and $f\sim g$, by Lemma~\ref{lem_functor_sends_weq_to_iso}, one has $Ff=Fg$, and hence $\theta\,\overline{f}=\theta\,\overline{g}$. Thus $\theta$ is a well-defined functor. 

\vskip5pt

We next prove that $\theta\gamma'=F$. For any morphism $f:X\longrightarrow Y$ in $\mathcal{M}$, one has
\begin{align*}
 \theta \gamma'(f) = \theta(\overline{RQf})
 &=Fp_Y\circ(Fi_{QY})^{-1}\circ F(RQf)\circ Fi_{QX}\circ(Fp_X)^{-1}\\
 &=Fp_Y\circ(Fi_{QY})^{-1}\circ Fi_{QY}\circ FQf\circ(Fp_X)^{-1}\\
 &=Fp_Y\circ FQf\circ(Fp_X)^{-1}\\
 &=Ff\circ Fp_X\circ(Fp_X)^{-1}=Ff.
\end{align*}
See the commutative diagrams
\[\xymatrix@C=3em{
 QX\ar[r]^{i_{QY}\circ Qf}\ar[d]_{i_{QX}}&RQY\ar[d]\\
 RQX\ar[r]\ar@{-->}[ur]^{RQf}&0}
\qquad
\xymatrix@C=3em{
 0\ar[r]\ar[d]&QY\ar[d]^{p_Y}\\
 QX\ar[r]_{f\circ p_X}\ar@{-->}[ur]^{Qf}&Y .}\]
Therefore $\theta\gamma'=F$. It is easy to see from the proof above that such a $\theta$ is unique.

\vskip5pt

Since $\gamma':\mathcal{M}\longrightarrow H\mathcal{M}$ is the homotopy category, we write $\operatorname{Ho}(\mathcal{M})$ for $H\mathcal{M}$, and $\gamma:\mathcal{M}\longrightarrow\operatorname{Ho}(\mathcal{M})$ for the localization functor. It induces the equivalence of categories
\[ \overline\gamma:\mathcal{C}\cap\mathcal{F}/_\sim
   \longrightarrow\operatorname{Ho}(\mathcal{M}),
 \qquad X\mapsto X,\quad \overline f\mapsto \gamma(f).\]

This completes the proof of Theorem~\ref{thm_FTOCMS}.

\vskip5pt

The following corollary is used in proving (TR1) and (TR3) of Theorem~\ref{thm_main}.

\begin{cor}\label{cor_f_equals_to_gamma_h}\ Let $\mathcal{M}$ be a pointed category with finite coproducts and finite products, and $(\mathrm{CoFib}, \mathrm{Fib}, \mathrm{Weq})$ a weak classical model structure on $\mathcal{M}$. Suppose that $f:X\longrightarrow Y$ is a morphism in $\mathrm{Ho}(\mathcal{M})$ with $X\in \mathcal{C}$ and $Y \in \mathcal{F}$. Then there exists a morphism $\widetilde{f}:X\longrightarrow Y$ in $\mathcal{M}$ such that $f=\gamma(\widetilde{f})$.
\end{cor}
\begin{proof}\ By (M2), factor $X\longrightarrow 0$ and $0\longrightarrow Y$ by 
\[X\overset{i_X}{\longrightarrow}RX\longrightarrow 0, \qquad 0\longrightarrow QY\overset{p_Y}{\longrightarrow}Y \]
where $i_X \in \mathrm{TCoFib}$, $RX \in \mathcal{F}$, $p_Y \in \mathrm{TFib}$ and $QY \in \mathcal{C}$.
Since $X \in \mathcal{C}$ and $Y \in \mathcal{F}$, by $\rm (M3')$, one has $RX,\ QY\in \mathcal{C}\cap \mathcal{F}$. 
Let $g=\gamma(p_Y)^{-1}\circ f \circ \gamma(i_X)^{-1}$ in $\mathrm{Ho}(\mathcal{M})$. 
By Theorem~\ref{thm_FTOCMS}, there is a morphism $h$ in $\mathcal{M}$ such that $g=\gamma(h)$. 
Hence $f=\gamma(p_Y)\circ g\circ \gamma(i_X)=\gamma(p_Y)\circ \gamma(h)\circ \gamma(i_X)=\gamma(p_Y\circ h\circ i_X)$. 
This completes the proof.
\end{proof}

\subsection{\bf Additive Quotient Theorem}

\begin{lem}\label{lem_weq_closed_coproducts} \ Let $\mathcal{A}$ be an additive category, and $(\mathrm{CoFib}, \mathrm{Fib}, \mathrm{Weq})$ a weak classical model structure on $\mathcal{A}$. 
Then $\mathrm{Weq}$ is closed under finite direct sums.
\end{lem}

\begin{proof} \ Let $f:A\longrightarrow B$ and $g:X\longrightarrow Z$ be weak equivalences. By Proposition~\ref{prop_Wek_TFib_TCoFib}, factor $f=pi$ with $i\in\mathrm{TCoFib}$ and $p\in\mathrm{TFib}$. 
By $\rm (M3')$ and (M5), $\mathrm{Id}_X\in \mathrm{TCoFib}\cap\mathrm{TFib}$, and hence $i\oplus \mathrm{Id}_X\in\mathrm{TCoFib}$ and $p\oplus \mathrm{Id}_X\in\mathrm{TFib}$ by $\rm (M4')$. 
Thus $f\oplus \mathrm{Id}_X=(p\oplus \mathrm{Id}_X)\circ(i\oplus \mathrm{Id}_X)$ is a weak equivalence by (M5).
Similarly, $\mathrm{Id}_B\oplus g$ is a weak equivalence, so by (M5)
\[f\oplus g=(\mathrm{Id}_B\oplus g) \circ (f\oplus \mathrm{Id}_X):A\oplus X \longrightarrow B\oplus Z\]
is a weak equivalence. 
\end{proof}

\begin{lem}[{\cite[Lemma 2.2.1]{HK}}]\label{lem_local_add_fun} \ Let $\mathcal{A}$ be an additive category and $\mathcal{S}$ a class of morphisms of $\mathcal{A}$.
Suppose that ${\rm Id}_X\in \mathcal{S}, \ \forall \ X\in\mathcal{A}$, and that $\mathcal S$ is closed under finite coproducts, i.e., if $\sigma$ and $\tau$ are in $\mathcal{S}$ then $\sigma\oplus \tau$ is in $\mathcal{S}$.
Then $\mathcal{A}[\mathcal{S}^{-1}]$ is an additive category and the localization functor $\mathcal{A}\longrightarrow \mathcal{A}[\mathcal{S}^{-1}]$ is additive.
\end{lem}

Let $(\mathrm{CoFib}, \mathrm{Fib}, \mathrm{Weq})$ be a weak classical model structure on an additive category $\mathcal{A}$. By Lemma~\ref{lem_weq_closed_coproducts} and Lemma~\ref{lem_local_add_fun}, $\mathrm{Ho}(\mathcal{A})$ is an additive category and the localization functor $\gamma:\mathcal{A}\longrightarrow \mathrm{Ho}(\mathcal{A})$ is additive. By Lemma~\ref{prop_objects_closed_coproduct}, $\mathcal{C}\cap \mathcal{F}$ and $\mathcal{C}\cap \mathcal{F}\cap \mathcal{W}$ are full additive subcategories of $\mathcal{A}$. Denote by $(\mathcal{C}\cap \mathcal{F})/(\mathcal{C}\cap \mathcal{F}\cap \mathcal{W})$ the additive quotient category. In this subsection, we prove $$\mathrm{Ho}(\mathcal{A})\cong (\mathcal{C}\cap \mathcal{F})/(\mathcal{C}\cap \mathcal{F}\cap \mathcal{W})$$ as additive categories.

\vskip5pt

The following result has been obtained by C. Zhang and P. Zhang for (closed) model structures on weakly idempotent complete additive categories, see \cite[Theorem~5.4]{ZZ}. We modify their proof to show that the weakly idempotent complete condition and the full statement of the Retract Axiom is not necessary.

\begin{thm}\label{thm_factor_through_CFW} \ Let $(\mathrm{CoFib}, \mathrm{Fib}, \mathrm{Weq})$ be a weak classical model structure on an additive category $\mathcal{A}$, and let $f,\ g:A\longrightarrow B$ be morphisms with $A,\ B \in \mathcal{C}\cap \mathcal{F}$. Then $f\sim g$ if and only if $f-g$ factors through an object in $\mathcal{C}\cap \mathcal{F}\cap \mathcal{W}$.
\end{thm}

\begin{proof} \ Let $f,\ g:A\longrightarrow B$ with $A,\ B \in \mathcal{C}\cap \mathcal{F}$. 
Assume that $f-g$ factor through an object $W \in \mathcal{C}\cap \mathcal{F}\cap \mathcal{W}$, say with commutative diagram
\[\xymatrix@R=0.4em{A \ar[rr]^-{f-g} \ar[rd]_{u} & & B \\ & W \ar[ru]_v&}\]
Then one has a commutative diagram
\[\xymatrix@C=4em{A\oplus A \ar[r]^{(f,g)} \ar[d]_{(1,1)}\ar[rd]^{\left(\begin{smallmatrix} 1&1\\u&0 \end{smallmatrix}\right)} &  B \\ A & A \oplus W \ar[l]_-{(1,0)}\ar[u]_{(g,v)}}\]
Since $W \in \mathcal{F}\cap \mathcal{W}$, one has $W\longrightarrow 0 $ is a trivial fibration. 
Hence by $\rm (M4')$, one has that $(1,0):A\oplus W\longrightarrow A$ is a trivial fibration.
Therefore by definition $f\sim g$.

\vskip5pt

Conversely, if $f\sim g$, since $B \in \mathcal{F}$, by Lemma~\ref{lem_homotopy_relation_ideal}, there is a commutative diagram 
\[\xymatrix@C=4em{
 A\oplus A\ar[r]^-{(f,g)}\ar[d]_{(1,1)}
       \ar[dr]^-{(\partial_0,\partial_1)} & B\\
 A & C\ar[l]_{\sigma}\ar[u]_{h}}\]
such that $(\partial_0,\partial_1)\in \mathrm{CoFib}$ and $\sigma \in \mathrm{TFib}$. 
By (M2), factor $C\longrightarrow 0$ as $C\overset{i}{\longrightarrow} R_C  \longrightarrow 0$, where $i \in \mathrm{CoFib}$ and $R_C \in \mathcal{F}\cap \mathcal{W}$. 
Since $A\oplus A$ is a cofibrant object and $(\partial_0,\partial_1)\in \mathrm{CoFib}$, by $\rm (M3')$ one has $C \in \mathcal{C}$.
Since $A \in \mathcal{F}$ and $\sigma \in \mathrm{Fib}$, by $\rm (M3')$, one has $C \in \mathcal{F}$, and hence $C \in \mathcal{C}\cap \mathcal{F}$. 
Since $i:C\longrightarrow R_C$ is a cofibration, by $\rm (M3')$ one has $R_C \in \mathcal{C}$, and hence $R_C \in \mathcal{C}\cap \mathcal{F}\cap \mathcal{W}$. 
Consider the diagram of morphisms in $\mathcal{A}$
\[\xymatrix@C=4em{C \ar[r]^{\mathrm{Id}_C-\partial_0 \sigma} \ar[d]_i & C\ar[d]^\sigma \\ R_C \ar@{.>}[ur]^{q} \ar[r]^{0} & A}\]
Since $\sigma (\mathrm{Id}_C-\partial_0 \sigma)=\sigma-\sigma (\partial_0 \sigma)=\sigma-(\sigma \partial_0)\sigma=0$, it follows from (M1) that there exists $q:R_C\longrightarrow C$ making the diagram commute. 
Thus $\mathrm{Id}_C-\partial_0 \sigma=qi$.

\vskip5pt

Since $R_C \in \mathcal{C}\cap \mathcal{F}\cap \mathcal{W}$, one has $\overline{\mathrm{Id}}_C=\overline{\partial_0}\, \overline{\sigma}$ in $(\mathcal{C}\cap \mathcal{F})/(\mathcal{C}\cap \mathcal{F}\cap \mathcal{W})$. Similarly one has $\overline{\mathrm{Id}_C}=\overline{\partial_1} \,\overline{\sigma}$ in $(\mathcal{C}\cap \mathcal{F})/(\mathcal{C}\cap \mathcal{F}\cap \mathcal{W})$.
Note that $\sigma\partial_0=\sigma\partial_1=\mathrm{Id}_{A}$. 
Hence $\overline{\partial_0}=\overline{\partial_1}$ in $(\mathcal{C}\cap \mathcal{F})/(\mathcal{C}\cap \mathcal{F}\cap \mathcal{W})$.

\vskip5pt

Thus $\overline{f}-\overline{g}=\overline{h}(\overline{\partial_0}-\overline{\partial_1})=0$ in $(\mathcal{C}\cap \mathcal{F})/(\mathcal{C}\cap \mathcal{F}\cap \mathcal{W})$. Therefore $f-g$ factors through some object in $\mathcal{C}\cap \mathcal{F}\cap \mathcal{W}$. 
\end{proof}

The following Additive Quotient Theorem has been obtained by X.-S. Lu and P. Zhang for (closed) model structures on weakly idempotent complete additive categories, see \cite[Theorem~1.1]{LuZ}.
We extend it to weak classical model structures on arbitrary additive categories. 

\begin{cor}[Additive Quotient Theorem]\label{cor_add_quotient_conjecture} \ Let $(\mathrm{CoFib}, \mathrm{Fib}, \mathrm{Weq})$ be a weak classical model structure on an additive category $\mathcal{A}$. 
Then the composition of the embedding $(C\cap \mathcal{F})\hookrightarrow \mathcal{A}$ and the localization functor $\mathcal{A}\longrightarrow \mathrm{Ho}(\mathcal{A})$ induces an equivalence
$\mathrm{Ho}(\mathcal{A})\cong(\mathcal{C}\cap \mathcal{F})/(\mathcal{C}\cap \mathcal{F}\cap \mathcal{W})$
of additive categories.
\end{cor}
\begin{proof}
By Theorem~\ref{thm_factor_through_CFW}, $\sim$ is an additive equivalence relation ideal on $\mathcal{C}\cap \mathcal{F}$. 
Therefore $(\mathcal{C}\cap \mathcal{F})/_\sim $ is an additive category and the functor
\[F: (\mathcal{C}\cap \mathcal{F})/_\sim \longrightarrow (\mathcal{C}\cap \mathcal{F})/(\mathcal{C}\cap \mathcal{F}\cap \mathcal{W}), \quad A\mapsto A, \quad \overline{f}\mapsto \overline{f}\]
is an equivalence of additive categories. 
Since the composition $(\mathcal{C}\cap \mathcal{F})\hookrightarrow \mathcal{A}\longrightarrow \mathrm{Ho}(\mathcal{A})$ is an additive functor and $\sim$ is an additive equivalence relation ideal, the induced functor $\overline{\gamma}:(\mathcal{C}\cap \mathcal{F})/_\sim \longrightarrow \mathrm{Ho}(\mathcal{A})$ is also additive. 
By Theorem~\ref{thm_FTOCMS}, 
$$\overline{\gamma}:(\mathcal{C}\cap \mathcal{F})/_\sim \longrightarrow \mathrm{Ho}(\mathcal{A}), \quad A\mapsto A, \quad \overline{f}\mapsto \gamma(f)$$ is an equivalence of additive categories. This completes the proof.
\end{proof}

The following corollary is useful when proving (TR3) in Theorem~\ref{thm_main}. 

\begin{cor}\label{cor_factor_through_CFW}\ Let $(\mathrm{CoFib}, \mathrm{Fib}, \mathrm{Weq})$ be a weak classical model structure on an additive category $\mathcal{A}$, and let $f:X\longrightarrow Y$ be a morphism in $\mathcal{A}$ with $X \in \mathcal{C}$ and $Y \in \mathcal{F}$. If $\gamma(f)=0$, then $f$ factors through an object in $\mathcal{C}\cap \mathcal{F}\cap \mathcal{W}$.
\end{cor}
\begin{proof}\ By (M2), factor $X\longrightarrow 0$ as $X\overset{i_X}{\longrightarrow}RX\longrightarrow 0$, where $i_X\in \mathrm{TCoFib}$ and $RX \in \mathcal{F}$. 
Since $Y \in \mathcal{F}$, by (M1), there exists a morphism $g:RX\longrightarrow Y$ such that the diagram  
\[\xymatrix@R=0.4cm{X \ar[r]^f \ar[d]_{i_X} & Y \ar[d]\\ RX \ar[r] \ar@{.>}[ur]^{g}& 0}\]
commutes in $\mathcal{A}$. By (M2), factor $0\longrightarrow Y$ as $0\longrightarrow QY \overset{p_Y}{\longrightarrow}Y$ where $p_Y \in \mathrm{TFib}$ and $QY \in \mathcal{C}$. Since $X \in \mathcal{C}$ and $i_X:X\longrightarrow RX$ is a cofibration, by $\rm (M3')$ one has $RX\in \mathcal{C}$. Hence by (M1), there exists a morphism $h:RX\longrightarrow QY$ such that the following diagram commutes in $\mathcal{A}$
\[\xymatrix@R=0.4cm{0 \ar[r] \ar[d] & QY \ar[d]^-{p_Y} \\ RX \ar@{.>}[ur]^h \ar[r]^g & Y}\]
Thus $f=g\circ i_X=p_Y\circ h\circ i_X$ in $\mathcal{A}$. 
Applying $\gamma$ yields $\gamma(f)=\gamma(p_Y)\circ \gamma(h)\circ \gamma(i_X)$ in $\mathrm{Ho}(\mathcal{A})$.
Since $\gamma(f)=0$ and $\gamma(i_X),\ \gamma(p_Y)$ are isomorphisms, one has $\gamma(h)=0$.
Since $X \in \mathcal{C}$ and $Y \in \mathcal{F}$, by $\rm (M3')$, one has $RX, \ QY \in \mathcal{C}\cap \mathcal{F}$, and hence by Corollary~\ref{cor_add_quotient_conjecture}, $\overline{h}=0$ in $(\mathcal{C}\cap \mathcal{F})/(\mathcal{C}\cap \mathcal{F}\cap \mathcal{W})$. 
Therefore $h$ factors through an object in $\mathcal{C}\cap \mathcal{F}\cap \mathcal{W}$. This completes the proof.
\end{proof}

\section{\bf Exact weak classical model structures}
\subsection{\bf Definitions and properties} \ We extend the notion of exact model structures in \cite[5.5]{NP} to exact weak classical model structures.

\begin{defn}\label{def:exact_model} \ A weak classical model structure $(\mathrm{CoFib},\ \mathrm{Fib},\ \mathrm{Weq})$ on an extriangulated category $(\mathcal{A},\mathbb{E}, \mathfrak{s})$ is {\it exact} if the following conditions are satisfied.

\vskip5pt

(1) \  $\mathrm{CoFib}=\{f \mid f \text{ is an $\mathbb{E}$-inflation with }\mathrm{Cone}(f)\in \mathcal{C}\}$.

\vskip5pt

(2) \  $\mathrm{Fib}=\{f \mid f \text{ is an $\mathbb{E}$-deflation with }\mathrm{CoCone}(f)\in \mathcal{F}\}$.

\vskip5pt

(3) \  $\mathrm{TCoFib}=\{f \mid f \text{ is an $\mathbb{E}$-inflation with }\mathrm{Cone}(f)\in \mathcal{C}\cap \mathcal{W}\}$.	

\vskip5pt

(4) \  $\mathrm{TFib}=\{f \mid f \text{ is an $\mathbb{E}$-deflation with }\mathrm{CoCone}(f)\in \mathcal{F}\cap \mathcal{W}\}$.
\end{defn}

The following lemma is obtained by Nakaoka--Palu \cite[5.12]{NP} for exact (closed) model structures on weakly idempotent complete extriangulated categories. In fact, their proof do not use the weakly idempotent complete condition. 

\begin{lem}\label{lem_weq_cone_in_W} \ Let $(\mathrm{CoFib},\ \mathrm{Fib},\ \mathrm{Weq})$ be an exact weak classical model structure on an extriangulated category $(\mathcal{A},\mathbb{E}, \mathfrak{s})$.

\vskip5pt

$(1)$ \  Let $f$ be an $\mathbb{E}$-$\mathrm{inflation}$. Then $f$ is a weak equivalence if and only if $\mathrm{Cone}(f)\in \mathcal{W}$.

\vskip5pt

$(2)$ \ Let $g$ be an $\mathbb{E}$-$\mathrm{deflation}$. Then $g$ is a weak equivalence if and only if $\mathrm{CoCone}(g)\in \mathcal{W}$.

\end{lem}

\begin{proof} \ $(1)$ \ Since $f$ is an $\mathbb{E}$-inflation, there is an
$\mathbb{E}$-triangle $X\overset{f}{\longrightarrow}Y\longrightarrow Z\overset{\delta}{\dashrightarrow}$.
By (M2), factor $f$ as $f=pi$, where $i\in\mathrm{CoFib}$ and
$p\in\mathrm{TFib}$. By Proposition~\ref{prop_pullback_right_comp}, there is a commutative
diagram of $\mathbb{E}$-triangles in $\mathcal{A}$
\[
\xymatrix@C=3em@R=1.3em{
  & K\ar[d]\ar@{=}[r] & K\ar@{.>}[d] & {}\\
  X\ar[r]^-{i}\ar@{=}[d] & D\ar[r]\ar[d]_{p}
    & C\ar@{.>}[d]^{q}\ar@{-->}[r] & {}\\
  X\ar[r]^-{f} & Y\ar[r]\ar@{-->}[d]
    & Z\ar@{-->}[d]\ar@{-->}[r] & {}\\
  & {} & {} & {}}\]
Since $i \in \mathrm{CoFib}$, one has $C \in \mathcal{C}$. Since $p \in \mathrm{TFib}$, one has $K \in \mathcal{F}\cap \mathcal{W}$. 

\vskip5pt

Suppose that $f$ is a weak equivalence.
By (M5) one has $i\in\mathrm{Weq}$. 
Thus $i\in\mathrm{TCoFib}$, and hence $C\in\mathcal{W}$. 
Since $q:C\longrightarrow Z$ is a weak equivalence, by (M5), one has $Z\in\mathcal{W}$. 

\vskip5pt

Suppose that $Z\in\mathcal{W}$.
Since $q:C\longrightarrow Z$ is a weak equivalence, by (M5), one has $C\in\mathcal{W}$. 
Thus $C\in\mathcal{C}\cap\mathcal{W}$, and hence $i\in\mathrm{TCoFib}$. By (M5), one has $f=pi\in\mathrm{Weq}$.

\vskip5pt

(2) is the dual of (1).
\end{proof}

The following Lemma is obtained in \cite[Lemma~3.2]{LGZ} for exact (closed) model structures on weakly idempotent complete extriangulated categories. In fact, their proof uses neither the $3\times 3$ Lemma, which is equivalent to weakly idempotent complete condition (see \cite[Lemma~7.1]{ZLZ}), nor the full statement of the Retracts Axiom.

\begin{lem}\label{lem:weak equi completion} \ Let $(\mathrm{CoFib},\ \mathrm{Fib},\ \mathrm{Weq})$ be an exact weak classical model structure on an extriangulated category $(\mathcal{A},\mathbb{E}, \mathfrak{s})$.

\vskip5pt
      
$(1)$ \ Suppose that the both rows in the commutative diagram below are $\mathbb{E}$-triangles$:$
$$\xymatrix@R=0.4cm{X\ar[r]^i \ar[d]_f & Y \ar[r]^p \ar[d]_g & Z \ar@{-->}[r]^{\delta}&\\
X'\ar[r]^{i'} & Y' \ar[r]^{p'} & Z' \ar@{-->}[r]^{\delta'} & .}$$
If  $f$ and $g$ are weak equivalences, then there exists a weak equivalence $h: Z\longrightarrow Z'$ such that $hp=p'g$ and $f_*\delta=h^*\delta'$.

\vskip5pt

$(2)$ \ Suppose that the both rows in the commutative diagram below are $\mathbb{E}$-triangles$:$
$$\xymatrix@R=0.4cm{X\ar[r]^i & Y \ar[r]^p \ar[d]_g & Z \ar@{-->}[r]^{\delta} \ar[d]_h&\\
X'\ar[r]^{i'} & Y' \ar[r]^{p'} & Z' \ar@{-->}[r]^{\delta'} & .}$$
If $g$ and $h$ are weak equivalences, then there exists a weak equivalence $f: X\longrightarrow X'$ such that $gi=i'f$ and $f_*\delta=h^*\delta'$.

\vskip5pt

$(3)$ \ Suppose that the both rows in the diagram below are $\mathbb{E}$-triangles and $f_*\delta=h^*\delta':$
$$\xymatrix@R=0.4cm{X\ar[r]^i \ar[d]_f & Y \ar[r]^p & Z \ar@{-->}[r]^{\delta} \ar[d]_h&\\
X'\ar[r]^{i'} & Y' \ar[r]^{p'} & Z' \ar@{-->}[r]^{\delta'} & .}$$
If $f$ and $h$ are weak equivalences, then there exists a weak equivalence $g: Y\longrightarrow Y'$ such that $gi=i'f$ and $p'g=hp$.
\end{lem}
\begin{proof} \ Here the proof of (1) is completely the same as the proof of \cite[Lemma~3.2(1)]{LGZ}, which uses Proposition~\ref{prop: pushout homotopy}, Proposition~\ref{prop: ET4 version homotopy}, Proposition~\ref{prop: composition of homotopy squares}, (ET4) and Proposition~\ref{prop_pullback_right_comp}. The assertion (2) is the dual of (1). 

\vskip5pt

In \cite[Lemma~3.2]{LGZ}, the authors state that the proof of (3) is analogous and hence omit it. We provide the details here. Since $f$ is a weak equivalence, by Proposition \ref{prop_Wek_TFib_TCoFib}, factor $f$ as $X\xrightarrow{j}A\xrightarrow{q}X'$ with $j\in \mathrm{TCoFib}$ and $q\in \mathrm{TFib}$. 
By Proposition~\ref{prop: pushout version 1}, there is a commutative diagram of $\mathbb{E}$-triangles
\[\xymatrix@R=0.4cm{X \ar[r]^i \ar[d]_j & Y \ar[r]^p \ar@{.>}[d]_{j'} & Z \ar@{=}[d] \ar@{-->}[r]^{\delta} & \\ A\ar[d] \ar@{.>}[r]^{\tilde{i}} & B \ar@{.>}[r]^{\tilde{p}} \ar@{.>}[d] & Z \ar@{-->}[r]^{j_*\delta} & \\ C \ar@{-->}[d]\ar@{=}[r] & C \ar@{-->}[d]& &\\& & & } \]
Since $j\in \mathrm{TCoFib}$, one has $C\in \mathcal{C}\cap \mathcal{W}$, and hence $j' \in\mathrm{TCoFib}$. By (ET4), there is a commutative diagram of $\mathbb{E}$-triangles
\[ \xymatrix@R=0.4cm{D \ar@{=}[d] \ar[r] & A\ar[d]^{\tilde{i}} \ar[r]^q & X'\ar@{-->}[r]\ar@{.>}[d]^{\bar{i}}& \\ D \ar@{.>}[r]& B\ar@{.>}[r]^{q'} \ar[d]^{\tilde{p}}& E \ar@{-->}[r] \ar@{.>}[d]^{\bar{p}}& \\ & Z\ar@{=}[r]\ar@{-->}[d]^{j_*\delta} & Z\ar@{-->}[d]^{\xi}  &\\ & & & } \]
such that $\xi=q_*j_*\delta=f_*\delta$. Since $q\in \mathrm{TFib}$, one has $D \in \mathcal{F}\cap \mathcal{W}$, and hence $q'\in \mathrm{TFib}$.

\vskip5pt

Since $h$ is a weak equivalence, by Proposition \ref{prop_Wek_TFib_TCoFib}, factor $h$ as $Z\xrightarrow{j'''}H\xrightarrow{q'''}Z'$ with $j''' \in \mathrm{TCoFib}$ and $q'''\in \mathrm{TFib}$. 
By Proposition~\ref{prop_pullback}, there is a commutative diagram of $\mathbb{E}$-triangles 
\[\xymatrix@R=0.4cm{& K\ar@{=}[r] \ar@{.>}[d] & K\ar[d] & \\ X'\ar@{=}[d] \ar@{.>}[r]^{\widetilde{i'}} & F\ar@{.>}[r]^{\widetilde{p'}} \ar@{.>}[d]^{q''}& H\ar[d]^{q'''}\ar@{-->}[r]^\zeta & \\X'\ar[r]^{i'} & Y'\ar@{-->}[d] \ar[r]^{p'} & Z'\ar@{-->}[r]^{\delta'} \ar@{.>}[d] &\\& & &}\]
such that $\zeta=(q''')^*\delta'$. 
Since $q''' \in \mathrm{TFib}$, one has $K \in \mathcal{F}\cap \mathcal{W}$, and hence $q'' \in \mathrm{TFib}$.
Since $f_*\delta=h^*\delta'$, one has $(j''')^*\zeta=(j''')^*(q''')^*\delta' =h^*\delta'=f_*\delta $. 
Hence by Proposition~\ref{prop_ET4op_version3}, there is a commutative diagram of $\mathbb{E}$-triangles
$$ \xymatrix@R=0.4cm{
X' \ar[r]^{\bar{i}} \ar@{=}[d] & E \ar[r]^{\bar{p}} \ar@{.>}[d]^{j''} & Z \ar@{-->}[r]^{f_*\delta} \ar[d]^{j'''} & \\
X' \ar[r]^{\widetilde{i'}} & F \ar[r]^{\widetilde{p'}} \ar@{.>}[d] & H \ar[d] \ar@{-->}[r]^{\zeta} & \\
& G \ar@{=}[r] \ar@{-->}[d] & G \ar@{-->}[d] & \\
& & & }$$ 
Since $j''' \in \mathrm{TCoFib}$, one has $G \in \mathcal{C}\cap \mathcal{W}$, and hence $j'' \in \mathrm{TCoFib}$. 

\vskip5pt

Let $g'=q'j'$, $g''=q''j''$ and $g=g''g'$.  
Thus by (M5), one has $g \in \mathrm{Weq}$ and moreover,
\begin{align*}
gi=&q''j''q'j'i=q''j''q'\tilde{i}j=q''j''\bar{i}qj=q''\widetilde{i'}qj=i'qj=i'f;\\
p'g=&p'q''j''q'j'=q'''\widetilde{p'}j''q'j'=q'''j'''\bar{p}q'j'=q'''j'''\tilde{p}j'=q'''j'''p=hp.
\end{align*}
This completes the proof of (3).
\end{proof}

\subsection{\bf Hovey Correspondence} \ Gillespie has introduced Hovey $\mathrm{Ext}$-triples in exact categories \cite[Definition~4.1]{Gil}. We extend the definition to extriangulated categories.

\begin{defn}\label{defn_Hovey_Ext_triple}\ Let $(\mathcal{A},\mathbb{E}, \mathfrak{s})$ be an extriangulated category. A triple $(\mathcal{C}, \mathcal{F}, \mathcal{W})$ of classes of objects of $\mathcal{A}$ is a {\it Hovey $\mathrm{Ext}$-triple}, if $(\mathcal{C}\cap \mathcal{W}, \mathcal{F})$ and $(\mathcal{C}, \mathcal{F}\cap \mathcal{W})$ are complete $\mathrm{Ext}$-pairs in $\mathcal{A}$, and
$\mathcal{W}$ satisfies the ``two out of three'' property for $\mathbb{E}$-triangles, i.e., whenever two out of three terms in an $\mathbb{E}$-triangle are in $\mathcal{W}$, so is the third.
\end{defn}

For a Hovey $\mathrm{Ext}$-triple $(\mathcal{C},\mathcal{F},\mathcal{W})$ on an extriangulated category $(\mathcal{A},\mathbb{E}, \mathfrak{s})$, the class $\mathcal{W}$ may not be closed under direct summands. Here is an easy example. Let $k$ be a field, $\mathcal{A}=k$-mod be the category of finite dimensional $k$-vector spaces, and $\mathcal{W}$ the class of all even dimensional spaces. Then $(\mathcal{A},\mathcal{A},\mathcal{W})$ is a Hovey $\mathrm{Ext}$-triple, and $\mathcal{W}$ is not closed under direct summands. 

\vskip5pt

We extend the Hovey Correspondence to arbitrary extriangulated categories. 

\begin{thm}\label{thm_Hovey_Correspond_extri_cat} \ Assume $(\mathcal{A},\mathbb{E}, \mathfrak{s})$ an extriangulated category.
Then there is a one-to-one correspondence between the class of all exact weak classical model structures on $\mathcal{A}$ and the class of all Hovey $\mathrm{Ext}$-triples in $\mathcal{A}$, given by
$$(\mathrm{CoFib},\ \mathrm{Fib},\ \mathrm{Weq})\mapsto (\mathcal C, \mathcal F, \mathcal W)$$
where $\mathcal C$, $\mathcal F$, and $\mathcal W$ are the classes of cofibrant objects, fibrant objects, and trivial objects, respectively; and the inverse is given by
$$(\mathcal{C},\ \mathcal{F},\ \mathcal{W})\mapsto (\mathrm{CoFib},\  \mathrm{Fib},\  \mathrm{Weq})
$$
where 
\[\begin{aligned}\ 
\mathrm{CoFib}&=\{f\mid f\text{ is an $\mathbb{E}$-inflation with }\mathrm{Cone}(f)\in \mathcal{C}\}.\\
\mathrm{Fib} &=\{f\mid f\text{ is an $\mathbb{E}$-deflation with }\mathrm{CoCone}(f)\in \mathcal{F}\}.\\
\mathrm{Weq} &=\{pi\mid i \ \text{is an $\mathbb{E}$-inflation}\text{ with }\mathrm{Cone}(i)\in \mathcal{C}\cap \mathcal{W}, \text{ and } \\
& \hspace{14mm} p \text{ is an $\mathbb{E}$-deflation} \text{ with }\mathrm{CoCone}(p)\in \mathcal{F}\cap \mathcal{W}\}.
\end{aligned}\]
\end{thm}
\begin{proof} \ Suppose that $(\mathrm{CoFib}, \mathrm{Fib}, \mathrm{Weq})$ is an exact weak classical model structure, and that $\mathcal{C},\ \mathcal{F},\ \mathcal{W}$ are the classes of cofibrant objects, fibrant objects, and trivial objects, respectively. 
We will show that $(\mathcal{C},\mathcal{F},\mathcal{W})$ is a Hovey $\mathrm{Ext}$-triple.

\vskip5pt

First we prove $(\mathcal{C}\cap \mathcal{W},\mathcal{F})$ is a complete $\mathrm{Ext}$-pair. 
For each $\delta \in \mathbb{E}(\mathcal{C}\cap \mathcal{W},\mathcal{F})$, one has an $\mathbb{E}$-triangle $F\overset{i}{\longrightarrow}W\overset{p}{\longrightarrow}\widetilde{C}$ where $\widetilde{C} \in \mathcal{C}\cap \mathcal{W}$ and $F \in \mathcal{F}$. 
Hence $i \in \mathrm{TCoFib}$. By (M1), there exists $i':W\longrightarrow F$ such that the diagram commutes 
\[\xymatrix@R=2em{F \ar@{=}[r] \ar[d]_i & F \ar[d] \\ W \ar@{.>}[ur]^-{i'} \ar[r] & 0}\]
Thus $\delta=(\mathrm{Id}_F)_*\delta=(i'i)_*\delta=(i')_*i_*\delta=0$, and hence $\mathbb{E}(\mathcal{C}\cap \mathcal{W},\mathcal{F})=0$. 
Since isomorphisms are cofibrations, fibrations and weak equivalences, one has $0 \in \mathcal{C}\cap \mathcal{F}\cap \mathcal{W}$. 
Suppose an $\mathbb{E}$-triangle 
$X \overset{i}{\longrightarrow} Y \overset{p}{\longrightarrow} Z \dashrightarrow$. 
If $X,\ Z \in \mathcal{C}\cap \mathcal{W}$, then $0\longrightarrow X$ and $i:X\longrightarrow Y$ are both trivial cofibrations, and hence by $\rm (M3')$ and (M5), their composition $0\longrightarrow Y$ is a trivial cofibration. Thus $Y \in \mathcal{C}\cap \mathcal{W}$. 
If $X,\ Z \in \mathcal{F}$, then $p:Y\longrightarrow Z$ and $Z\longrightarrow 0$ are both fibrations, and hence by $\rm (M3')$, their composition $Y\longrightarrow 0$ is a fibration. 
Thus $Y \in \mathcal{F}$. Therefore $\mathcal{C}\cap \mathcal{W}$ and $\mathcal{F}$ are closed under extensions, and hence $(\mathcal{C}\cap \mathcal{W},\mathcal{F})$ is an $\mathrm{Ext}$-pair. 
To prove completeness, for each $X \in \mathcal{A}$, by (M2), factor $0\longrightarrow X$, one obtains a fibration $p:C\longrightarrow X$ where $C \in \mathcal{C}\cap \mathcal{W}$. 
Hence one has an $\mathbb{E}$-triangle $K \longrightarrow C \overset{p}{\longrightarrow} X \dashrightarrow$. By definition $K \in \mathcal{F}$. 
By (M2), factor $X\longrightarrow 0$, one obtains a trivial cofibration $i:X\longrightarrow F$ where $F \in \mathcal{F}$.  
Hence one has an $\mathbb{E}$-triangle $X \overset{i}{\longrightarrow} F \longrightarrow C' \dashrightarrow$. By definition $C' \in \mathcal{C}\cap \mathcal{W}$. Similarly, one can prove that $(\mathcal{C},\mathcal{F}\cap \mathcal{W})$ is a complete $\mathrm{Ext}$-pair. 

\vskip5pt

Now it suffices to prove the ``two-out-of-three'' property of $\mathcal{W}$. 
Suppose an $\mathbb{E}$-triangle $X \overset{i}{\longrightarrow} Y \overset{p}{\longrightarrow} Z \dashrightarrow$. 
If $X,\ Y \in \mathcal{W}$, then by Lemma~\ref{lem_weq_cone_in_W}, one has $p \in \mathrm{Weq}$, and hence $Z \in \mathcal{W}$ by (M5).
If $Y,\ Z \in \mathcal{W}$, then by Lemma~\ref{lem_weq_cone_in_W}, one has $i \in \mathrm{Weq}$, and hence $X \in \mathcal{W}$ by (M5).
If $X,\ Z \in \mathcal{W}$, then by Lemma~\ref{lem_weq_cone_in_W}, one has $i \in \mathrm{Weq}$, and hence $Y \in \mathcal{W}$ by (M5). 
Therefore $(\mathcal{C},\mathcal{F},\mathcal{W})$ is a Hovey $\mathrm{Ext}$-triple.

\vskip5pt

Conversely, suppose that $(\mathcal{C},\mathcal{F},\mathcal{W})$ is a Hovey $\mathrm{Ext}$-triple.
We will show that $(\mathrm{CoFib}, \mathrm{Fib}, \mathrm{Weq})$ defined in Theorem~$\ref{thm_Hovey_Correspond_extri_cat}$ is an exact weak classical model structure. 

\begin{lem}\label{lem_charact_TCoFib_and_TFib}\ Set $\mathrm{TCoFib}=\{\text{$\mathbb{E}$-inflation}\ f\mid \mathrm{Cone}(f)\in \mathcal{C}\cap \mathcal{W}\}$ and $\mathrm{TFib}=\{\text{$\mathbb{E}$-deflation\ }f\mid \mathrm{CoCone}(f)\in \mathcal{F}\cap \mathcal{W} \}$. Then one has $\mathrm{TCoFib}=\mathrm{CoFib}\cap \mathrm{Weq}$ and $\mathrm{TFib}=\mathrm{Fib}\cap \mathrm{Weq}$.
\end{lem}
\begin{proof} \ We only prove $\mathrm{TCoFib}=\mathrm{CoFib}\cap \mathrm{Weq}$, and $\mathrm{TFib}=\mathrm{Fib}\cap \mathrm{Weq}$ can be obtained dually. 
It is clear that $\mathrm{TCoFib}\subseteq(\mathrm{CoFib}\cap \mathrm{Weq})$. 
Conversely, for $f \in \mathrm{CoFib}\cap \mathrm{Weq}$, one has $f=p i$ with $i \in \mathrm{TCoFib}$ and $p \in \mathrm{TFib}$. 
By Proposition~\ref{prop_pullback_right_comp}, there is a commutative diagram of $\mathbb{E}$-triangles
\[\xymatrix@R=0.4cm{& \bullet \ar@{=}[r] \ar[d]^{i} & \bullet \ar[d]^{f} & \\
\mathrm{CoCone}(p) \ar[r] \ar@{=}[d] & \bullet \ar[r]^{p} \ar[d] & \bullet \ar@{-->}[r] \ar[d] & \\
\mathrm{CoCone}(p) \ar@{.>}[r] & \mathrm{Cone}(i) \ar@{.>}[r] \ar@{-->}[d] & \mathrm{Cone}(f) \ar@{-->}[r] \ar@{-->}[d] & \\& & & \\}\]
Since $\mathrm{Cone}(i),\ \mathrm{CoCone}(p) \in \mathcal{W}$, by the two-out-of-three property of $\mathcal{W}$, one has $\mathrm{Cone}(f)\in \mathcal{W}$, and hence $f \in \mathrm{TCoFib}$. 
\end{proof}
(M1)(Lifting Axiom) \ Assume a commutative square
$$\xymatrix@R=0.4cm{A\ar[r]^-a \ar[d]_-i & X \ar[d]^-p \\
B\ar[r]^-b \ar@{.>}[ru]^-s & Y }$$
with $i\in \mathrm{CoFib}$ and $p\in \mathrm{Fib}$. If $i\in\mathrm{Weq}$, then by Lemma~\ref{lem_charact_TCoFib_and_TFib} one has $\mathrm{Cone}(i)\in \mathcal{C}\cap \mathcal{W}$. Since $p \in \mathrm{Fib}$, one has $\mathrm{CoCone}(p)\in \mathcal{F}$. Since $\mathbb{E}(\mathcal{C}\cap \mathcal{W},\mathcal{F})=0$, one has $\mathbb{E}(\mathrm{Cone}(i),\mathrm{CoCone}(p))=0$. It follows from Lemma~\ref{lem_Ext_Lifting} that there exists a morphism $s: B\longrightarrow X$ such that $a=si,\ b=ps$. If $p \in \mathrm{Weq}$, then the lifting $s:B\longrightarrow X$ can be obtained dually. This completes the proof of $\rm (M1)$.

\vskip5pt

$\rm (M3')$ \ Since $0 \in \mathcal{C}\cap \mathcal{F}$, isomorphisms are both cofibrations and fibrations. Since $\mathcal{C}$ and $\mathcal{F}$ are closed under extension, $\mathrm{CoFib}$ and $\mathrm{Fib}$ are closed under finite direct sums. Then to prove $\rm (M3')$, it suffices to prove the following lemma.
\begin{lem}\label{lem_CoFib_Fib_TCoFib_TFib_cloesd_composi}\ Cofibrations, fibrations, trivial cofibrations and trivial fibrations are all closed under compositions.
\end{lem}
\begin{proof}\ Let $f:X\longrightarrow Y$ and $g:Y\longrightarrow Z$ be inflations in $\mathcal{A}$. By Lemma~\ref{lem_two_inflations_composition}, $gf:X\longrightarrow Z$ is an $\mathbb{E}$-inflation, and there is an $\mathbb{E}$-triangle
$$\xymatrix@C=0.6cm{{\rm Cone}(f)\ar[r]&{\rm Cone}(gf)\ar[r]&{\rm Cone}(g)\ar@{-->}[r]&}$$
If $f,\ g \in \mathrm{CoFib}$, then $\mathrm{Cone}(f),\ \mathrm{Cone}(g) \in \mathcal{C}$. 
Since $\mathcal{C}$ is closed under extensions, one has $\mathrm{Cone}(gf)\in \mathcal{C}$, and hence $gf \in \mathrm{CoFib}$. 
If $f,\ g \in \mathrm{TCoFib}$, then $\mathrm{Cone}(f),\ \mathrm{Cone}(g) \in \mathcal{C}\cap \mathcal{W}$. 
Since $\mathcal{C}$ and $\mathcal{W}$ are closed under extensions, one has $\mathrm{Cone}(gf)\in \mathcal{C}\cap \mathcal{W}$, and hence $gf \in \mathrm{TCoFib}$. Dually, $\mathrm{Fib}$ and $\mathrm{TFib}$ are closed under compositions. 
\end{proof}

$\rm (M4')$ \ Since $\mathcal{F}\cap \mathcal{W}$ and $\mathcal{C}\cap \mathcal{W}$ are closed under extensions, $\mathrm{TCoFib}$ and $\mathrm{TFib}$ are closed under finite direct sums. This completes the proof of $\rm (M4')$.

\vskip5pt

(M2)(Factorization Axiom) \ We will argue that any morphism $f$ factor as $f=pi$ where $i \in \mathrm{TCoFib}$ and $p \in \mathrm{Fib}$; and the other factorization can be obtained dually.

\vskip5pt

Firstly, let $f:X\longrightarrow Y$ be an $\mathbb{E}$-inflation, then there is an $\mathbb{E}$-triangle $X\overset{f}{\longrightarrow}Y\longrightarrow Z \dashrightarrow$.
By completeness of the $\mathrm{Ext}$-pair $(\mathcal{C}\cap \mathcal{W},\mathcal{F})$, there is an $\mathbb{E}$-triangle $\mathrm{CoCone}(\pi) \longrightarrow Q_Z \overset{\pi}{\longrightarrow}Z\dashrightarrow$, where $Q_Z \in \mathcal{C}\cap \mathcal{W}$ and $\mathrm{CoCone}(\pi) \in \mathcal{F}$. 
By Proposition~\ref{prop_pullback}, there is a commutative diagram of $\mathbb{E}$-triangles 
\[\xymatrix@C=3em@R=1.3em{
  & \mathrm{CoCone}(\pi)\ar@{.>}[d]\ar@{=}[r] & \mathrm{CoCone}(\pi)\ar[d] & {}\\
  X\ar@{.>}[r]^-{i}\ar@{=}[d] & Y'\ar@{.>}[r]\ar@{.>}[d]_{p}
    & Q_Z\ar[d]^{\pi}\ar@{-->}[r] & {}\\
  X\ar[r]^-{f} & Y \ar[r]\ar@{-->}[d]
    & Z\ar@{-->}[d]\ar@{-->}[r] & {}\\
  & {} & {} & {}}\]
Hence $f=pi$ with $i \in \mathrm{TCoFib}$ and $p \in \mathrm{Fib}$.

\vskip5pt

Secondly, let $f:X\longrightarrow Y$ be an $\mathbb{E}$-deflation, then there is an $\mathbb{E}$-triangle $K \longrightarrow X\overset{f}{\longrightarrow} Y \dashrightarrow$.
By completeness of the $\mathrm{Ext}$-pair $(\mathcal{C}\cap \mathcal{W},\mathcal{F})$, there is an $\mathbb{E}$-triangle $K \overset{\sigma}{\longrightarrow} R_K \longrightarrow \mathrm{Cone}(\sigma) \dashrightarrow$, where $R_K \in \mathcal{F}$ and $\mathrm{Cone}(\sigma) \in \mathcal{C}\cap \mathcal{W}$. 
By Proposition~\ref{prop: pushout version 1}, there is a commutative diagram of $\mathbb{E}$-triangles 
$$\xymatrix@R=0.6cm{K \ar[r] \ar[d]_{\sigma} & X \ar[r]^{f} \ar@{.>}[d]^{j} & Y \ar@{-->}[r] \ar@{=}[d] & \\
R_K \ar@{.>}[r] \ar[d] & X' \ar@{.>}[r]^{q} \ar@{.>}[d] & Y \ar@{-->}[r]^{\varepsilon_1} &\\
\mathrm{Cone}(\sigma) \ar@{=}[r] \ar@{-->}[d] & \mathrm{Cone}(\sigma) \ar@{-->}[d] && \\
& & & } $$
Hence $f=qj$ with $j \in \mathrm{TCoFib}$ and $q \in \mathrm{Fib}$.

\vskip5pt

Now for any morphism $f:X\longrightarrow Y$, one has $f=(f,1)\binom{1}{0}:X \longrightarrow X \oplus Y \longrightarrow Y$. 
By Corollary~\ref{cor_inflation_and_deflation_matrix}, $(f,1)$ is an $\mathbb{E}$-deflation. 
Hence $(f,1)=p'i'$ with $i' \in \mathrm{TCoFib}$ and $p' \in \mathrm{Fib}$. 
Note that $i'\circ \binom{1}{0}$ is an $\mathbb{E}$-inflation. 
Hence $i'\circ \binom{1}{0}=p''i''$ with $p'' \in \mathrm{Fib}$ and $i'' \in \mathrm{TCoFib}$. 
Therefore $f=p'p''i''$. 
It follows from Lemma~\ref{lem_CoFib_Fib_TCoFib_TFib_cloesd_composi} that $p'p'' \in \mathrm{Fib}$. This completes the proof of (M2).

\vskip5pt

(M5)(Two-out-of-Three Axiom) \ The proofs of the Two-out-of-Three Axiom in \cite{NP} and \cite{Gil} both rely on the $3\times 3$ Lemma, which is equivalent to the weakly idempotent complete condition. Here we provide an alternative proof that avoids using the weakly idempotent complete condition.

\vskip5pt

The authors remark that the main difficulty lies in \textbf{Step 1}. Once \textbf{Step 1} is proved, it is not hard to prove \textbf{Step 2} and \textbf{Step 3}.

\vskip5pt
 
\textbf{Step 1. $\mathrm{Weq}$ is closed under compositions.} \ Let $f:A\longrightarrow Y$ and $g:Y\longrightarrow B$ be weak equivalences. 
By definition, one has $f=pj:A\longrightarrow X\longrightarrow Y$ and $g=qi:Y\longrightarrow Z\longrightarrow B$ with $i,\ j \in \mathrm{TCoFib}$ and $p,\ q \in \mathrm{TFib}$. 
Hence there are $\mathbb{E}$-triangles $K\longrightarrow X \overset{p}{\longrightarrow} Y\dashrightarrow$ with $K \in \mathcal{F}\cap \mathcal{W}$ and $Y\overset{i}{\longrightarrow} Z \longrightarrow G\dashrightarrow$ with $G \in \mathcal{C}\cap \mathcal{W}$. 
By completeness of the $\mathrm{Ext}$-pair $(\mathcal{C},\mathcal{F}\cap \mathcal{W})$, there is an $\mathbb{E}$-triangle $X\overset{a}{\longrightarrow}F\longrightarrow C\dashrightarrow$ with $F \in \mathcal{F}\cap \mathcal{W}$ and $C \in \mathcal{C}$. 
By Proposition~\ref{prop: ET4 version homotopy} there is a commutative diagram of $\mathbb{E}$-triangles
$$\xymatrix@R=0.4cm{
K \ar[r] \ar@{=}[d] & X \ar[r]^{p} \ar[d]_{a} & Y \ar@{-->}[r] \ar@{.>}[d] & \\
K \ar@{.>}[r] & F \ar@{.>}[r] \ar[d] & D \ar@{-->}[r] \ar@{.>}[d] & \\
& C \ar@{=}[r] \ar@{-->}[d] & C \ar@{-->}[d] & \\
& & & }$$
such that $X \overset{\binom{p}{a}}{\longrightarrow}Y \oplus F \longrightarrow D \dashrightarrow$ is an $\mathbb{E}$-triangle. 
Since $K,\ F \in \mathcal{W}$, by the two-out-of-three property of $\mathcal{W}$, one has $D \in \mathcal{W}$.

\vskip5pt

Note that there is an $\mathbb{E}$-triangle $Y \oplus F \overset{\left(\begin{smallmatrix} i & 0 \\ 0 & 1 \end{smallmatrix}\right)}{\longrightarrow} Z \oplus F \longrightarrow G \dashrightarrow$, which is the direct sum of $Y\overset{i}{\longrightarrow} Z \longrightarrow G\dashrightarrow$ and $F\overset{\mathrm{Id}_F}{\longrightarrow} F\longrightarrow 0\dashrightarrow$. 
By (ET4), there is a commutative diagram of $\mathbb{E}$-triangles
\[\xymatrix@R=0.6cm{X \ar[r]^-{\binom{p}{a}} \ar@{=}[d] & Y \oplus F \ar[r] \ar[d]^{\left(\begin{smallmatrix} i & 0 \\ 0 & 1 \end{smallmatrix}\right)} & D \ar@{.>}[d] \ar@{-->}[r] & \\ X \ar[r]^-{\binom{ip}{a}} & Z \oplus F \ar@{.>}[r] \ar[d] & E \ar@{-->}[r] \ar@{.>}[d] & \\ & G \ar@{=}[r] \ar@{-->}[d] & G \ar@{-->}[d]& \\ &&&}\]
Since $D,\ G \in \mathcal{W}$, by the two-out-of-three property of $\mathcal{W}$, one has $E \in \mathcal{W}$.
By completeness of the $\mathrm{Ext}$-pair $(\mathcal{C}\cap \mathcal{W},\mathcal{F})$, there is an $\mathbb{E}$-triangle $H \longrightarrow Q \longrightarrow E\dashrightarrow$ with $Q \in \mathcal{C}\cap \mathcal{W}$ and $H \in \mathcal{F}$. 
By the two-out-of-three property of $\mathcal{W}$, one has $H \in \mathcal{F}\cap \mathcal{W}$.
It follows from Proposition~\ref{prop_pullback} that there is a commutative diagram of $\mathbb{E}$-triangles
$$\xymatrix@R=0.5cm{& H \ar@{.>}[d] \ar@{=}[r] & H \ar[d] & {} \\
X \ar@{.>}[r]^-{b} \ar@{=}[d] & L \ar@{.>}[r] \ar@{.>}[d]^c & Q \ar[d] \ar@{-->}[r] & {}\\
X \ar[r]^-{\binom{ip}{a}} & Z \oplus F \ar[r] \ar@{-->}[d] & E \ar@{-->}[r] \ar@{-->}[d] & {}\\
& & & }$$
Since $Q \in \mathcal{C}\cap \mathcal{W}$ and $H \in \mathcal{F}\cap \mathcal{W}$, one has $b \in \mathrm{TCoFib}$ and $c \in \mathrm{TFib}$. Hence $ip=(1,0)\binom{ip}{a}=((1,0)c)\circ b$. 
Therefore $gf=qipj=(q(1,0)c)\circ(bj)$. 
Since $(1,0):Z\oplus F\longrightarrow Z$ is an $\mathbb{E}$-deflation with $\mathrm{CoCone}(1,0)=F \in \mathcal{F}\cap \mathcal{W}$, one has $(1,0) \in \mathrm{TFib}$.
By Lemma~\ref{lem_CoFib_Fib_TCoFib_TFib_cloesd_composi}, one has $q(1,0)c \in \mathrm{TFib}$ and $bj \in \mathrm{TCoFib}$. Therefore $gf \in \mathrm{Weq}$. This completes the proof of \textbf{Step 1}.

\vskip5pt

\textbf{Step 2. If $gf,\ f\in\mathrm{Weq}$, then $g\in\mathrm{Weq}$.} \ 
By (M2), factor $g=r\ell$ with $\ell\in\mathrm{TCoFib}$ and $r\in\mathrm{Fib}$.
By Step~1, one has $\ell f\in\mathrm{Weq}$, and $r(\ell f)=gf\in\mathrm{Weq}$.
Thus it suffices to prove that if $gf,\ f\in\mathrm{Weq}$ and $g \in \mathrm{Fib}$, then $g\in\mathrm{TFib}$.

\vskip5pt

Assume $gf,\ f\in\mathrm{Weq}$ and $g \in \mathrm{Fib}$. By definition, factor $f$ as $f=pi$ with $i\in\mathrm{TCoFib}$ and $p\in\mathrm{TFib}$; factor $gf$ as $gf=qj$ with $j\in\mathrm{TCoFib}$ and $q\in\mathrm{TFib}$, see
\[\xymatrix@R=0.4em{A \ar[rr]^f \ar[rd]_i & & Y \\ & X \ar[ru]_p&}  \qquad\text{and}\qquad \xymatrix@R=0.4em{A \ar[rr]^{gf} \ar[rd]_j & & B \\ & Z \ar[ru]_q&} \]
Since $qj=gf=(gp)i$, by (M1) there exists a morphism $d:X\longrightarrow Z$ such that the following diagram commutes
\[\xymatrix@R=0.4cm@C=3em{
 A\ar[r]^-{j}\ar[d]_{i} & Z\ar[d]^{q}\\
 X\ar[r]^-{gp}\ar@{.>}[ru]^-{d} & B
}\]
By (M2), factor $d$ as $d=cb:X\xrightarrow{b}L\xrightarrow{c}Z$ with $b\in\mathrm{TCoFib}$ and $c\in\mathrm{Fib}$. 
By Lemma~\ref{lem_CoFib_Fib_TCoFib_TFib_cloesd_composi}, one has $bi\in\mathrm{TCoFib}$. Since $c(bi)=j$, by Proposition~\ref{prop_pullback_right_comp}, there is a commutative diagram of $\mathbb{E}$-triangles
\[\xymatrix@R=0.6cm{
 & \mathrm{CoCone}(c)\ar@{=}[r]\ar[d]
 & \mathrm{CoCone}(c)\ar@{.>}[d] & \\
 A\ar[r]^{bi}\ar@{=}[d]
 & L\ar[r]\ar[d]_{c}
 & \mathrm{Cone}(bi)\ar@{-->}[r]\ar@{.>}[d] & \\
 A\ar[r]^{j}
 & Z\ar[r]\ar@{-->}[d]
 & \mathrm{Cone}(j)\ar@{-->}[r]\ar@{-->}[d] & \\
 & & &
}\]
Since $\mathrm{Cone}(bi),\ \mathrm{Cone}(j)\in\mathcal{W}$, by the two-out-of-three property of $\mathcal{W}$, one has $\mathrm{CoCone}(c)\in\mathcal{W}$. Since $c\in\mathrm{Fib}$, it follows that $c\in\mathrm{TFib}$. 

\vskip5pt

Note that $gp=qd=(qc)b$. By Lemma~\ref{lem_CoFib_Fib_TCoFib_TFib_cloesd_composi}, one has $qc\in\mathrm{TFib}$ and $gp\in\mathrm{Fib}$. 
By Proposition~\ref{prop_pushout_left_comp}, there is a commutative diagram of $\mathbb{E}$-triangles
\[\xymatrix@R=0.6cm{
 \mathrm{CoCone}(gp)\ar[r]\ar@{.>}[d]
 & X\ar[r]^{gp}\ar[d]_{b}
 & B\ar@{-->}[r]\ar@{=}[d] & \\
 \mathrm{CoCone}(qc)\ar[r]\ar@{.>}[d]
 & L\ar[r]^{qc}\ar[d]
 & B\ar@{-->}[r] & \\
 \mathrm{Cone}(b)\ar@{=}[r]\ar@{-->}[d]
 & \mathrm{Cone}(b)\ar@{-->}[d] & & \\
 & & &
}\]
Since $\mathrm{CoCone}(qc),\ \mathrm{Cone}(b)\in\mathcal{W}$, by the two-out-of-three property of $\mathcal{W}$, one has $\mathrm{CoCone}(gp)\in\mathcal{W}$. 
Hence $gp\in\mathrm{TFib}$.

\vskip5pt

Finally, since $p$ and $g$ are $\mathbb{E}$-deflations, by Lemma~\ref{lem_two_inflations_composition}, one has an $\mathbb{E}$-triangle
\[\xymatrix{\mathrm{CoCone}(p)\ar[r] & \mathrm{CoCone}(gp)\ar[r] & \mathrm{CoCone}(g)\ar@{-->}[r] & }\]
Since $\mathrm{CoCone}(p),\ \mathrm{CoCone}(gp)\in\mathcal{W}$, by the
two-out-of-three property of $\mathcal{W}$, one has $\mathrm{CoCone}(g)\in\mathcal{W}$. 
Therefore $g\in\mathrm{TFib}$.
This completes the proof of \textbf{Step~2}.

\vskip5pt

\textbf{Step 3. If $gf,\ g\in\mathrm{Weq}$, then $f\in\mathrm{Weq}$.} \ This can be proved dually.

\vskip5pt

This completes the proof of (M5). Therefore $(\mathrm{CoFib}, \mathrm{Fib}, \mathrm{Weq})$ is a weak classical model structure on $\mathcal{A}$. 
Clearly, the class of cofibrant objects is $\mathcal{C}$, and the class of fibrant objects is $\mathcal{F}$. 
It follows from the ``two-out-of three'' property of $\mathcal{W}$ that the class of trivial objects is $\mathcal{W}$. 
Hence by definition $(\mathrm{CoFib}, \mathrm{Fib}, \mathrm{Weq})$ is an exact weak classical model structure. This completes the proof of Theorem~\ref{thm_Hovey_Correspond_extri_cat}.
\end{proof}

Note that in exact categories, inflations are closed under pushouts and deflations are closed under pullbacks. Hence it is easy to see that for Hovey $\mathrm{Ext}$-triples in exact categories, the corresponding weak classical model structure $(\mathrm{CoFib},\mathrm{Fib},\mathrm{Weq})$ is classical. Therefore one has the following corollary, which strengthens Gillespie's theorem \cite[Theorem~A.2]{Gil}.

\begin{cor}\label{cor_Hovey_Correspond_exact_cat}\  Assume $(\mathcal{A},\mathbb{E}, \mathfrak{s})$ an exact category.
Then there is a one-to-one correspondence between the class of all exact classical model structures on $\mathcal{A}$ and the class of all Hovey $\mathrm{Ext}$-triples in $\mathcal{A}$, given by
$$(\mathrm{CoFib},\  \mathrm{Fib},\  \mathrm{Weq})\mapsto (\mathcal C, \mathcal F, \mathcal W)$$
where $\mathcal C$, $\mathcal F$, and $\mathcal W$ are the classes of cofibrant objects, fibrant objects, and trivial objects, respectively; and the inverse is given by
$$(\mathcal{C},\ \mathcal{F},\ \mathcal{W})\mapsto (\mathrm{CoFib},\  \mathrm{Fib},\  \mathrm{Weq})
$$
where $\mathrm{CoFib}=\{\text{inflation}\ f\mid \mathrm{Cone}(f)\in \mathcal{C}\}$, \ $\mathrm{Fib} =\{\text{deflation\ }f\mid \mathrm{CoCone}(f)\in \mathcal{F}\}$ and
$$\mathrm{Weq} =\{pi\mid i \ \text{is an inflation}, \mathrm{Cone}(i)\in \mathcal{C}\cap \mathcal{W}, \ p\ \text{is a deflation},  \mathrm{CoCone}(p)\in \mathcal{F}\cap \mathcal{W}\}.$$
\end{cor}
\subsection{\bf The triangulated structure on the homotopy category}

The Nakaoka--Palu theorem \cite[Theorem~6.20]{NP} proves the triangulated structure of the homotopy category of an exact (closed) model structure on a weakly idempotent complete extriangulated category. 
This Nakaoka--Palu theorem can also be obtained from the localization theory of extriangulated categories developed by Nakaoka, Ogawa and Sakai, see \cite[Example~4.17(5), Corollary~4.27]{NOS}.
Recently, Li, Gao and Zhang \cite[Theorem~3.5]{LGZ} provided an alternative proof of Nakaoka--Palu theorem by using the classical construction of distinguished triangles given by A. Heller \cite{Heller} and D. Happel \cite{Hap1,Hap2}. All of \cite{NP}, \cite{NOS} and \cite{LGZ} assume weakly idempotent complete condition.

\vskip5pt

In this section, we prove the triangulated structure of the homotopy category of an exact weak classical model structure on an arbitrary extriangulated category.

\vskip5pt

We choose to follow and modify the original proof of Nakaoka--Palu \cite{NP} to show that, to obtain the triangulated structure of the homotopy category, the weakly idempotent complete condition and the full statement of the Retract Axiom is not necessary. 

\vskip5pt

There are three parts in \cite[Section~5, Section~6]{NP} that use the weakly idempotent complete condition. 
The first part is one side of the Hovey Correspondence in \cite[Section~5.3]{NP}. We have developed the Hovey Correspondence in our setting, see Theorem~\ref{thm_Hovey_Correspond_extri_cat}.
The second part is obtaining the suspension functor on $\mathrm{Ho}(\mathcal{A})$, see \cite[Section~6.1]{NP}. \cite[Lemma~6.5]{NP} uses $3\times 3$ lemma to show that the suspension functor sends trivial fibrations in $\mathcal{A}$ to isomorphisms in $\mathrm{Ho}(\mathcal{A})$. 
Our modification is Proposition~\ref{prop_the_suspension_functor}, which uses Lemma~\ref{lem:weak equi completion} to show that the suspension functor sends weak equivalences in $\mathcal{A}$ to isomorphisms in $\mathrm{Ho}(\mathcal{A})$. 
The third part is the proof of Nakaoka--Palu theorem \cite[Theorem~6.20]{NP}. In proving (TR3), they use \cite[Corollary~6.17, Remark~6.18]{NP}. Their proof of \cite[Corollary~6.17, Remark~6.18]{NP} relies on the $3\times 3$ lemma. We provide an alternative proof that do not use the $3\times 3$ lemma, see Lemma~\ref{lem:cofib_fib_replacement}.

\vskip5pt

Moreover, \cite[Corollary~5.25, Remark~5.26]{NP} is important in proving (TR1) and (TR3) of \cite[Theorem~6.20]{NP}. We have generalized these results to weak classical model structures on arbitrary additive categories, see Corollary~\ref{cor_add_quotient_conjecture}, Corollary~\ref{cor_f_equals_to_gamma_h}, and Corollary~\ref{cor_factor_through_CFW}. 

\vskip5pt

Throughout this subsection, $(\mathrm{CoFib}, \ \mathrm{Fib}, \ \mathrm{Weq})$ is an exact weak classical model structure on an extriangulated category $(\mathcal{A},\mathbb{E}, \mathfrak{s})$,
$\mathrm{Ho}(\mathcal{A})$ is its homotopy category, $\gamma:\mathcal{A}\longrightarrow \mathrm{Ho}(\mathcal{A})$ is the localization functor, and $(\mathcal{C},\mathcal{F},\mathcal{W})$ is the corresponding Hovey Ext-triple.
\subsubsection{\bf Suspension and loop functors} \ Following \cite[Section~6.1]{NP},  we will define the suspension functor $\Sigma: \mathrm{Ho}(\mathcal{A})\longrightarrow \mathrm{Ho}(\mathcal{A})$ and the loop functor $\Omega:\mathrm{Ho}(\mathcal{A})\longrightarrow\mathrm{Ho}(\mathcal{A})$.

\vskip5pt

By the completeness of the Ext-pair $(\mathcal{C},\mathcal{F}\cap\mathcal{W})$, for any object $X\in \mathcal{A}$, there is an $\mathbb{E}$-triangle $X \overset{i_X}{\longrightarrow} M_X \overset{p_{_X}}{\longrightarrow} \Sigma X \overset{\delta_{_X}}{\dashrightarrow}$
with $M_X \in \mathcal{F}\cap\mathcal{W}$ and $\Sigma X \in \mathcal{C}$, called a {\it suspension sequence} of $X$. Also, by the completeness of the Ext-pair $(\mathcal{C}\cap\mathcal{W},\mathcal{F})$, for any object $X$ in $\mathcal{A}$, there is an $\mathbb{E}$-triangle  $\Omega X \overset{j_{_X}}{\longrightarrow} K_X \overset{q_{_X}}{\longrightarrow} X \overset{\varepsilon_{_X}}{\dashrightarrow}$
with $K_X \in \mathcal{C}\cap\mathcal{W}$ and $\Omega X \in \mathcal{F}$, called a {\it loop sequence} of $X$.

\vskip5pt

For each object $X\in \mathcal{A}$, fix a suspension sequence $X \overset{i_X}{\longrightarrow} M_X \overset{p_{_X}}{\longrightarrow} \Sigma X \overset{\delta_{_X}}{\dashrightarrow}$. For any morphism $f: X \longrightarrow Y$ in $\mathcal{A}$, applying
$\mathcal{A}(-, M_Y)$ one gets a morphism $k: M_X\longrightarrow M_Y$. Then by (ET3), there exists a morphism $g: \Sigma X \longrightarrow \Sigma Y$ in $\mathcal{A}$ such that the following diagram commutes:
$$\xymatrix@R=0.4cm{X \ar[r]^{i_X} \ar[d]_{f} & M_X \ar[r]^{p_{_X}} \ar@{.>}[d]_{k} & \Sigma X \ar@{-->}[r]^{\delta_{_X}} \ar@{.>}[d]^{g} & {} \\
Y \ar[r]^{i_{_Y}} & M_Y \ar[r]^{p_{_Y}} & \Sigma Y \ar@{-->}[r]^{\delta_{_Y}} & {}}$$ and $f_*\delta_{_X} =g^*\delta_{_Y}$. Define $\Sigma f := \gamma(g)\in \mathrm{Ho}(\mathcal{A})$.
Then $\Sigma: \mathcal{A} \longrightarrow \mathrm{Ho}(\mathcal{A})$ is a well-defined functor (\cite[6.2]{NP}) and $\Sigma$ is additive.
\vskip5pt

The following proposition is obtained in \cite[Corollary~6.6]{NP} for exact (closed) model structures on weakly idempotent complete extriangulated categories. 
Their proof (see \cite[Lemma~6.5]{NP}) relies on the $3\times 3$ lemma. Our proof here uses Lemma~\ref{lem:weak equi completion} to avoid using the $3\times 3$ lemma.
\begin{prop}\label{prop_the_suspension_functor} \ Let $(\mathrm{CoFib}, \ \mathrm{Fib}, \ \mathrm{Weq})$ be an exact weak classical model structure on an extriangulated category $\mathcal{A}$. Then the functor $\Sigma:\mathcal{A}\longrightarrow \mathrm{Ho}(\mathcal{A})$ induces an endofunctor of $\mathrm{Ho}(\mathcal{A})$, which is also denoted by $\Sigma$. Thus $\Sigma f$ for a morphism in $\mathcal{A}$ will be denoted also by $\Sigma \gamma(f)$.
\end{prop}
\begin{proof}\ 
Since $M_X,\ M_Y \in \mathcal{W}$, any morphism $k: M_X \longrightarrow M_Y$ is a weak equivalence. If $f$ is a weak equivalence in $\mathcal{A}$, then the above $g$ can be chosen to be a weak equivalence $g$ such that $\Sigma f=\gamma(g)$, by Lemma \ref{lem:weak equi completion}. Thus, $\Sigma$ sends weak equivalences in $\mathcal{A}$ to isomorphisms in $\mathrm{Ho}(\mathcal{A})$. By the universal property of the localization functor, $\Sigma: \mathcal{A} \longrightarrow \mathrm{Ho}(\mathcal{A})$ induces a functor $\bar\Sigma: \mathrm{Ho}(\mathcal{A}) \longrightarrow \mathrm{Ho}(\mathcal{A})$ such that $\Sigma = \bar\Sigma \circ \gamma$.
\end{proof}
For objects $X,\ Y$ in $\mathcal A$, let $(X\oplus Y,\ e^X,\ e^Y)$ be the coproduct of $X$ and $Y$ in $\mathcal A$. Since the functor $\gamma:\mathcal A \longrightarrow \mathrm{Ho}(\mathcal A)$ is additive (c.f. Lemma \ref{lem_local_add_fun}), $(X\oplus Y,\ \gamma(e^X),\ \gamma(e^Y))$ is the coproduct of $ X$ and $Y$ in $\mathrm{Ho}(\mathcal A)$.
Since  $\Sigma:\mathcal A \longrightarrow \mathrm{Ho}(\mathcal A)$ is an additive functor, $(\Sigma(X\oplus Y),\ \Sigma e^X,\ \Sigma e^Y)$ is the coproduct of $\Sigma X$ and $\Sigma Y$ in $\mathrm{Ho}(\mathcal A)$.
Thus, the functor $\Sigma:\mathrm{Ho}(\mathcal A)\longrightarrow\mathrm{Ho}(\mathcal A)$ preserves finite coproducts in $\mathrm{Ho}(\mathcal A)$, and hence $\Sigma$ is additive, which is called the {\it suspension functor}.

\vskip5pt

Dually, for any object $X\in \mathcal{A}$, fix a loop sequence $\Omega X \overset{j_{_X}}{\longrightarrow} K_X \overset{q_{_X}}{\longrightarrow} X \overset{\varepsilon_{_X}}{\dashrightarrow}$.
For any morphism $f: X \longrightarrow Y$ in $\mathcal{A}$, there exists a morphism $h: \Omega X \longrightarrow \Omega Y$ in $\mathcal{A}$ such that $h_* \varepsilon_{_X} = f^* \varepsilon_Y$. Define $\Omega f := \gamma(h) \in \mathrm{Ho}(\mathcal{A})$. Then $\Omega: \mathcal{A} \longrightarrow \mathrm{Ho}(\mathcal{A})$ is an additive functor.
Similarly, $\Omega$ induces an additive functor $\bar\Omega: \mathrm{Ho}(\mathcal{A}) \longrightarrow \mathrm{Ho}(\mathcal{A})$ such that $\Omega = \bar\Omega \circ \gamma$, which is called the {\it loop functor}, and will be simply denoted by $\Omega$.

\subsubsection{\bf Connecting morphism} \ Following \cite[Section~6.1]{NP}, we will define the connecting morphism and show that $\Sigma$ and $\Omega$ are quasi-inverse to each other.

\begin{defn}[{\cite[Definition 6.9]{NP}}]\label{def:connecting_morphism} \ For objects $X,\ Z\in \mathcal{A}$, define the connecting morphisms $l:\mathbb{E}(Z,X)\longrightarrow \mathrm{Hom}_{\mathrm{Ho}(\mathcal{A})}(Z,\Sigma X)$ by the following. Let $\delta \in \mathbb{E}(Z,X)$. Take a span of morphisms $(Z\xleftarrow{w}D\xrightarrow{d}\Sigma X)$ for some $D \in \mathcal{A}$, which satisfy 
\begin{equation}\label{eq:connecting_condition}
w\in \mathrm{TFib} \quad \text{and} \quad w^*\delta=d^* \delta_{_X}. 
\end{equation}
Then define $l(\delta)=\gamma(d)\circ\gamma(w)^{-1}$.
\end{defn}

\begin{prop}[{\cite[Claim 6.10]{NP}}]\label{prop_l_well_defined} \ For any objects $X,\ Z\in \mathcal A$ and $\mathbb{E}$-extensions $\delta \in \mathbb{E}(Z,X)$, $l(\delta)$ is well-defined, that is, one has the following.

\vskip5pt
    
$(1)$ There is at least one span of morphisms $(Z\xleftarrow{w}D\xrightarrow{d}\Sigma X)$ satisfying \eqref{eq:connecting_condition}.

\vskip5pt
    
$(2)$ If both spans $(Z\xleftarrow{w}D\xrightarrow{d}\Sigma X)$ and $(Z\xleftarrow{w'}D'\xrightarrow{d'}\Sigma X)$ satisfy \eqref{eq:connecting_condition}, then $\gamma(d)\circ\gamma(w)^{-1}=\gamma(d')\circ\gamma(w')^{-1}$.
\end{prop}
\begin{proof} \ (1) \ For any $\mathbb{E}$-triangle $X\xrightarrow{i}Y\xrightarrow{p}Z\overset{\delta}{\dashrightarrow}$, take the suspension sequence $X \overset{i_X}{\longrightarrow} M_X \overset{p_{_X}}{\longrightarrow} \Sigma X \overset{\delta_{_X}}{\dashrightarrow}$ of $X$.
Then there is a commutative diagram of $\mathbb{E}$-triangles by Proposition~\ref{prop: pushout version 1}
$$\xymatrix@R=0.4cm{
  X \ar[r]^i \ar[d]_{i_X}
    & Y \ar[r]^p \ar@{.>}[d]
    & Z \ar@{=}[d] \ar@{-->}[r]^\delta
    & {} \\
  M_X \ar@{.>}[r] \ar[d]_{p_{_X}}
    & D \ar@{.>}[r]^w \ar@{.>}[d]^d
    & Z \ar@{-->}[r]^{(i_X)_*\delta}
    & {} \\
  \Sigma X \ar@{=}[r] \ar@{-->}[d]_{\delta_{_X}}
    & \Sigma X \ar@{-->}[d]^{i_*\delta_{_X}}
    & & \\
  {} & {} & &}$$ 
such that $w^*\delta+d^*\delta_{_X}=0$. Hence $w^*\delta=(-d)^*\delta_{_X}$. Since $M_X \in \mathcal{F}\cap \mathcal{W}$, one has $w \in \mathrm{TFib}$.

\vskip5pt

(2) \ Suppose that there are two spans of morphisms $(Z\xleftarrow{w}D\xrightarrow{d}\Sigma X)$ and $(Z\xleftarrow{w'}D'\xrightarrow{d'}\Sigma X)$ satisfying \eqref{eq:connecting_condition}. 
By Proposition~\ref{prop_pullback}, there is a commutative diagram of $\mathbb{E}$-triangles 
$$\xymatrix@R=0.4cm{
    & G \ar@{=}[r] \ar@{.>}[d]
    & G \ar[d]
    & {} \\
  F \ar@{.>}[r] \ar@{=}[d]
    & E \ar@{.>}[r]^{e'} \ar@{.>}[d]_e
    & D' \ar[d]_{w'} \ar@{-->}[r]
    & {} \\
  F \ar[r]
    & D \ar[r]^w \ar@{-->}[d]
    & Z \ar@{-->}[r] \ar@{-->}[d]
    & {} \\
    & {} & {} &}$$
Since $w,\ w'\in \mathrm{TFib}$, one has $F,\  G \in \mathcal{F}\cap \mathcal{W}$, and hence $e,\ e'\in \mathrm{TFib}$. 
Note that $$(de-d'e')^*\delta_{_X}=e^*d^*\delta_{_X}-(e')^*(d')^*\delta_{_X}=e^*w^*\delta-(e')^*(w')^*\delta=(we-w'e')^*\delta=0^*\delta=0.$$ 
By Lemma~\ref{cor_extri_factorization}, $(de-d'e')$ factors through $M_X$, and hence $\gamma(d)\gamma(e)=\gamma(d')\gamma(e')$ in $\mathrm{Ho}(\mathcal{A})$. Therefore
$$\gamma(d)\gamma(w)^{-1}=\gamma(d')\gamma(e')\gamma(e)^{-1}\gamma(w)^{-1}=\gamma(d')\gamma(e')\gamma(e')^{-1}\gamma(w')^{-1}=\gamma(d')\gamma(w')^{-1}.$$
This completes the proof.
\end{proof}

\begin{lem}[{\cite[Lemma~6.13]{NP}}]\label{lem:l_functorial} \ For any commutative diagram of $\mathbb{E}$-triangles in $\mathcal{A}
$\[\xymatrix@R=0.4cm{X\ar[r]^i \ar[d]_f & Y \ar[r]^p \ar[d]_g & Z \ar[d]^h \ar@{-->}[r]^{\delta}&\\
X'\ar[r]^{i'} & Y' \ar[r]^{p'} & Z' \ar@{-->}[r]^{\delta'} & }\]
with $f_*\delta=h^*\delta'$, one has the following commutative diagram in $\mathrm{Ho}(\mathcal{A})$
\[\xymatrix@R=0.4cm{Z \ar[r]^{l(\delta)} \ar[d]_{\gamma(h)} & \Sigma X\ar[d]^{\Sigma \gamma(f)}\\ Z'\ar[r]^{l(\delta')} & \Sigma X'}\]
\end{lem}
\begin{proof} \ By Proposition~\ref{prop: pushout homotopy}, there are two commutative diagrams of $\mathbb{E}$-triangles
\[\xymatrix@R=0.4cm{
  X \ar[r]^i \ar[d]^{i_X}
    & Y \ar[r]^p \ar@{.>}[d]
    & Z \ar@{=}[d] \ar@{-->}[r]^\delta
    & {} \\
  M_X \ar@{.>}[r] \ar[d]
    & D \ar@{.>}[r]^w \ar@{.>}[d]^d
    & Z \ar@{-->}[r]^{(i_X)_*\delta}
    & {} \\
  \Sigma X \ar@{=}[r] \ar@{-->}[d]^{\delta_{_X}}
    & \Sigma X \ar@{-->}[d]^{i_*\delta_{_X}}
    & & \\
  {} & {} & &} \hspace{14mm}
\xymatrix@R=0.4cm{
  X' \ar[r]^{i'} \ar[d]^{i_{_{X'}}}
    & Y' \ar[r]^{p'} \ar@{.>}[d]
    & Z' \ar@{=}[d] \ar@{-->}[r]^{\delta'}
    & {} \\
  M_{X'} \ar@{.>}[r] \ar[d]
    & D' \ar@{.>}[r]^{w'} \ar@{.>}[d]^{d'}
    & Z' \ar@{-->}[r]^{(i_{_{X'}})_*\delta'}
    & {} \\
  \Sigma X' \ar@{=}[r] \ar@{-->}[d]^{\delta_{_{X'}}}
    & \Sigma X' \ar@{-->}[d]^{(i')_*\delta_{_{X'}}}
    & & \\
  {} & {} & &
}
\]
such that $d^*\delta_{_X}+w^*\delta=0$ and $(d')^*\delta_{_{X'}}+(w')^*\delta'=0$. Since $M_X, \ M_{X'} \in \mathcal{F}\cap \mathcal{W}$, one has $w,\ w' \in \mathrm{TFib}$. 
By definition $l(\delta)=-\gamma(d)\gamma(w)^{-1}$ and $l(\delta')=-\gamma(d')\gamma(w')^{-1}$. Consider the following commutative diagram of suspension sequences $$\xymatrix@R=0.4cm{
  X \ar[r]^{i_X} \ar[d]_f
    & M_X \ar[r]^{p_{_X}} \ar@{.>}[d]^k
    & \Sigma X \ar@{-->}[r]^{\delta_{_X}} \ar@{.>}[d]^{f'}
    & {} \\
  X' \ar[r]^{i_{_{X'}}}
    & M_{X'} \ar[r]^{p_{X'}}
    & \Sigma X' \ar@{-->}[r]^{\delta_{_{X'}}}
    & {}
}$$ where $f_*\delta_{_X}=(f')^*\delta_{_{X'}}$. 
By definition, one has $\Sigma \gamma(f)=\gamma(f')$. 
Since $k_*(i_X)_*\delta=(ki_X)_*\delta=(i_{_{X'}}f)_*\delta=(i_{_{X'}})_*f_*\delta=(i_{_{X'}})_*h^*\delta'=h^*(i_{_{X'}})_*\delta'$, by (ET2), there is a morphism $m:D\longrightarrow D'$ such that the following diagram of $\mathbb{E}$-triangles commutes in $\mathcal{A}$
$$
\xymatrix@R=0.4cm{
  M_X \ar[r] \ar[d]_k
    & D \ar[r]^w \ar@{.>}[d]_m
    & Z \ar[d]_h \ar@{-->}[r]^{(i_X)_*\delta}
    & {} \\
  M_{X'} \ar[r]
    & D' \ar[r]^{w'}
    & Z' \ar@{-->}[r]^{(i_{_{X'}})_*\delta'}
    & {}}$$
Note that
\begin{align*}
(d'm)^*\delta_{_{X'}}&=m^*(d')^*\delta_{_{X'}}=-m^*(w')^*\delta'=-(w'm)^*\delta'=-(hw)^*\delta'=-w^*h^*\delta'\\
&=-w^*f_*\delta=-f_*w^*\delta=f_*d^*\delta_{_X}=d^*f_*\delta_{_X}=d^*(f')^*\delta_{_{X'}}=(f'd)^*\delta_{_{X'}}
\end{align*}
Thus $(d'm-f'd)^*\delta_{_{X'}}=0$. 
It follows from Lemma~\ref{cor_extri_factorization} that ($d'm-f'd$) factors through $M_{X'}$, and hence $\gamma(d')\circ\gamma(m)=\gamma(f')\circ\gamma(d)=(\Sigma\gamma(f))\circ \gamma(d)$. Therefore one has the following commutative diagrams in $\mathrm{Ho}(\mathcal{A})$ 
$$
\xymatrix@R=0.6cm@C=1.2cm{Z \ar[d]_{\gamma(h)}& D \ar[l]_{\gamma(w)} \ar[r]^{-\gamma(d)} \ar[d]^{\gamma(m)}
    & \Sigma X \ar[d]^{\Sigma f} \\Z'
    & D' \ar[l]_{\gamma(w')} \ar[r]^{-\gamma(d')}
    & \Sigma X'}$$
Note that $l(\delta)=-\gamma(d)\gamma(w)^{-1}$ and $l(\delta')=-\gamma(d')\gamma(w')^{-1}$. 
This completes the proof.
\end{proof}

The following proposition is obtained in \cite[Proposition 6.14]{NP} for exact (closed) model structures
on weakly idempotent complete extriangulated categories. Our proof here is same as \cite{NP}.
\begin{prop}\label{prop_suspension_functor_is_equivalence} \ Let $(\mathrm{CoFib}, \ \mathrm{Fib}, \ \mathrm{Weq})$ be an exact weak classical model structure on an extriangulated category $\mathcal{A}$, and let $\Sigma, \Omega: \mathrm{Ho}(\mathcal{A}) \longrightarrow \mathrm{Ho}(\mathcal{A})$ be the suspension functor and the loop functor, respectively.
Then  $\mathrm{Id} \cong \Sigma\Omega $ and $\mathrm{Id}\cong \Omega\Sigma$.
\end{prop}
\begin{proof} \ We will define a natural isomorphism $\eta:\mathrm{Id}\longrightarrow \Sigma\Omega$. 
For each $X \in \mathcal{A}$, one has the loop sequence $\Omega X \overset{j_{_X}}{\longrightarrow} K_X \overset{q_{_X}}{\longrightarrow} X \overset{\varepsilon_{_X}}{\dashrightarrow}$ of $X$ and the suspension sequence $\Omega X \overset{i_{_{\Omega X}}}{\longrightarrow} L_{\Omega X} \overset{p_{_{\Omega X}}}{\longrightarrow} \Sigma\Omega X \overset{\delta_{\Omega X}}{\dashrightarrow}$ of $\Omega X$.
By Proposition \ref{prop: pushout version 1}, there is a commutative diagram of $\mathbb{E}$-triangles $$
\xymatrix@R=0.4cm{
  \Omega X \ar[r]^{j_{_X}} \ar[d]_{i_{_{\Omega X}}}
    & K_{X} \ar[r]^{q_{_X}} \ar@{.>}[d]
    & X \ar@{=}[d] \ar@{-->}[r]^{\varepsilon_{_X}}
    & {} \\
    L_{\Omega X} \ar@{.>}[r] \ar[d]_{p_{_{\Omega X}}}
    & D \ar@{.>}[r]^w \ar@{.>}[d]^d
    & X \ar@{-->}[r]^{(i_{\Omega X})_* \varepsilon_X}
    & {} \\
  \Sigma \Omega X \ar@{=}[r] \ar@{-->}[d]_{\delta_{\Omega X}}
    & \Sigma \Omega X \ar@{-->}[d]^{{(j_X)}_*\delta_{\Omega X}} & & \\ {} & {} & &}$$
such that $w^*\varepsilon_{_X}+d^*\delta_{\Omega X}=0$.
Since $L_{\Omega X} \in \mathcal{F}\cap \mathcal{W}$, one has $w \in \mathrm{TFib}$, and hence $l(\varepsilon_{_X})=-\gamma(d)\circ \gamma(w)^{-1}$. 
Since $K_X \in \mathcal{W}$, it follows from Lemma~\ref{lem_weq_cone_in_W} that $d \in \mathrm{Weq}$.
Thus $\eta_X:=l(\varepsilon_{_X}):X\longrightarrow \Sigma\Omega X$ is an isomorphism in $\mathrm{Ho}(\mathcal{A})$. 

\vskip5pt

Next we prove that $\eta_{_X}=l(\varepsilon_{_X}):X\longrightarrow \Sigma\Omega X$ is functorial in $X$. 
Since $\mathrm{Weq}$ is closed under compositions, every morphism $h:X\longrightarrow Y$ in $\mathrm{Ho}(\mathcal{A})=\mathcal{A}[\mathrm{Weq}^{-1}]$ can be written (see \cite{GZ} or \cite[Section~2.3]{LuZ}) as $h=\gamma(g_n)^{-1} \gamma(f_n)  \cdots \gamma(g_1)^{-1}  \gamma(f_1)$, where
$$\xymatrix{X \ar[r]^{f_1} 
    & A_1 
    & B_1 \ar[l]_{g_1}  \ar[r]^{f_2} 
    & A_2  
    & B_2 \ar[l]_{g_2} \ar[r]^{f_3} 
    & \cdots \ar[r]^{f_n} 
    & A_n  
    & B_n = Y \ar[l]_{g_n}}$$
is a sequence of morphisms in $\mathcal{A}$ and $g_1, g_2, \ldots , g_n \in \mathrm{Weq}$ .
Hence it suffices to show the naturality with respect to the morphisms in $\mathcal{A}$. 
For any morphism $f:X \longrightarrow Y$ in $\mathcal{A}$, there is a commutative diagram of loop sequences in $\mathcal{A}$
$$\xymatrix@R=0.4cm{
  \Omega X \ar[r]^{j_{_X}} \ar@{.>}[d]_{f'}
    & K_X \ar[r]^{q_{_X}} \ar@{.>}[d]^k
    & X \ar@{-->}[r]^{\varepsilon_{_X}} \ar[d]^f
    & {} \\
  \Omega Y \ar[r]^{j_{_{Y}}}
    & K_Y \ar[r]^{q_{_{Y}}}
    & Y \ar@{-->}[r]^{\varepsilon_{_{Y}}}
    & {}}$$
By Lemma~\ref{lem:l_functorial}, one has the following commutative diagrams in $\mathrm{Ho}(\mathcal{A})$
\[\xymatrix@R=0.4cm{X \ar[r]^-{l(\varepsilon_{_X})}\ar[d]_{\gamma(f)}&\Sigma\Omega X\ar[d]^{\Sigma\Omega\gamma(f)}\\Y\ar[r]^-{l(\varepsilon_{_{Y}})}&\Sigma\Omega Y}\]
Therefore one has the natural isomorphism $\eta:\mathrm{Id}\longrightarrow \Sigma \Omega$.
The isomorphism $\mathrm{Id}\cong \Omega \Sigma$ can be shown dually, by using the dual versions of Definition~\ref{def:connecting_morphism}, Proposition~\ref{prop_l_well_defined}, and Lemma~\ref{lem:l_functorial}.
\end{proof}

\subsubsection{\bf Triangulation}

\begin{defn}\label{def:standard_triangles} \ For an $\mathbb{E}$-triangle $X \overset{f}{\longrightarrow}Y\overset{g}{\longrightarrow}Z\overset{\delta}{\dashrightarrow}$ in $\mathcal{A}$, its associated \emph{standard triangle} in $\mathrm{Ho}(\mathcal{A})$ is defined to be 
\[\xymatrix{X \ar[r]^-{\gamma(f)} & Y \ar[r]^-{\gamma(g)} & Z \ar[r]^-{l(\delta)} & \Sigma X}\]
A \emph{distinguished triangle} is a triangle in $\mathrm{Ho}(\mathcal{A})$ isomorphic to some standard triangle.
Let $\Delta$ be class of all distinguished triangles in $\mathrm{Ho}(\mathcal{A})$.
\end{defn}

The following theorem extends the Nakaoka--Palu theorem \cite[Theorem~6.20]{NP} to exact weak classical model structures on extriangulated categories. 
Note that we do not assume the weakly idempotent complete condition.

\begin{thm}\label{thm_main} \ Let $(\mathrm{CoFib},\mathrm{Fib},\mathrm{Weq})$ be an exact weak classical model structure on an extriangulated category $\mathcal{A}$, $\Sigma:\mathrm{Ho}(\mathcal{A})\longrightarrow \mathrm{Ho}(\mathcal{A})$ the suspension functor in Proposition~\ref{prop_the_suspension_functor}, and $\Delta$ the class of triangles in Definition~\ref{def:standard_triangles}. Then $(\mathrm{Ho}(\mathcal{A}), \Sigma, \Delta)$ is a triangulated category.
\end{thm}

To prove Theorem \ref{thm_main}, by Proposition~\ref{prop_suspension_functor_is_equivalence}, it remains to verify the axioms (TR1), (TR2), (TR3) and (TR4).

\vskip5pt

For any object $X \in \mathrm{Ho}(\mathcal{A})$, the $\mathbb{E}$-triangle $X \overset{\mathrm{Id}_X}{\longrightarrow} X \longrightarrow 0 \overset{0}{\dashrightarrow}$ in $\mathcal{A}$ is associated to the standard triangle $X \overset{\mathrm{Id}_X}{\longrightarrow} X \longrightarrow 0 \longrightarrow \Sigma X$ in $\mathrm{Ho}(\mathcal{A})$.

\vskip5pt

For any morphism $f:X\longrightarrow Y$ in $\mathrm{Ho}(\mathcal{A})$. 
By (M2), factor $0 \longrightarrow X$ as $0\longrightarrow QX \overset{q_X}{\longrightarrow}X$ with $q_X \in \mathrm{TFib}$ and $QX \in \mathcal{C}$; factor $Y\longrightarrow 0$ as $Y \overset{j_Y}{\longrightarrow} RY \longrightarrow 0$ with $j_Y \in \mathrm{TCoFib}$ and $RY \in \mathcal{F}$. 
Let $\overline{f}=\gamma(j_Y)\circ f\circ \gamma(q_X):QX\longrightarrow RY$. 
By Corollary~\ref{cor_f_equals_to_gamma_h}, there exists $\widetilde{f}:QX \longrightarrow RY$ in $\mathcal{A}$ such that $\overline{f}=\gamma(\widetilde{f})$, that is, one has the commutative diagram in $\mathrm{Ho}(\mathcal{A})$
\[\xymatrix@R=0.4cm{X\ar[r]^f &Y\ar[d]^{\gamma(j_Y)}\\QX\ar[r]^{\gamma(\widetilde{f})}\ar[u]^{\gamma(q_{_X})} & RY}\]
Consider the following diagram of $\mathbb{E}$-triangles in $\mathcal{A}$
\[\xymatrix@R=0.4cm{QX \ar[r]^{i_{_{QX}}} \ar[d]_{\widetilde f} & M_{QX} \ar[r] \ar@{.>}[d]_t & \Sigma QX \ar@{=}[d] \ar@{-->}[r]^-{\delta_{_{QX}}}& \\RY \ar[r]^{\widetilde g} & Z \ar[r]^{\widetilde h} & \Sigma QX \ar@{-->}[r]^-{\widetilde{f}_*\delta_{_{QX}}}&}\]
where the first row is the suspension sequence $QX$, and the second row is a realization of $\widetilde{f}_*\delta_{_{QX}} \in \mathbb{E}(\Sigma QX, RY)$. 
By Proposition~\ref{prop: pushout mid complete homotopy square}, there is a morphism $t:M_{QX}\longrightarrow Z$ such that the above diagram commute in $\mathcal{A}$ and there is an $\mathbb{E}$-triangle in $\mathcal{A}$
\[\xymatrix@C=1.3cm{QX \ar[r]^-{\binom{\widetilde{f}}{i_{_{QX}}}} & RY \oplus M_{QX} \ar[r]^-{(-\widetilde{g},t)} & Z \ar@{-->}[r]^-{\widetilde{h}^*\delta_{_{QX}}} & }\]
By the definition of $l$, one has $l(\widetilde h^*\delta_{_{QX}})=\gamma(\widetilde h)$. hence one has the standard triangle in $\mathrm{Ho}(\mathcal{A})$
\[\xymatrix@C=1.3cm{  QX \ar[r]^-{\binom{\gamma(\widetilde{f})}{\gamma(i_{_{QX}})}} 
    & RY \oplus M_{QX} \ar[r]^-{(-\gamma(\widetilde{g}),\, \gamma(t))} 
    & Z \ar[r]^-{\gamma(\widetilde{h})} 
    & \Sigma QX}\]
Since $M_{QX}\in \mathcal{W}$ is a zero object in $\mathrm{Ho}(\mathcal{A})$, one has a distinguished triangle in $\mathrm{Ho}(\mathcal{A})$
\[\xymatrix{QX \ar[r]^-{\gamma(\widetilde{f})} & RY \ar[r]^-{-\gamma(\widetilde{g})}  & Z \ar[r]^-{\gamma(\widetilde{h})} & \Sigma QX}\]
Put $g:=-\gamma(\widetilde g)\circ\gamma(j_Y):Y\longrightarrow Z$ and  $h:=\Sigma\gamma(q_{_X})\circ\gamma(\widetilde h):Z\longrightarrow \Sigma X$.
Therefore one has an isomorphism of triangles in $\mathrm{Ho}(\mathcal{A})$
\[\xymatrix@R=0.6cm@C=4em{X \ar[r]^f & Y \ar[r]^g \ar[d]^{\gamma(j_Y)} & Z \ar[r]^h \ar@{=}[d] & \Sigma X \\QX \ar[u]^{\gamma(q_{_X})} \ar[r]^{\gamma(\widetilde f)} & RY \ar[r]^{-\gamma(\widetilde g)} & Z \ar[r]^{\gamma(\widetilde h)} & \Sigma QX \ar[u]_{\Sigma\gamma(q_{_X})}}\]
Since the second row is in $\Delta$, the first row is also in $\Delta$. This completes the proof of (TR1).

\vskip5pt

To prove (TR2), it suffices to verify the following lemma.
\begin{lem}\label{lem:TR2} \ Suppose that $X\overset{\gamma(f)}{\longrightarrow}Y\overset{\gamma(g)}{\longrightarrow}Z\overset{l(\delta)}{\longrightarrow}\Sigma X$ is a standard triangle in $\mathrm{Ho}(\mathcal{A})$. Then, $Y\overset{\gamma(g)}{\longrightarrow}Z\overset{l(\delta)}{\longrightarrow}\Sigma X\overset{-\Sigma \gamma(f)}{\longrightarrow}\Sigma Y$ is a distinguished triangle in $\mathrm{Ho}(\mathcal{A})$.
\end{lem}
\begin{proof}
 By Proposition~\ref{prop: pushout homotopy}, one has the following commutative diagram of $\mathbb{E}$-triangles in $\mathcal{A}$
    $$\xymatrix@R=0.4cm{
X \ar[r]^f \ar[d]_{i_X}
  & Y \ar[r]^g \ar@{.>}[d]^s
  & Z \ar@{=}[d] \ar@{-->}[r]^\delta
  & \\
M_X \ar@{.>}[r] \ar[d]
  & D \ar@{.>}[r]^w \ar@{.>}[d]^d
  & Z \ar@{-->}[r]
  & \\
\Sigma X \ar@{=}[r] \ar@{-->}[d]_{\delta_{_X}}
  & \Sigma X \ar@{-->}[d]^\kappa
  & & \\
{} & {} & &
}$$ 
with $\kappa=f_*\delta_{_X}$ and $w^*\delta+d^*\delta_X=0$. Since $M_X \in \mathcal{F}\cap \mathcal{W}$, $w \in \mathrm{TFib}$. By definition, $l(\delta)=-\gamma(d)\gamma(w)^{-1}$. 
By Proposition~\ref{prop: pushout homotopy}, one has the following commutative diagram of $\mathbb{E}$-triangles
$$\xymatrix@R=0.4cm{
Y \ar[r]^s \ar[d]
  & D \ar[r]^d \ar@{.>}[d]
  & \Sigma X \ar@{=}[d] \ar@{-->}[r]^\kappa
  & \\
M_Y \ar@{.>}[r] \ar[d]
  & E \ar@{.>}[r]^v \ar@{.>}[d]^e
  & \Sigma X \ar@{-->}[r]
  & \\
\Sigma Y \ar@{=}[r] \ar@{-->}[d]_{\delta_{_Y}}
  & \Sigma Y \ar@{-->}[d]
  & & \\
{} & {} & &
}$$with $v^*\kappa+e^*\delta_{_Y}=0$. Since $M_Y \in \mathcal{F}\cap \mathcal{W}$, $v \in \mathrm{TFib}$. By definition, $l(\kappa)=-\gamma(e)\gamma(v)^{-1}$. Therefore one has a standard triangle $Y\overset{\gamma(s)}{\longrightarrow}D\overset{\gamma(d)}{\longrightarrow}\Sigma X\overset{l(\kappa)}{\longrightarrow}\Sigma Y$.
Consider the commutative diagram of suspension sequences in $\mathcal{A}$
$$\xymatrix@R=0.4cm{
X \ar[r] \ar[d]_f
  & M_X \ar[r] \ar[d]
  & \Sigma X \ar[d]_h \ar@{-->}[r]^{\delta_{_X}}
  & \\
Y \ar[r]
  & M_Y \ar[r]
  & \Sigma Y \ar@{-->}[r]^{\delta_{_Y}}
  &}$$
with $f_*\delta_X=h^*\delta_Y$. By definition, one has $\Sigma\gamma(f)=\gamma(h)$. 

\vskip5pt

Since $(e+hv)^*\delta_{_Y}=e^*\delta_{_Y}+v^*h^*\delta_{_Y}=-v^*\kappa+v^*f_*\delta_{_X}=-v^*\kappa+v^*\kappa=0$, by Corollary~\ref{cor_extri_factorization}, $e+hv:E\longrightarrow \Sigma Y$ factor through $M_Y \in \mathcal{W}$, and hence $\gamma(e)+\gamma(h)\gamma(v)=0$. Since $l(\kappa)=-\gamma(e)\gamma(v)^{-1}$, one has $l(\kappa)=\gamma(h)=\Sigma \gamma(f)$.
Thus one has an isomorphism of triangles in $\mathrm{Ho}(\mathcal{A})$
$$\xymatrix@R=0.5cm@C=4em{
Y \ar[r]^{\gamma(s)} \ar@{=}[d]
  & D \ar[r]^{-\gamma(d)} \ar[d]^{\gamma(w)}
  & \Sigma X \ar[r]^{-l(\kappa)} \ar@{=}[d]
  & \Sigma Y \ar@{=}[d] \\
Y \ar[r]^{\gamma(g)}
  & Z \ar[r]^{l(\delta)}
  & \Sigma X \ar[r]^{-\Sigma\gamma(f)}
  & \Sigma Y}$$ 
Note that the first row is a distinguished triangle. This completes the proof.
\end{proof}

To prove (TR3), we need the following lemma, which has been obtained in \cite[Corollary~6.17, Remark~6.18]{NP}, and their proof uses the $3\times 3$ lemma. Here we provide an alternative proof, which uses Lemma~\ref{lem:weak equi completion}.

\begin{lem}\label{lem:cofib_fib_replacement} \ Let $(\mathrm{CoFib}, \ \mathrm{Fib}, \ \mathrm{Weq})$ be an exact weak classical model structure on an extriangulated category $\mathcal{A}$, and let $X\overset{f}{\longrightarrow}Y\overset{g}{\longrightarrow}Z\overset{\delta}{\dashrightarrow}$ be an $E$-triangle. Then

\vskip5pt

$(1)$ There is a commutative diagram of $\mathbb{E}$-triangles
$$\xymatrix@R=0.4cm{
A \ar[r] \ar[d]_a
  & B \ar[r] \ar[d]^b
  & C \ar[d]^c \ar@{-->}[r]^\eta
  & \\
X \ar[r]
  & Y \ar[r]
  & Z \ar@{-->}[r]^\delta
  &}$$
such that $a_*\eta=c^*\delta$, $A,B,C\in\mathcal{C}$ and $a,b,c\in \mathrm{Weq}$. 

\vskip5pt

$(2)$ There is a commutative diagram of $\mathbb{E}$-triangle
$$\xymatrix@R=0.4cm{X \ar[r] \ar[d]_d
  & Y \ar[r] \ar[d]^e
  & Z \ar[d]^h \ar@{-->}[r]^\delta
  & \\D \ar[r]
  & E \ar[r]
  & F \ar@{-->}[r]^\lambda&}$$ 
such that $d_*\delta=h^*\lambda$, $D,E,F\in\mathcal{F}$ and $d,e,h\in\mathrm{Weq}$.
\end{lem}
\begin{proof} \ By (M2), one has a morphism $QX\overset{q_{_X}}{\longrightarrow}X$ with $QX\in \mathcal{C}$ and $q_{_X}\in \mathrm{TFib}$. 
Factor $fq_{_X}$ as $fq_{_X}=pi:QX\longrightarrow B \longrightarrow Y$ with $i\in \mathrm{CoFib}$ and $p\in\mathrm{TFib}$ by (M2). Since $QX\in \mathcal{C}$ and $i\in \mathrm{CoFib}$, by $\rm (M3')$, one has $B \in \mathcal{C}$. 
Consider the commutative diagram of $\mathbb{E}$-triangles in $\mathcal{A}$
$$\xymatrix@R=0.4cm{
QX \ar[r]^i \ar[d]_{q_{_X}}
  & B \ar[r] \ar[d]_p
  & \mathrm{Cone}(i) \ar@{.>}[d]^c \ar@{-->}[r]^-{\eta}
  & \\X \ar[r]^f
  & Y \ar[r]
  & Z \ar@{-->}[r]^\delta
  &}$$
Since $q_{_X}$, $p \in \mathrm{Weq}$, by lemma~\ref{lem:weak equi completion} $(1)$, there exists a weak equivalence $c:\mathrm{Cone}(i)\longrightarrow Z$ making the diagram commute and $({q_{_X}})_*\eta=c^*\delta$. Note that $\mathrm{Cone}(i) \in \mathcal{C}$. This completes the proof.

\vskip5pt

$(2)$ is the dual of $(1)$.
\end{proof}

To prove (TR3), by Lemma~\ref{lem:cofib_fib_replacement} and Lemma~\ref{lem:l_functorial}, it suffices to verify the following lemma.

\begin{lem}\label{lem:TR3} \ 
Suppose that the rows of the diagram below are standard triangles in $\mathrm{Ho}(\mathcal{A})$ with $X,\ Y,\ Z \in \mathcal{C}$ and $X',\ Y',\ Z' \in \mathcal{F}$, and that the left-hand square commutes.
Then there exists a morphism $\widetilde{w}\colon Z\longrightarrow Z'$ such that the diagram commutes in
$\mathrm{Ho}(\mathcal{A})$.
$$\xymatrix@R=0.6cm@C=1cm{X \ar[r]^{\gamma(f)} \ar[d]_{\widetilde{u}}
  & Y \ar[r]^{\gamma(g)} \ar[d]_{\widetilde{v}}
  & Z \ar[r]^{l(\delta)} \ar@{.>}[d]_{\widetilde{w}}
  & \Sigma X \ar[d]^{\Sigma\widetilde{u}} \\
X' \ar[r]^{\gamma(f')}
  & Y' \ar[r]^{\gamma(g')}
  & Z' \ar[r]^{l(\delta')}
  & \Sigma X'}$$
\end{lem}
\begin{proof} \ By Corollary~\ref{cor_f_equals_to_gamma_h}, there are morphisms $u\colon X\longrightarrow X'$ and $v\colon Y\longrightarrow Y'$ in $\mathcal{A}$ such that $\widetilde{u}=\gamma(u)$ and $\widetilde{v}=\gamma(v)$. 
Since $\widetilde{v}\gamma(f)=\gamma(f')\widetilde{u}$, one has $\gamma(f'u-vf)=0$. Hence $f'u-vf$ factors through an object $W\in \mathcal{C}\cap\mathcal{F}\cap\mathcal{W}$ by Corollary~\ref{cor_add_quotient_conjecture}:
\[\xymatrix@R=0.4cm{X \ar[rr]^{f'u-vf} \ar[rd] && Y' \\ & W \ar[ur] &}\]
By the suspension sequence $X \overset{i_X}{\longrightarrow} M_X \overset{p_X}{\longrightarrow} \Sigma X \overset{\delta_X}{\dashrightarrow}$ and $\mathbb{E}(\Sigma X,W)=0$, one sees that every morphism $X\longrightarrow W$ in $\mathcal{A}$ factors through $i_X$. 
Thus $f'u-vf$ factors through $i_X$, i.e., there is a morphism $\varphi:M_X \longrightarrow Y'$ such that $f'u-vf=\varphi \circ i_X$, and hence $f'u=vf+\varphi \circ i_X=(v,\varphi)\binom{f}{i_X}:X\longrightarrow Y \oplus M_X \longrightarrow Y'$.
By Proposition~\ref{prop: pushout homotopy}, there is a commutative diagram of $\mathbb{E}$-triangles
$$\xymatrix@R=0.6cm{X \ar[r]^{f} \ar[d]_{i_X} & Y \ar[r]^{g} \ar@{.>}[d]^e & Z \ar@{-->}[r]^{\delta} \ar@{=}[d] & \\
M_X \ar@{.>}[r]^{s} \ar[d]_{p_X} & D \ar@{.>}[r]^t \ar@{.>}[d] & Z \ar@{-->}[r] &\\
\Sigma X \ar@{=}[r] \ar@{-->}[d] & \Sigma X \ar@{-->}[d]&& \\
& & & } $$
such that the top-left square is homotopy cartesian, that is, one has an $\mathbb{E}$-triangle 
\[\xymatrix{X \ar[r]^-{\binom{f}{i_X}} & Y \oplus M_X \ar[r]^-{(e,-s)} & D \ar@{-->}[r]^-{t^*\delta} &}\]
Consider the commutative diagram of $\mathbb{E}$-triangles in $\mathcal{A}$
$$\xymatrix@R=0.6cm@C=4em{X \ar[r]^-{\binom{f}{i_X}} \ar[d]_u & Y\oplus M_X \ar[r]^-{(e,-s)} \ar[d]_{(v,\varphi)} & D \ar@{.>}[d]^{w} \ar@{-->}[r]^-{t^*\delta}& \\
X' \ar[r]^{f'}  & Y' \ar[r]^{g'}  & Z' \ar@{-->}[r]^-{\delta'}  &}$$ 
By (ET3), there exists $w:D\longrightarrow Z'$ such that the diagram commutes in $\mathcal{A}$ and $u_*t^*\delta=w^*\delta'$.
Therefore one has the commutative diagram of $\mathbb{E}$-triangles
$$\xymatrix@R=0.6cm@C=4em{
X \ar[r]^f \ar@{=}[d] & Y \ar[r]^g & Z \ar@{-->}[r]^{\delta} & \\  
X \ar[r]^-{\binom{f}{i_X}} \ar[d]_u & Y\oplus M_X \ar[r]^-{(e,-s)} \ar[d]_{(v,\varphi)} \ar[u]^{(1,0)} & D \ar[d]^{w} \ar@{-->}[r]^-{t^*\delta} \ar[u]_t & \\
X' \ar[r]^{f'}  & Y' \ar[r]^{g'}  & Z' \ar@{-->}[r]^-{\delta'}  &}$$ 
By Lemma~\ref{lem:l_functorial}, one has the following commutative diagram of standard triangles in $\mathrm{Ho}(\mathcal{A})$
\[\xymatrix@R=0.6cm@C=4em{
X \ar[r]^{\gamma(f)} \ar@{=}[d] & Y \ar[r]^{\gamma(g)} & Z \ar[r]^{l(\delta)} & \Sigma X  \\  
X \ar[r]^-{\binom{\gamma(f)}{\gamma(i_X)}} \ar[d]_{\gamma(u)} & Y\oplus M_X \ar[r]^-{(\gamma(e),-\gamma(s))} \ar[d]_{(\gamma(v),\gamma(\varphi))} \ar[u]^{(1,0)} & D \ar[d]^{\gamma(w)} \ar[r]^-{l(t^*\delta)} \ar[u]_{\gamma(t)} & \Sigma X \ar@{=}[u] \ar[d]_{\Sigma\gamma(u)} \\
X' \ar[r]^{\gamma(f')}  & Y' \ar[r]^{\gamma(g')}  & Z' \ar[r]^-{l(\delta')}  & \Sigma X' }\] 
Note that $\widetilde{u}=\gamma(u)$. Since $M_X$ is a zero object in $\mathrm{Ho}(\mathcal{A})$, $(1,0):Y \oplus M_X \longrightarrow Y$ is an isomorphism in $\mathrm{Ho}(\mathcal{A})$, and hence $\widetilde{v}=(\gamma(v),\gamma(\varphi))\circ (1,0)^{-1}$. Since $M_X \in \mathcal{F}\cap \mathcal{W}$, one has $t \in \mathrm{TFib}$, and hence $\gamma(t)$ is an isomorphism in $\mathrm{Ho}(\mathcal{A})$. Let $\widetilde{w}=\gamma(w)\circ \gamma(t)^{-1}$. This completes the proof.
\end{proof}

It follows from (TR1), (TR2), (TR3) that any morphism in $\mathrm{Ho}(\mathcal{A})$ uniquely embeds into a distinguished triangle up to isomorphism of triangles. Using this fact and by the similar reduction in the proof of (TR3), to prove (TR4), it suffices to verify the following lemma.

\begin{lem}\label{lem:TR4} \ Suppose that the first two rows and the second column of the diagram are standard triangles in $\mathrm{Ho}(\mathcal{A})$ associated to $\mathbb{E}$-triangles $X \overset{f}{\longrightarrow} Y \overset{f'}{\longrightarrow} Z' \overset{\delta_f}{\dashrightarrow}$, $Y \overset{g}{\longrightarrow} Z \overset{g'}{\longrightarrow} X' \overset{\delta_g}{\dashrightarrow}$ and $X \overset{h}{\longrightarrow} Z \overset{h'}{\longrightarrow} Y' \overset{\delta_h}{\dashrightarrow}$, and that $h=gf$ in $\mathcal{A}$. Then there exist morphisms $d'$ and $e'$ such that the third column is a distinguished triangle 
$$\xymatrix@R=0.6cm@C=1.1cm{
X \ar[r]^{\gamma(f)} \ar@{=}[d]
  & Y \ar[r]^{\gamma(f')} \ar[d]^{\gamma(g)}
  & Z' \ar[r]^{l(\delta_f)} \ar@{.>}[d]^{d'}
  & \Sigma X \ar@{=}[d] \\
X \ar[r]^{\gamma(h)}
  & Z \ar[r]^{\gamma(h')} \ar[d]^{\gamma(g')}
  & Y' \ar[r]^{l(\delta_h)} \ar@{.>}[d]^{e'}
  & \Sigma X \ar[d]^{\Sigma\gamma(f)} \\{}
  & X' \ar@{=}[r] \ar[d]^{l(\delta_g)}
  & X' \ar[r]^{l(\delta_g)}
       \ar[d]^{(\Sigma\gamma(f'))\circ l(\delta_g)}
  & \Sigma Y \\{}
  & \Sigma Y \ar[r]_{\Sigma\gamma(f')}
  & \Sigma Z' & {}}$$
and the diagram commutes in $\mathrm{Ho}(\mathcal{A})$.
\end{lem}
\begin{proof} \ By (ET4), one has the following commutative diagram of $\mathbb{E}$-triangles in $\mathcal{A}$
    $$\xymatrix@R=0.4cm{X\ar@{=}[d] \ar[r]^f& Y\ar[d]^{g} \ar[r]^{f'} & Z'\ar@{.>}[d]^d \ar@{-->}[r]^{\delta_f} &\\
    X\ar[r]^{h} & Z\ar[d]^{g'} \ar[r]^{h'} & Y'\ar@{.>}[d]^e \ar@{-->}[r]^{\delta_h}&\\
    & X'\ar@{-->}[d]^{\delta_g} \ar@{=}[r]& X'\ar[d]^ {\delta_d}& \\
    & & &}$$
such that $d^*\delta_h=\delta_f$, $f'_*\delta_g=\delta_d$ and $f_*\delta_h=e^*\delta_g$. By Lemma~\ref{lem:l_functorial}, one has $l(\delta_h)\circ \gamma(d)=l(\delta_f)$.   $l(\delta_d)=(\Sigma\gamma(f'))\circ l(\delta_g)$, and $l(\delta_g)\circ\gamma(e)=(\Sigma\gamma(f))\circ l(\delta_h)$. Let $d'=\gamma(d)$ and $e'=\gamma(e)$.
\end{proof}
This completes the proof of Theorem~\ref{thm_main}.

\section{\bf weak classical model structures from one hereditary complete cotorsion pair}
Let $\mathcal{A}$ be an extriangulated category, and let $\mathcal{X}$ and $\mathcal{Y}$ be full subcategories of $\mathcal{A}$ which are closed under direct summands and isomorphisms. 
Put $\omega:=\mathcal{X}\cap\mathcal{Y}$.
Define three classes of morphisms in $\mathcal{A}$ as follows.
\begin{equation}\label{eq_omega_model_structure}\ 
\begin{aligned}
\mathrm{CoFib}_\omega &:=\{f\mid f\text{ is an }\mathbb{E}\text{-inflation with }\mathrm{Cone}(f)\in\mathcal{X}\}.\\
\mathrm{Fib}_\omega &:=\{f:A\longrightarrow B\mid \mathcal{A}(W,f):\mathcal{A}(W,A)\longrightarrow\mathcal{A}(W,B)\text{ is surjective for any }W\in\omega\}.\\
\mathrm{Weq}_\omega &:=\{f:A\longrightarrow B\mid \text{there is an }\mathbb{E}\text{-deflation }(f,t):A\oplus W\longrightarrow B\text{ such that }W \in \omega\\
&\hspace{24mm}\text{and }\mathrm{CoCone}(f,t)\in\mathcal{Y}\}.
\end{aligned}
\end{equation}

The following theorem has been obtained in \cite[Theorem~1.1]{HZZZ} for (closed) model structures on weakly idempotent complete extriangulated categories. 
Our theorem shows that one can construct weak classical model structures from one hereditary complete cotorsion pair without the assumption of the weakly idempotent complete condition. 
What is interesting is that the proof of the Two-out-of-Three Axiom in the ``if'' part of the following theorem do not need the weakly idempotent complete condition.

\begin{thm}\label{thm_HZZZ_noWIC} \ Let $\mathcal{A}$ be an extriangulated category, let $\mathcal{X}$ and $\mathcal{Y}$ be full additive subcategories of $\mathcal{A}$ which are closed under direct summands and isomorphisms, and $\omega=\mathcal{X}\cap\mathcal{Y}$. 
Then $(\mathrm{CoFib}_{\omega},\mathrm{Fib}_{\omega},\mathrm{Weq}_{\omega})$ as defined in $\eqref{eq_omega_model_structure}$ is a weak classical model structure on $\mathcal{A}$ if and only if $(\mathcal{X},\mathcal{Y})$ is a hereditary complete cotorsion pair in $\mathcal{A}$, and $\omega$ is contravariantly finite in $\mathcal{A}$.

\vskip5pt

If this is the case, then
\[\begin{aligned}
\mathrm{TCoFib}_\omega &=\{f\mid f\text{ is a splitting }\mathbb{E}\text{-inflation with }\mathrm{Cone}(f)\in\omega\},\\
\mathrm{TFib}_\omega &=\{p:A\longrightarrow B\mid \text{there is an }\mathbb{E}\text{-deflation }(p,0):A\oplus W\longrightarrow B\text{ such that }W \in \omega\\
&\hspace{24mm}\text{and }\mathrm{CoCone}(p,0)\in\mathcal{Y}\}.
\end{aligned}\]
the class $\mathcal{C}_{\omega}$ of cofibrant objects is $\mathcal{X}$, the class $\mathcal{F}_{\omega}$ of fibrant objects is $\mathcal{A}$, the class $\mathcal{W}_{\omega}$ of trivial objects is $\mathcal{Y}$; and the homotopy category $\mathrm{Ho}(\mathcal{A})$ is equivalent to the additive quotient $\mathcal{X}/\omega$.
\end{thm}

Before proving Theorem~\ref{thm_HZZZ_noWIC}, we need the following lemma.

\begin{lem}\label{lem_BR_charact_TCoFib_TFib}\
Let $\mathcal{A}$ be an extriangulated category, $\mathcal{X}$ and $\mathcal{Y}$ be full additive subcategories of $\mathcal{A}$ which are closed under direct summands and isomorphisms, and $\omega=\mathcal{X}\cap\mathcal{Y}$. Set $(\mathrm{CoFib}_{\omega},\mathrm{Fib}_{\omega},\mathrm{Weq}_{\omega})$ as defined in $\eqref{eq_omega_model_structure}$. Put $\mathrm{TCoFib}_\omega=\mathrm{CoFib}_\omega\cap \mathrm{Weq}_\omega$ and $\mathrm{TFib}_\omega=\mathrm{Fib}_\omega\cap \mathrm{Weq}_\omega$. If $\mathbb{E}(\mathcal{X},\mathcal{Y})=0$, then one has 
\begin{align*}
\mathrm{TCoFib}_\omega&=\{f\mid f\text{ is a splitting }\mathbb{E}\text{-inflation with }\mathrm{Cone}(f)\in\omega\},\\
\mathrm{TFib}_\omega&=\{p:A\longrightarrow B\mid \text{there is an }\mathbb{E}\text{-deflation }(p,0):A\oplus W\longrightarrow B\text{ such that }W \in \omega\\
&\hspace{24mm}\text{and }\mathrm{CoCone}(p,0)\in\mathcal{Y}\}.
\end{align*}
\end{lem}
\begin{proof}\ 
We first prove that $\mathrm{TCoFib}_\omega =\{f\mid f\text{ is a splitting }\mathbb{E}\text{-inflation with }\mathrm{Cone}(f)\in\omega\}$.

\vskip5pt

Let $f$ be a splitting $\mathbb{E}$-inflation with $\mathrm{Cone}(f)\in\omega$. 
Clearly, $f$ is in $\mathrm{CoFib}_\omega$. 
Write $f=\binom{1}{0}:A\longrightarrow A\oplus \mathrm{Cone}(f)$. 
Note that there is an $\mathbb{E}$-deflation $\left(\begin{smallmatrix} 1 & 0 \\ 0 & 1 \end{smallmatrix}\right):A\oplus \mathrm{Cone}(f)\longrightarrow A\oplus \mathrm{Cone}(f)$ with $\mathrm{CoCone}\left(\begin{smallmatrix} 1 & 0 \\ 0 & 1 \end{smallmatrix}\right)=0\in\mathcal{Y}$. 
Thus $f=\binom{1}{0}\in \mathrm{Weq}_\omega$. 

\vskip5pt

Conversely, let $f\in \mathrm{TCoFib}_\omega$. 
Then there is an $\mathbb{E}$-deflation $(f,t):A\oplus W\longrightarrow B$ with $W \in \omega$ and $\mathrm{CoCone}(f,t)\in\mathcal{Y}$. 
Since $f \in \mathrm{CoFib}_\omega$, one has $\mathrm{Cone}(f)\in \mathcal{X}$. 
By the Extension-Lifting lemma \ref{lem_Ext_Lifting}, there exists a morphism $\binom{f'}{s}: B\longrightarrow A \oplus W$ making the following diagram commutative
\[\xymatrix@R=0.5cm{A \ar[r]^-{\binom{1}{0}} \ar[d]_f & A\oplus W \ar[d]^{(f,t)} \\ B \ar@{=}[r] \ar@{.>}[ur]^-{\binom{f'}{s}} & B}\]
Hence $f$ is a splitting $\mathbb{E}$-inflation. 
Now it suffices to show that $\mathrm{Cone}(f)\in \omega$.
Since $f=(f,t)\binom{1}{0}:A\longrightarrow A\oplus W\longrightarrow B$, by Proposition~\ref{prop_pullback_right_comp}, there is a commutative diagram of $\mathbb{E}$-triangles
$$ \xymatrix@R=0.6cm{& Y \ar@{=}[r] \ar[d] & Y \ar@{.>}[d] & \\
A \ar[r]^-{\binom{1}{0}} \ar@{=}[d] & A\oplus W \ar[r]^-{(0,1)} \ar[d]^-{(f,t)} & W \ar@{-->}[r] \ar@{.>}[d] & \\A \ar[r]^{f} & B \ar[r] \ar@{-->}[d] & \mathrm{Cone}(f) \ar@{-->}[r] \ar@{-->}[d] & \\& & & \\}$$
Note that $\mathbb{E}(\mathrm{Cone}(f),Y)=0$, so the third column splits. 
Since $W\in \mathcal{Y}$ and $\mathcal{Y}$ is closed under direct summands, one has $\mathrm{Cone}(f)\in \mathcal{Y}$, and hence $\mathrm{Cone}(f) \in \omega$.

\vskip5pt

Next, we prove that $\mathrm{TFib}_\omega =\{p:A\longrightarrow B\mid \text{there is an }\mathbb{E}\text{-deflation }(p,0):A\oplus W\longrightarrow B\text{ such that }W \in \omega \text{ and }\mathrm{CoCone}(p,0)\in\mathcal{Y}\}$.

\vskip5pt

Given an $\mathbb{E}$-deflation $(p,0):A\oplus W\longrightarrow B$ with $W \in \omega$ and $\mathrm{CoCone}(p,0)\in\mathcal{Y}$, one has $p\in \mathrm{Weq}_\omega$ by definition. It suffices to show that $p \in \mathrm{Fib}_\omega$. By Theorem~\ref{thm_homology_fundamental}, for any $W' \in \omega$, there is an exact sequence of abelian groups
\[\xymatrix@C=1.8cm{\mathcal{A}(W',A\oplus W) \ar[r]^-{\mathcal{A}(W',(p,0))} & \mathcal{A}(W',B) \ar[r] & \mathbb{E}(W', \mathrm{CoCone}(p,0))}\]
Since $\mathbb{E}(\mathcal{X},\mathcal{Y})=0$, one has $\mathbb{E}(W', \mathrm{CoCone}(p,0))=0$, and hence $\mathcal{A}(W',(p,0))$ is epic. Since $\mathcal{A}(W',(p,0))=(\mathcal{A}(W',p),\mathcal{A}(W',0))$, it follows that $\mathcal{A}(W',p)$ is epic, that is,  $p \in \mathrm{Fib}_\omega$.

\vskip5pt

Conversely, let $p \in \mathrm{TFib}_\omega$. Then there is an $\mathbb{E}$-deflation $(p,t):A\oplus W\longrightarrow B$ with $W \in \omega$ and $\mathrm{CoCone}(p,t)\in\mathcal{Y}$. Since $p \in \mathrm{Fib}_\omega$, $\mathcal{A}(W,A)\overset{\mathcal{A}(W,p)}{\longrightarrow}\mathcal{A}(W,B)$ is epic. Hence there exists $s:W\longrightarrow A$ such that $t=ps$. Therefore
\[(p,t)=(p,0)\left(\begin{smallmatrix} 1&s\\0&1 \end{smallmatrix}\right):A\oplus W\longrightarrow A\oplus  W\longrightarrow B \]
where $\left(\begin{smallmatrix} 1&s\\0&1 \end{smallmatrix}\right)$ is an isomorphism. It follows from the commutative diagram
\[\xymatrix@C=1.4cm{\mathrm{CoCone}(p,t)\ar[r] \ar[rd] & A \oplus W \ar[r]^-{(p,t)} \ar[d]^-{\left(\begin{smallmatrix}
    1 & s\\0&1
\end{smallmatrix}\right)} & B \\
& A \oplus W \ar[ur]_{(p,0)}& 
} 
\]
that $(p,0):A\oplus W\longrightarrow B$ is an $\mathbb{E}$-deflation and $\mathrm{CoCone}(p,0)=\mathrm{CoCone}(p,t)\in\mathcal{Y}$. This completes the proof. \qedhere
\end{proof}

\subsection{\bf Classical model structure induced by a hereditary complete cotorsion pair}
The aim of this subsection is to prove the ``if'' part of Theorem~\ref{thm_HZZZ_noWIC}. Suppose that $(\mathcal{X},\mathcal{Y})$ is a hereditary complete cotorsion pair in $\mathcal{A}$, and $\omega$ is contravariantly finite in $\mathcal{A}$. We will show that $(\mathrm{CoFib}_\omega, \mathrm{Fib}_\omega, \mathrm{Weq}_\omega)$ defined in \eqref{eq_omega_model_structure} determines a weak classical model structure.

\vskip5pt

Put $\mathrm{TCoFib}_\omega:=\mathrm{CoFib}_\omega\cap \mathrm{Weq}_\omega$ and $\mathrm{TFib}_\omega:=\mathrm{Fib}_\omega\cap \mathrm{Weq}_\omega$. Since $\mathbb{E}(\mathcal{X},\mathcal{Y})=0$, by Lemma~\ref{lem_BR_charact_TCoFib_TFib}, one has 
\[\begin{aligned}
\mathrm{TCoFib}_\omega&=\{f\mid f\text{ is a splitting }\mathbb{E}\text{-inflation with }\mathrm{Cone}(f)\in\omega\},\\
\mathrm{TFib}_\omega&=\{p:A\longrightarrow B\mid \text{there is an }\mathbb{E}\text{-deflation }(p,0):A\oplus W\longrightarrow B\text{ such that }W \in \omega\\
&\hspace{24mm}\text{and }\mathrm{CoCone}(p,0)\in\mathcal{Y}\}.
\end{aligned}\]

We claim that $\mathrm{Weq}_\omega=\mathrm{TFib}_\omega \circ \mathrm{TCoFib}_\omega$.
Let $f \in \mathrm{TFib}_\omega \circ \mathrm{TCoFib}_\omega$. Then one has the factorization
\[\xymatrix@R=0.4cm{A \ar[rr]^f \ar[rd]_{\binom{1}{0}} & & B \\ & A \oplus W \ar[ur]_{(f,t)} & }\]
where $\binom{1}{0} \in \mathrm{TCoFib}_\omega$ and $(f,t)\in \mathrm{TFib}_\omega$. 
Hence $W \in \omega$ and there is an $\mathbb{E}$-deflation $(f,t,t'):A\oplus W \oplus W'\longrightarrow B$ with $W' \in \omega$ and $\mathrm{CoCone}(f,t,t')\in\mathcal{Y}$. 
Since $W \oplus W' \in \omega$, one has $f \in \mathrm{Weq}_\omega$.
Let $f \in \mathrm{Weq}_\omega$. Then there is an $\mathbb{E}$-deflation $(f,t):A\oplus W\longrightarrow B$ with $W \in \omega$ and $\mathrm{CoCone}(f,t)\in\mathcal{Y}$. 
Then the claim follows from the factorization $f=(f,t)\binom{1}{0}:A\longrightarrow A\oplus W\longrightarrow B$.

\vskip5pt

We first prove the Lifting Axiom (M1). Assume a commutative square
$$\xymatrix@R=0.4cm{A\ar[r]^-a \ar[d]_-i & X \ar[d]^-p \\
B\ar[r]^-b  & Y }$$
If $i \in \mathrm{TCoFib}_\omega$ and $p \in \mathrm{Fib}_\omega$, then $i$ is a splitting $\mathbb{E}$-inflation with $\mathrm{Cone}(i)\in\omega$. Write $i=\binom{1}{0}:A\longrightarrow A\oplus \mathrm{Cone}(i)$ and rewrite the commutative square as
$$\xymatrix@R=0.4cm{A\ar[r]^-a \ar[d]_{\binom{1}{0}} & X \ar[d]^-p \\
A \oplus W \ar[r]^-{(pa,c)}  & Y }$$
Since $p \in \mathrm{Fib}_\omega$, $\mathcal{A}(W,p):\mathcal{A}(W,X)\longrightarrow\mathcal{A}(W,Y)$ is epic. Hence there exists $s:W\longrightarrow X$ such that $ps=c$. Thus one has $(a,s):A\oplus W\longrightarrow X$ making the above diagram commutative.

\vskip5pt

If $i\in\mathrm{CoFib}_\omega$ and $p \in \mathrm{TFib}_\omega$, then $i$ is an $\mathbb{E}$-inflation with $\mathrm{Cone}(i)\in\mathcal{X}$, and there is an $\mathbb{E}$-deflation $(p,0):X\oplus W\longrightarrow Y$ such that $W \in \omega$ and $\mathrm{CoCone}(p,0)\in\mathcal{Y}$. Consider the following commutative square
\[\xymatrix@R=0.4cm{A \ar[r]^-{\binom{a}{0}} \ar[d]_i & X\oplus W  \ar[d]^{(p,0)} \\ B \ar[r]^b & Y}\]
It follows from the Ext-Lifting lemma \ref{lem_Ext_Lifting} that there exists $\binom{s}{t}:B\longrightarrow X\oplus W$ making the above diagram commutative. Hence one has $s: B \longrightarrow X$ such that $si=a$ and $ps=b$. This completes the proof of the Lifting Axiom (M1).

\vskip5pt

Next we prove $\rm (M3')$. Let $f:A\longrightarrow B$ and $g:B\longrightarrow C$ be morphisms in $\mathrm{CoFib}_\omega$. 
By (ET4), one has an $\mathbb{E}$-triangle $\mathrm{Cone}(f)\longrightarrow \mathrm{Cone}(gf)\longrightarrow \mathrm{Cone}(g)\dashrightarrow$. 
Since $\mathcal{X}$ is closed under extensions, one has $\mathrm{Cone}(gf)\in\mathcal{X}$, and hence $gf \in \mathrm{CoFib}_\omega$. 
Therefore $\mathrm{CoFib}_\omega$ is closed under composition. 
Let $f:A\longrightarrow B$ and $g:B\longrightarrow C$ be morphisms in $\mathrm{Fib}_\omega$. 
Then for any $W \in \omega$, $\mathcal{A}(W,f)$ and $\mathcal{A}(W,g)$ are epic, and hence $\mathcal{A}(W,gf)$ is epic. 
By definition, it is clear that isomorphisms are both in $\mathrm{CoFib}_\omega$ and $\mathrm{Fib}_\omega$. Since $\mathcal{X}$ is closed under extension, $\mathrm{CoFib}_\omega$ is closed under finite direct sums. Clearly, $\mathrm{Fib}_\omega$ is closed under finite direct sums. This completes the proof of $\rm (M3')$.

\vskip5pt

We now prove $\rm (M4')$. Since $\omega=\mathcal{X}\cap \mathcal{Y}$ is closed under extension, $\mathrm{TCoFib}_\omega$ is closed under finite direct sums. 
Next we prove $\mathrm{TFib}_\omega$ is closed under finite direct sums. 
Let $p:A\longrightarrow B$ and $q:C\longrightarrow D$ be morphisms in $\mathrm{TFib}_\omega$. 
Then there is an $\mathbb{E}$-deflation $(p,0):A\oplus W\longrightarrow B$ such that $W \in \omega$ and $\mathrm{CoCone}(p,0)\in \mathcal{Y}$; and an $\mathbb{E}$-deflation $(q,0):C \oplus W'\longrightarrow D$ such that $W' \in \omega$ and $\mathrm{CoCone}(q,0) \in \mathcal{Y}$. 
Hence one has an $\mathbb{E}$-deflation $(p\oplus q,0,0):A\oplus C\oplus W\oplus W'\longrightarrow B \oplus D$. 
Since $\omega$ is closed under extension, one has $W \oplus W' \in \omega$.
Since $\mathcal{Y}$ is closed under extension, one has $\mathrm{CoCone}(p\oplus q,0,0)\in \mathcal{Y}$. Therefore $p\oplus q \in \mathrm{TFib}_\omega$. This completes the proof of $\rm (M4').$

\vskip5pt

Then we prove the Factorization Axiom (M2). We first show that $\mathrm{Mor}(\mathcal{A})=\mathrm{Fib}_\omega\circ \mathrm{TCoFib}_\omega$. For $f:A\longrightarrow B$, since $\omega$ is contravariantly finite in $\mathcal{A}$, there is a morphism $\pi:W_B \longrightarrow B$ with $W_B \in \omega$ such that $\mathcal{A}(W,\pi):\mathcal{A}(W,W_B)\longrightarrow \mathcal{A}(W,B)$ is epic for any $W \in \omega$. Hence $\mathcal{A}(W,(f,\pi)): \mathcal{A}(W,A\oplus W_B)\longrightarrow \mathcal{A}(W,B)$ is epic for any $W \in \omega$, which means that $(f,\pi):A\oplus W_B\longrightarrow B$ is in $\mathrm{Fib}_\omega$. Therefore $f=(f,\pi)\binom{1}{0}:A\overset{\binom{1}{0}}{\longrightarrow} A\oplus W_B \overset{(f,\pi)}{\longrightarrow} B$ with $\binom{1}{0}\in \mathrm{TCoFib}_\omega$ and $(f,\pi)\in \mathrm{Fib}_\omega$.

\vskip5pt

Next we prove $\mathrm{Mor}(\mathcal{A})=\mathrm{TFib}_\omega\circ \mathrm{CoFib}_\omega$. Firstly, suppose that $f$ is an $\mathbb{E}$-inflation. Then there is an $\mathbb{E}$-triangle $A\overset{f}{\longrightarrow} B \longrightarrow C\dashrightarrow$. It follows from the completeness of the cotorsion pair $(\mathcal{X},\mathcal{Y})$ that there is an $\mathbb{E}$-triangle $Y \longrightarrow X \overset{g}{\longrightarrow} C\dashrightarrow$ with $X \in \mathcal{X}$ and $Y \in \mathcal{Y}$. By Proposition~\ref{prop_pullback}, there is a commutative diagram of $\mathbb{E}$-triangles
$$\xymatrix@R=0.4cm{
& Y \ar@{.>}[d] \ar@{=}[r] & Y \ar[d] & {} \\
A \ar@{.>}[r]^-{i} \ar@{=}[d] & M \ar@{.>}[r] \ar@{.>}[d]^p & X \ar[d] \ar@{-->}[r] & {}\\
A \ar[r]^-{f} & B \ar[r] \ar@{-->}[d] & C \ar@{-->}[r] \ar@{-->}[d] & {}\\
& & & }$$
Since $p$ is an $\mathbb{E}$-deflation with $\mathrm{CoCone}(p)\in\mathcal{Y}$, one has $p \in \mathrm{TFib}_\omega$. 
Hence $f=pi$ with $i \in \mathrm{CoFib}_\omega$ and $p \in \mathrm{TFib}_\omega$. 

\vskip5pt

Secondly, suppose that $f$ is an $\mathbb{E}$-deflation. 
Then there is an $\mathbb{E}$-triangle $K \longrightarrow A \overset{f}{\longrightarrow} B\dashrightarrow$. 
By the completeness of the cotorsion pair $(\mathcal{X},\mathcal{Y})$, there is an $\mathbb{E}$-triangle $K \longrightarrow Y' \longrightarrow X'\dashrightarrow$ with $X' \in \mathcal{X}$ and $Y' \in \mathcal{Y}$. 
By Proposition~\ref{prop: pushout version 1}, there is a commutative diagram of $\mathbb{E}$-triangles
$$\xymatrix@R=0.4cm{K \ar[r] \ar[d] & A \ar[r]^{f} \ar@{.>}[d]^{j} & B \ar@{-->}[r] \ar@{=}[d] & \\
Y' \ar@{.>}[r] \ar[d] & N \ar@{.>}[r]^{q} \ar@{.>}[d] & B \ar@{-->}[r] &\\
X' \ar@{=}[r] \ar@{-->}[d] & X' \ar@{-->}[d] && \\
& & & } $$
Hence $f=qj$ with $j \in \mathrm{CoFib}_\omega$ and $q \in \mathrm{TFib}_\omega$. 

\vskip5pt

Now for any morphism $f:A\longrightarrow B$, one has  $f=(1,0)\binom{f}{1}:A \longrightarrow B \oplus A \longrightarrow B$. 
By Corollary~\ref{cor_inflation_and_deflation_matrix}, $\binom{f}{1}$ is an $\mathbb{E}$-inflation. 
Hence $\binom{f}{1}=p'i'$ with $i' \in \mathrm{CoFib}_\omega$ and $p' \in \mathrm{TFib}_\omega$. 
Note that $(1,0) \circ p'$ is an $\mathbb{E}$-deflation. 
Hence $(1,0)p'=p''i''$ with $p'' \in \mathrm{TFib}_\omega$ and $i'' \in \mathrm{CoFib}_\omega$. 
Therefore $f=(1,0)\binom{f}{1}=(1,0)p'i'=p''i''i'$ with $p''\in \mathrm{TFib}_\omega$. 
It follows from $\rm (M3')$ that $i''i' \in \mathrm{CoFib}_\omega$.

\vskip5pt

\begin{rem}\label{rem_factor} \ From the proof above, we know that any morphism $f$ in $\mathcal{A}$ can be factored as $f=s\circ t$, where $s$ is an $\mathbb{E}$-deflation with $\mathrm{CoCone}(s)\in \mathcal{Y}$ and $t\in \mathrm{CoFib}_\omega$.    
\end{rem}

Finally, we prove the Two-out-of-Three Axiom (M5). 

\vskip5pt

\textbf{Step 1: $\mathrm{Weq}_\omega$ is closed under compositions.} In \cite[Lemma~3.4]{HZZZ}, the proof of \textbf{Step 1} relies on the $3\times 3$ lemma, which is equivalent to the weakly idempotent complete condition. Here we provide a direct proof of \textbf{Step 1} that do not use the weakly idempotent complete condition.

\vskip5pt

Let $f:A\longrightarrow B$ and $g:B\longrightarrow C$ be in $\mathrm{Weq}_\omega$. 
Then by definition, one has an $\mathbb{E}$-deflation $(f,t):A\oplus W\longrightarrow B$ such that $W \in \omega$ and $\mathrm{CoCone}(f,t)\in \mathcal{Y}$;
and an $\mathbb{E}$-deflation $(g,t'): B \oplus W'\longrightarrow C$ such that $W'\in \omega$ and $\mathrm{CoCone}(g,t')\in \mathcal{Y}$. 
Taking the direct sum of $\mathbb{E}$-deflations $A\oplus W\overset{(f,t)}{\longrightarrow} B$ and $W' \overset{\mathrm{Id}_W'}{\longrightarrow}W'$, one has an $\mathbb{E}$-deflation 
\[\xymatrix@C=1.8cm{{\left(\begin{smallmatrix} f &t & 0 \\ 0 & 0 &1 \end{smallmatrix}\right)}: A\oplus W\oplus W' \ar[r]& B \oplus W'}\]
such that $\mathrm{CoCone}\left(\begin{smallmatrix} f &t & 0 \\ 0 & 0 &1 \end{smallmatrix}\right)\in \mathcal{Y}$. 
Note that $(g,t')\circ \left(\begin{smallmatrix} f &t & 0 \\ 0 & 0 &1 \end{smallmatrix}\right)=(gf,gt,t')$. Hence by Lemma~\ref{lem_two_inflations_composition},
\[(gf,gt,t'):A\oplus W\oplus W'\longrightarrow C\] is an $\mathbb{E}$-deflation,
and there is an $\mathbb{E}$-triangle
\[\xymatrix{{\mathrm{CoCone}\left(\begin{smallmatrix} f &t & 0 \\ 0 & 0 &1 \end{smallmatrix}\right)} \ar[r] & \mathrm{CoCone}(gf,gt,t') \ar[r] & \mathrm{CoCone}(g,t') \ar@{-->}[r]& }\]
Since $\mathcal{Y}$ is closed under extension, one has $\mathrm{CoCone}(gf,gt,t')\in \mathcal{Y}$. Since $\omega=\mathcal{X}\cap \mathcal{Y}$ is closed under finite direct sums, one has $W\oplus W' \in \omega$. Therefore $gf \in \mathrm{Weq}_\omega$.

\vskip5pt

\textbf{Step 2: If $gf,\ f\in\mathrm{Weq_\omega}$, then $g\in\mathrm{Weq}_\omega$.} Our proof of \textbf{Step 2} avoids using the weakly idempotent complete condition, and does not even need the condition that $\omega$ is contravariantly finite in $\mathcal{A}$. To make it precisely, one has the following lemma, which extends \cite[Lemma~3.7]{HZZZ}.

\begin{lem}\ Assume that $\mathcal{A}$ is an extriangulated category. Let $(\mathcal{X}, \mathcal{Y})$ be a hereditary cotorsion pair. Let $f:A\longrightarrow B$ and $g: B\longrightarrow C$ be morphisms in $\mathcal{A}$ such that $f \in \mathrm{Weq}_\omega$ and $gf \in \mathrm{Weq}_\omega$. Then $g \in \mathrm{Weq}_\omega$.
\end{lem}

\begin{proof} \ Since $f \in \mathrm{Weq}_\omega$ and $gf \in \mathrm{Weq}_\omega$, there are $\mathbb{E}$-deflations $(f,t):A\oplus W\longrightarrow B$ such that $W\in \omega$ and $\mathrm{CoCone}(f,t)\in \mathcal{Y}$, and $(gf,t'):A\oplus W'\longrightarrow C$ such that $W' \in \omega$ and $\mathrm{CoCone}(gf,t')\in \mathcal{Y}$.
Taking the direct sum of $\mathbb{E}$-deflations $(f,t)$ and $\mathrm{Id}_W'$, one has an $\mathbb{E}$-deflation
\[\xymatrix@C=1.8cm{{\left(\begin{smallmatrix} f &t & 0 \\ 0 & 0 &1 \end{smallmatrix}\right)}: A\oplus W\oplus W' \ar[r]& B \oplus W'}\]
such that $\mathrm{CoCone}\left(\begin{smallmatrix} f &t & 0 \\ 0 & 0 &1 \end{smallmatrix}\right)\in \mathcal{Y}$. 
Consider $(g,t'):B \oplus W'\longrightarrow C$. Since $\omega$ is closed under finite direct sums, to prove $g \in \mathrm{Weq}_\omega$, it suffices to prove $(g,t') \in \mathrm{TFib}_\omega$. Note that $(g,t')\circ \left(\begin{smallmatrix} f &t & 0 \\ 0 & 0 &1 \end{smallmatrix}\right)=(gf,gt,t'):A\oplus W\oplus W'\longrightarrow C$. 

\vskip5pt

Consider the following diagram of $\mathbb{E}$-triangles
\[\xymatrix@R=0.4cm{\mathrm{CoCone}(gf,t')\ar[r] \ar@{=}[d] & F \ar[r] \ar@{.>}[d] & W\ar[d]^{gt} \ar@{-->}[r]^{(gt)^*\delta} &\\ \mathrm{CoCone}(gf,t')\ar[r] & A \oplus W' \ar[r]^-{(gf,t')} & C \ar@{-->}[r]^{\delta} &}\]
where the first row is a realization of $(gt)^*\delta$. By Proposition~\ref{prop: pullback mid complete homotopy square}, there exists a morphism $F\longrightarrow A \oplus W'$ such that the right square is homotopy cartesian, that is, there is an $\mathbb{E}$-triangle 
\[\xymatrix@C=1.4cm{F\ar[r]& A\oplus W'\oplus W \ar[r]^-{(gf,t',gt)}& C \ar@{-->}[r]&}\]
Hence one has an $\mathbb{E}$-triangle 
\[\xymatrix@C=1.4cm{F\ar[r]& A\oplus W\oplus W' \ar[r]^-{(gf,gt,t')}& C \ar@{-->}[r]&}\]
Since $\mathrm{CoCone}(gf,t')$ and $W$ are in $\mathcal{Y}$ and $\mathcal{Y}$ is closed under extensions, one has $F \in \mathcal{Y}$. 
Therefore $(gf,gt,t')$ is an $\mathbb{E}$-deflation such that $\mathrm{CoCone}(gf,gt,t')\in \mathcal{Y}$. 
Put $a:=\left(\begin{smallmatrix} f &t & 0 \\ 0 & 0 &1 \end{smallmatrix}\right)$ and $b:=(g,t')$. By the following claim, one has $b=(g,t') \in \mathrm{TFib}_\omega$, and hence $g \in \mathrm{Weq}_\omega$.

\vskip5pt

\textbf{Claim 1.} Let $a:D\longrightarrow E$ and $b:E\longrightarrow C$ be morphisms in $\mathcal{A}$. If $ba$ and $a$ are $\mathbb{E}$-deflations such that $\mathrm{CoCone}(ba)$ and $\mathrm{CoCone}(a)$ are in $\mathcal{Y}$, then $b \in \mathrm{TFib}_\omega$.

\vskip5pt

Now it suffices to prove \textbf{Claim 1}. By completeness of the cotorsion pair $(\mathcal{X},\mathcal{Y})$, there is an $\mathbb{E}$-triangle $D \overset{h}{\longrightarrow} Y \longrightarrow X\dashrightarrow$ such that $Y \in \mathcal{Y}$ and $\mathcal{X} \in \mathcal{X}$. By Proposition~\ref{prop: ET4 version homotopy}, there is a commutative diagram of $\mathbb{E}$-triangles
\[\xymatrix@R=0.4cm{\mathrm{CoCone}(a)\ar[r]^-k \ar@{=}[d] & D \ar[r]^a \ar[d]^h & E \ar@{-->}[r] \ar@{.>}[d] & \\
\mathrm{CoCone}(a)\ar@{.>}[r]^-{hk} & Y \ar[d] \ar@{.>}[r] & L \ar@{-->}[r] \ar@{.>}[d] &\\
& X \ar@{=}[r] \ar@{-->}[d]& X \ar@{-->}[d] & \\ &&&}\]
and an $\mathbb{E}$-triangle $D \overset{\binom{a}{h}}{\longrightarrow} E \oplus Y \longrightarrow L\dashrightarrow$. 
Since $\mathrm{CoCone}(a)$ and $Y$ are in $\mathcal{Y}$ and $(\mathcal{X},\mathcal{Y})$ is hereditary, one has $L \in \mathcal{Y}$. 
Consider $(b,0):E\oplus Y\longrightarrow C$. 
Note that $(b,0)\circ \binom{a}{h}=ba$. 
Since $ba$ is an $\mathbb{E}$-deflation and $\binom{a}{h}$ is an $\mathbb{E}$-inflation, by Lemma~\ref{lem_deflation_circ_inflation_is_deflation}, $(b,0):E\oplus Y\longrightarrow C$ is an $\mathbb{E}$-deflation, and there is an $\mathbb{E}$-triangle
\[\xymatrix{\mathrm{CoCone}(ba)\ar[r] & \mathrm{CoCone}(b,0)\ar[r] & \mathrm{Cone}\binom{a}{h} \ar@{-->}[r]&}\]
Since $\mathcal{Y}$ is closed under extensions, one has $\mathrm{CoCone}(b,0)\in \mathcal{Y}$.
By completeness of the cotorsion pair $(\mathcal{X},\mathcal{Y})$, there is an $\mathbb{E}$-triangle $Y' \longrightarrow W'' \overset{v}{\longrightarrow} Y\dashrightarrow$ with $W'' \in \mathcal{X}$ and $Y' \in \mathcal{Y}$. 
Since $\mathcal{Y}$ is closed under extension, one has $W'' \in \mathcal{Y}$, and hence $W'' \in \omega$. 
Taking the direct sum of $\mathrm{Id}_E$ and $v$, one obtains an $\mathbb{E}$-deflation $E\oplus W''\overset{\left(\begin{smallmatrix} 1&0\\0&v \end{smallmatrix}\right)}{\longrightarrow} E\oplus Y$ with $\mathrm{CoCone}\left(\begin{smallmatrix} 1&0\\0&v \end{smallmatrix}\right)=Y'\in \mathcal{Y}$. 
Consider $(b,0)=(b,0)\circ\left(\begin{smallmatrix} 1&0\\0&v \end{smallmatrix}\right):E\oplus W''\longrightarrow C$, see
\[\xymatrix@R=0.4cm{E\oplus W'' \ar[rr]^{(b,0)} \ar[rd]_-{\left(\begin{smallmatrix} 1&0\\0&v \end{smallmatrix}\right)} && C \\ & E\oplus Y \ar[ru]_-{(b,0)} & }\]
It follows from $\rm (ET4)^{op}$ that $(b,0):E\oplus W''\longrightarrow C$ is an $\mathbb{E}$-deflation and $\mathrm{CoCone}(b,0) \in \mathcal{Y}$. This completes the proof of \textbf{Claim 1}.
\end{proof}

\textbf{Step 3: If $gf,\ g\in\mathrm{Weq}_\omega$, then $f\in\mathrm{Weq}_\omega$.}
Our proof of \textbf{Step 3} is almost the same as \cite[Lemma~3.8]{HZZZ} and \cite[Lemma~3.9, Lemma~3.10]{CLZ}, except for the last step of the proof of Lemma~\ref{lem_BR_two_of_three_Step3}.
\begin{lem}\label{lem_BR_two_of_three_Step3}\ 
Assume that $\mathcal{A}$ is an extriangulated category. Let $(\mathcal{X},\mathcal{Y})$ be a hereditary cotorsion pair. Let $f:A\longrightarrow B$ and $g: B\longrightarrow C$ be morphisms in $\mathcal{A}$ such that $gf \in \mathrm{Weq}_\omega$, $f \in \mathrm{CoFib}_\omega$ and $g$ is an $\mathbb{E}$-deflation with $\mathrm{CoCone}(g)\in \mathcal{Y}$. Then $f \in \mathrm{Weq}_\omega$.
\end{lem}
\begin{proof}\ We first show that $f$ is a splitting $\mathbb{E}$-inflation. Since $f\in \mathrm{CoFib}_\omega$, $f$ is an $\mathbb{E}$-inflation with $\mathrm{Cone}(f)\in \mathcal{X}$. Since $gf \in \mathrm{Weq}_\omega$, there is an $\mathbb{E}$-deflation $(gf,t):A\oplus W\longrightarrow C$ such that $W \in \omega$ and $\mathrm{CoCone}(gf,t)\in \mathcal{Y}$. Consider the commutative diagram with $\mathbb{E}$-triangles
\[\xymatrix@R=0.4cm{& A \ar[r]^f \ar[d]_-{\binom{1}{0}} & B \ar[r] \ar[d]^g & \mathrm{Cone}(f) \ar@{-->}[r]& \\ \mathrm{CoCone}(gf,t)\ar[r] & A\oplus W \ar[r]^-{(gf,t)} & C \ar@{-->}[r]& }\]
Since $\mathbb{E}(\mathrm{Cone}(f),\mathrm{CoCone}(gf,t))=0$, by the Ext-Lifting lemma \ref{lem_Ext_Lifting}, there exists a morphism $\binom{s_1}{s_2}:B\longrightarrow A\oplus W$ such that $\mathrm{Id}_A=s_1f$. This shows that $f$ is a splitting inflation. 

\vskip5pt

It remains to show that $\mathrm{Cone}(f)\in\mathcal{Y}$. Since $f$ is a splitting $\mathbb{E}$-inflation, one can write $gf$ as
\[\xymatrix@R=0.4cm{A \ar[rr]^{gf} \ar[rd]_-{f=\binom{1}{0}} && C \\ & A\oplus X \ar[ur]_-{g=(gf,t')}&}\]
where $X:=\mathrm{Cone}(f)\in\mathcal{X}$ and $g=(gf,t')$ is an $\mathbb{E}$-deflation with $\mathrm{CoCone}(gf,t')\in\mathcal{Y}$. 
Since $(gf,t')=(gf,t,t')\left(\begin{smallmatrix}1&0\\0&0\\0&1\end{smallmatrix}\right):A\oplus X\longrightarrow A\oplus W\oplus X\longrightarrow C$ is an $\mathbb{E}$-deflation and $\left(\begin{smallmatrix}1&0\\0&0\\0&1\end{smallmatrix}\right)$ is an $\mathbb{E}$-inflation, 
it follows from Lemma~\ref{lem_deflation_circ_inflation_is_deflation} that $(gf,t,t')$ is an $\mathbb{E}$-deflation, 
and there is an $\mathbb{E}$-triangle
\[\xymatrix{\mathrm{CoCone}(gf,t') \ar[r] & \mathrm{CoCone}(gf,t,t') \ar[r] & W \ar@{-->}[r] &}\]
Since $\mathrm{CoCone}(gf,t')\in \mathcal{Y}$ and $W \in \omega$, one has $\mathrm{CoCone}(gf,t,t')\in \mathcal{Y}$. 
Note that $(gf,t)=(gf,t,t')\left(\begin{smallmatrix}1&0\\0&1\\0&0\end{smallmatrix}\right):A\oplus W\longrightarrow A\oplus W\oplus X\longrightarrow C$.
By Proposition~\ref{prop_pushout_left_comp}, there is a commutative diagram of $\mathbb{E}$-triangles
$$\xymatrix@R=0.6cm{\mathrm{CoCone}(gf,t) \ar@{.>}[r] \ar[d] & \mathrm{CoCone}(gf,t,t') \ar@{.>}[r] \ar[d] & X \ar@{-->}[r] \ar@{=}[d] & \\
A\oplus W \ar[d]_{(gf,t)} \ar[r]^{\left(\begin{smallmatrix}1&0\\0&1\\0&0\end{smallmatrix}\right)}  & A\oplus W\oplus X \ar[r] \ar[d]^{(gf,t,t')} & X \ar@{-->}[r] &\\ 
C \ar@{=}[r] \ar@{-->}[d] & C \ar@{-->}[d]&& \\
& & & } $$
Since $\mathrm{CoCone}(gf,t), \ \mathrm{CoCone}(gf,t,t')\in \mathcal{Y}$, and the cotorsion pair $(\mathcal{X},\mathcal{Y})$ is hereditary, one has $X \in \mathcal{Y}$, and hence $X=\mathrm{Cone}(f)\in \omega$. 
This completes the proof. 
\end{proof}

We next prove \textbf{Step 3}. 
Since $g \in \mathrm{Weq}_\omega$, there is an $\mathbb{E}$-deflation $(g,t):B\oplus W\longrightarrow C$ such that $W \in \omega$ and $\mathrm{CoCone}(g,t)\in \mathcal{Y}$.
By Remark~\ref{rem_factor}, one can factor $\binom{f}{0}$ as $\binom{f}{0}=\binom{p_1}{p_2}i$ where $i \in \mathrm{CoFib}_\omega$ and $\binom{p_1}{p_2}$ is an $\mathbb{E}$-deflation with $\mathrm{CoCone}\binom{p_1}{p_2}\in \mathcal{Y}$. 
Hence it follows from $\rm (ET4)^{op}$ that $(g,t)\circ \binom{p_1}{p_2}$ is an $\mathbb{E}$-deflation and $\mathrm{CoCone}((g,t) \binom{p_1}{p_2})\in \mathcal{Y}$. 
Write 
\[gf=(g,t)\left(\begin{smallmatrix} f\\0 \end{smallmatrix}\right)=(g,t)\left(\begin{smallmatrix} p_1\\p_2 \end{smallmatrix}\right) i\]
where $gf \in \mathrm{Weq}_\omega$, $i \in \mathrm{CoFib}_\omega$ and $(g,t)\binom{p_1}{p_2}$ is an $\mathbb{E}$-deflation with $\mathrm{CoCone}((g,t) \binom{p_1}{p_2})\in \mathcal{Y}$. 
By Lemma~\ref{lem_BR_two_of_three_Step3}, one has $i \in \mathrm{TCoFib}_\omega$, and hence $\binom{f}{0}=\binom{p_1}{p_2} i \in \mathrm{Weq}_\omega$. 
Since $(1,0):B\oplus W\longrightarrow B$ is in $\mathrm{TFib}_\omega \subseteq \mathrm{Weq}_\omega$, by \textbf{Step 1}, $f=(1,0) \binom{f}{0}:A\longrightarrow B\oplus W\longrightarrow B$ is in $\mathrm{Weq}_\omega$. This completes the proof of \textbf{Step 3}.

\vskip5pt

Therefore $(\mathrm{CoFib}_\omega,\mathrm{Fib}_\omega,\mathrm{Weq}_\omega)$ is a weak classical model structure.

\subsection{\bf Hereditary complete cotorsion pair arising from a weak classical model structure} \ The aim of this subsection is to prove the ``only if'' part of Theorem~\ref{thm_HZZZ_noWIC}. Assume $(\mathrm{CoFib}_{\omega},\mathrm{Fib}_{\omega},\mathrm{Weq}_{\omega})$ as defined in $\eqref{eq_omega_model_structure}$ is a weak classical model structure on $\mathcal{A}$. We will show that $(\mathcal{X},\mathcal{Y})$ is a hereditary complete cotorsion pair in $\mathcal{A}$, and $\omega$ is contravariantly finite in $\mathcal{A}$.

\vskip5pt

Clearly, the class of cofibrant objects $\mathcal{C}_{\omega}$ is $\mathcal{X}$, and the class of fibrant objects $\mathcal{F}_{\omega}$ is $\mathcal{A}$. We claim that the class of trivial objects $\mathcal{W}_{\omega}$ is $\mathcal{Y}$. For each $Y \in \mathcal{Y}$, by definition, the morphism $Y \to 0$ is in $\mathrm{Weq}_{\omega}$, and hence $Y \in \mathcal{W}_{\omega}$. Conversely, for each $W \in \mathcal{W}_{\omega}$, the morphism $W \to 0$ is in $\mathrm{Weq}_{\omega}$, and hence there exists an object $W' \in \omega$ such that $W \oplus  W' \in \mathcal{Y}$. Since $\mathcal{Y}$ is closed under direct summands, one has $W \in \mathcal{Y}$.

\vskip5pt

We first prove that $\mathbb{E}(\mathcal{X},\mathcal{Y})=0$. Take $\delta \in \mathbb{E}(X,Y)$ with $X \in \mathcal{X}$ and $Y \in \mathcal{Y}$. Then there is an $\mathbb{E}$-triangle $Y \xrightarrow{x} A \xrightarrow{y} X \overset{\delta}{\dashrightarrow}$. Since $X \in \mathcal{X}$ and $\mathcal{C}_\omega=\mathcal{X}$, one has $x \in \mathrm{CoFib}_\omega$. Since $Y \in \mathcal{Y}$ and $\mathcal{W}_\omega\cap \mathcal{F}_\omega=\mathcal{Y}$, one has $Y\longrightarrow 0$ is a trivial fibration. By (M1), $\mathrm{Id}_Y:Y\longrightarrow Y$ factors through $x$, see
\[\xymatrix@R=0.4cm{Y \ar[r]^{\mathrm{Id}_Y} \ar[d]_x & Y \ar[d] \\ A \ar[r] \ar@{.>}[ur] & 0}\]
Thus $\delta$ splits, and hence $\mathbb{E}(\mathcal{X},\mathcal{Y})=0$.  Therefore by Lemma~\ref{lem_BR_charact_TCoFib_TFib}, one has 
\[\begin{aligned}
\mathrm{TCoFib}_\omega&=\{f\mid f\text{ is a splitting }\mathbb{E}\text{-inflation with }\mathrm{Cone}(f)\in\omega\},\\
\mathrm{TFib}_\omega&=\{p:A\longrightarrow B\mid \text{there is an }\mathbb{E}\text{-deflation }(p,0):A\oplus W\longrightarrow B\text{ such that }W \in \omega\\
&\hspace{24mm}\text{and }\mathrm{CoCone}(p,0)\in\mathcal{Y}\}.
\end{aligned}\]

Now we show that $(\mathcal{X},\mathcal{Y})$ is a complete cotorsion pair. Let $X \in \mathcal{A}$. 
By (M2), factor $0\longrightarrow X$ as $0\longrightarrow K \overset{p}{\longrightarrow} X$ with $0\longrightarrow K$ in $\mathrm{CoFib}_\omega$ and $p  \in \mathrm{TFib}_\omega$. 
Hence $K \in \mathcal{X}$, and there is an $\mathbb{E}$-deflation $(p,0):K\oplus W\longrightarrow X$ with $W \in \omega$ and $\mathrm{CoCone}(p,0)\in\mathcal{Y}$. 
Note that $0\longrightarrow W$ and $W \overset{\binom{0}{1}}{\longrightarrow} K \oplus W$ are both in $\mathrm{CoFib}_\omega$. 
By $\rm (M3')$, $0\longrightarrow K \oplus W$ is in $\mathrm{CoFib}_\omega$, and hence $K \oplus W \in \mathcal{X}$. 
By (M2), factor $X\longrightarrow 0$ as $X\overset{i}{\longrightarrow} M \longrightarrow 0$ with $i \in \mathrm{CoFib}_\omega$ and $M \longrightarrow 0$ in $\mathrm{TFib}_\omega$. 
Hence $\mathrm{Cone}(i) \in \mathcal{X}$, and there is an $\mathbb{E}$-deflation $(0,0):M\oplus W'\longrightarrow 0$ with $W' \in \omega$ and $\mathrm{CoCone}(0,0)\in\mathcal{Y}$. 
Since $\mathcal{Y}$ is closed under direct summand, one has $M \in \mathcal{Y}$. 
Thus $(\mathcal{X},\mathcal{Y})$ is a complete cotorsion pair by \cite[Fact~2.17]{HZZZ}.

\vskip5pt

Next we show that the complete cotorsion pair $(\mathcal{X}, \mathcal{Y})$ is hereditary. 
By \cite[Proposition~2.18]{HZZZ}, it suffices to prove that for any $\mathbb{E}$-triangle $Y_1 \longrightarrow Y_2 \overset{p}{\longrightarrow} Z \dashrightarrow$ with $Y_1, Y_2 \in \mathcal{Y}$, one has $Z \in \mathcal{Y}$. 
Note that $p \in \mathrm{TFib}_\omega$, and hence $p \in \mathrm{Weq}_\omega$. 
Since $\mathcal{W}_\omega=\mathcal{Y}$, it follows from (M5) that $Z \in \mathcal{W}_\omega=\mathcal{Y}$. 

\vskip5pt

Finally we prove that $\omega$ is contravariantly finite in $\mathcal{A}$. 
By (M2), for any object $X \in \mathcal{A}$, factor $0\longrightarrow X$ as     $0\longrightarrow W \overset{g}{\longrightarrow} X$ with $0\longrightarrow W$ in $\mathrm{TCoFib}_\omega$ and $g \in \mathrm{Fib}_\omega$. 
Hence $W \in \omega$, and for each $W' \in \omega$, $\mathcal{A}(W',g)$ is epic. 
This completes the proof of the ``only if'' part.

\vskip5pt

Since $\mathcal{C}_\omega=\mathcal{X}$, $\mathcal{F}_\omega=\mathcal{A}$, $\mathcal{W}_\omega=\mathcal{Y}$, it follows from Corollary~\ref{cor_add_quotient_conjecture} that there is an equivalence $\mathrm{Ho}(\mathcal{A})\cong \mathcal{X}/\omega$ of additive categories.

\section{\bf Application}

\subsection{\bf Frobenius extriangulated category} \ In this section, we show that any Frobenius extriangulated category $\mathcal{F}$ admits an exact weak classical model structure; it is a closed model structure if and only if $\mathcal{F}$ is weakly idempotent complete.

\begin{defn}[{\cite[Definition~3.23]{NP}}]\ Let $\mathcal{A}$ be an extriangulated category. An object $P \in \mathcal{A}$ is called \emph{projective}, if for any $\mathbb{E}$-triangle $A \overset{x}{\longrightarrow }B \overset{y}{\longrightarrow} C \overset{\delta}{\dashrightarrow}$ and any morphism $c: P\longrightarrow C$, there exists $b:P \longrightarrow B$ such that $c=y\circ b$. 

\vskip5pt

Denote by $\mathrm{Proj}(\mathcal{A})$ the full subcategory of projective objects in $\mathcal{A}$. 
Dually, denote by $\mathrm{Inj}(\mathcal{A})$ the full subcategory of injective objects in $\mathcal{A}$.
\end{defn}

\begin{prop}[{\cite[Proposition~3.24]{NP}}]\label{prop_Frobenius_projective_objects}\ Let $\mathcal{A}$ be an extriangulated category. Then 
\vskip5pt

$\rm (1)$ \ An object $P \in \mathcal{A}$ is projective if and only if $\mathbb{E}(P,X)=0$ for any $X \in \mathcal{A}$.

\vskip5pt

$\rm (1')$ \ An object $I \in \mathcal{A}$ is injective if and only if $\mathbb{E}(X,I)=0$ for any $X \in \mathcal{A}$.
\end{prop}

\begin{prop}\label{prop_Frobenius_two_of_three_proj}\ Let $\mathcal{A}$ be an extriangulated category, and $X \overset{f}{\longrightarrow}Y\overset{g}{\longrightarrow}Z\overset{\delta}{\dashrightarrow}$ an $\mathbb{E}$-triangle. Then one has the following

\vskip5pt

$\rm (1)$ \ If $Y,\ Z \in \mathrm{Proj}(\mathcal{A})$, then $X \in \mathrm{Proj}(\mathcal{A})$.

\vskip5pt

$\rm (1')$ \ If $X,\ Y \in \mathrm{Inj}(\mathcal{A})$, then $Z \in \mathrm{Inj}(\mathcal{A})$.
\end{prop}
\begin{proof} \ (1) \ Suppose an $\mathbb{E}$-triangle $L \overset{x}{\longrightarrow }M \overset{y}{\longrightarrow} N \overset{\delta}{\dashrightarrow}$ and a morphism $a: X\longrightarrow N$. By Theorem~\ref{thm_homology_fundamental}, one has an exact sequence
\[\mathcal{A}(Y,N) \overset{\mathcal{A}(f,N)}{\longrightarrow} \mathcal{A}(X,N) \longrightarrow \mathbb{E}(Z,N)\]
Since $Z \in \mathrm{Proj}(\mathcal{A})$, one has $\mathbb{E}(Z,N)=0$, and hence $\mathcal{A}(f,N)$ is surjective. Hence there exists $b:Y\longrightarrow N$ such that $bf=a$. Since $Y \in \mathrm{Proj}(\mathcal{A})$, there exists $c:Y\longrightarrow M$ such that $b=yc$. Put $d=cf:X\longrightarrow M$. Then one has $yd=ycf=bf=a$. Therefore $X \in \mathrm{Proj}(\mathcal{A})$. 

\vskip5pt

$(1')$ \  This can be proved dually.
\end{proof}

\begin{defn}[{\cite[Definition~3.25]{NP}}]\ Let $\mathcal{A}$ be an extriangulated category. One says that $\mathcal{A}$ has \emph{enough projective objects}, if for any object $X \in \mathcal{A}$, there exists an $\mathbb{E}$-triangle $A \overset{x}{\longrightarrow }P \overset{y}{\longrightarrow} X \overset{\delta}{\dashrightarrow}$ such that $P \in \mathrm{Proj}(\mathcal{A})$. Dually, one says that $\mathcal{A}$ has \emph{enough injective objects}, if for any object $X \in \mathcal{A}$, there exists an $\mathbb{E}$-triangle $X \overset{i}{\longrightarrow }I \overset{p}{\longrightarrow} B \overset{\delta}{\dashrightarrow}$ such that $I \in \mathrm{Inj}(\mathcal{A})$.
\end{defn}

\begin{defn}[{\cite[Definition~7.1]{NP}}]\label{defn_Frobenius_extri_cat}\ An extriangulated category $(\mathcal{A},\mathbb{E},\mathfrak{s})$ is said to be \emph{Frobenius} if it satisfies the following conditions.

\vskip5pt

(1) \ $(\mathcal{A},\mathbb{E},\mathfrak{s})$ has enough projective objects and enough injective objects.
\vskip5pt

(2) \ $\mathrm{Proj}(\mathcal{A})=\mathrm{Inj}(\mathcal{A})$.
\end{defn}

Let $\mathcal{F}$ be a Frobenius extriangulated category with $\mathcal{I}=\mathrm{Inj}(\mathcal{F})$. Denote by $\underline{\mathcal{F}}$ (also by $\mathcal{F}/\mathcal{I}$) the stable category of $\mathcal{F}$. Define three classes of morphisms in $\mathcal{F}$ as follows:
\begin{equation}\label{eq_Frobenius}\ 
\begin{aligned}
\mathrm{CoFib}&=\{f\mid f\text{ is an }\mathbb{E}\text{-inflation}\}.\\
\mathrm{Fib}&=\{f\mid f\text{ is an }\mathbb{E}\text{-deflation}\}.\\
\mathrm{Weq}&=\{f\mid \underline{f}\text{ is an isomorphism in }\underline{\mathcal{F}}\}.
\end{aligned}
\end{equation}

We call a morphism in $\mathrm{CoFib}\cap \mathrm{Weq}$ a \emph{trivial $\mathbb{E}$-inflation}, a morphism in $\mathrm{Fib}\cap \mathrm{Weq}$ a \emph{trivial $\mathbb{E}$-deflation}. We need the following lemma.

\begin{lem}\label{lem_Frobenius_trivial_morphisms} \ Let $\mathcal{F}$ be a Frobenius extriangulated category with $\mathcal{I}=\mathrm{Inj}(\mathcal{F})$. 

\vskip5pt

$(1)$ \ Let $i:A\longrightarrow B$. Then $i$ is a trivial $\mathbb{E}$-inflation if and only if $i$ is a splitting $\mathbb{E}$-inflation and $\mathrm{Cone}(i) \in \mathcal{I}$.

\vskip5pt

$(1')$ \ Let $p:X\longrightarrow Y$. Then $p$ is a trivial $\mathbb{E}$-deflation if and only if $p$ is a splitting $\mathbb{E}$-deflation and $\mathrm{CoCone}(p) \in \mathcal{I}$.
\end{lem}

\begin{proof} \ $(1)$ \ Suppose that $\binom{1}{0}:A\longrightarrow A\oplus Q$ is a splitting $\mathbb{E}$-inflation and $Q \in \mathcal{I}$. 
Since $Q$ is a zero object in $\underline{\mathcal{F}}$, one has  $\binom{1}{0}$ is an isomorphism in $\underline{\mathcal{F}}$. 
Conversely, suppose that $i$ is a trivial $\mathbb{E}$-inflation.  
Since $\underline{i}$ is an isomorphism in $\underline{\mathcal{F}}$, there exists $j:B\longrightarrow A$ such that $\underline{j}\circ\underline{i}=\mathrm{Id}_A$ and $\underline{i}\circ\underline{j}=\mathrm{Id}_B$ in $\underline{\mathcal{F}}$, and the following two diagrams commute
$$\xymatrix@R=0.4cm{A \ar[rr]^{ji-\mathrm{Id}_A} \ar[dr]_{-c} && A\\& P \ar[ur]_{d} &}\qquad\xymatrix@R=0.4cm{A \ar[rr]^{\mathrm{Id}_A} \ar[dr]_{\binom{i}{c}} && A\\& B\oplus P \ar[ur]_{(j,d)} &}$$
where $P \in \mathcal{I}$. 
Since $i$ is an $\mathbb{E}$-inflation, there is a morphism $c':B\longrightarrow P$ such that the following diagram with an $\mathbb{E}$-triangle commute
$$\xymatrix@R=0.4cm{A \ar[r]^{i} \ar[d]_{c} & B \ar[r]^{\pi} \ar@{.>}[dl]^{c'} & Q \ar@{-->}[r] & \\ P & & &}$$
Thus, $\binom{i}{c}=\binom{1}{c'}i$. 
Note that $\mathrm{Id}_A=(j,d)\circ \binom{i}{c}=(j,d)\circ \binom{1}{c'} \circ i$. 
Hence $i$ is a splitting $\mathbb{E}$-inflation.
Write $i=\binom{1}{0}:A\longrightarrow A\oplus Q$ and $j=(\alpha,\beta):A\oplus Q \longrightarrow A$. Then
$$\left(\begin{smallmatrix}
    \underline{1}\\\underline{0}
\end{smallmatrix}\right)(\underline{\alpha},\underline{\beta})=\left(\begin{smallmatrix}\underline{\alpha}&\underline{\beta}\\\underline{0}&\underline{0}\end{smallmatrix}\right)=\left(\begin{smallmatrix}\underline{1}&\underline{0}\\
\underline{0}&\underline{1}\end{smallmatrix}\right).$$
So $\underline{\mathrm{Id}_Q}=0$, i.e., $Q=0$ in $\underline{\mathcal{F}}$, and hence $Q \in \mathcal{I}$. This completes the proof of (1).

\vskip5pt

(1') \ This can be dually proved.
\end{proof}

As an application of Theorem~\ref{thm_Hovey_Correspond_extri_cat} and Theorem~\ref{thm_main}, we have the following theorem.

\begin{thm}\label{thm_Frobenius_extri_cat} \ Let $\mathcal{F}$ be a Frobenius extriangulated category with $\mathcal{I}=\mathrm{Inj}(\mathcal{F})$. Then the triple of classes $(\mathrm{CoFib}, \mathrm{Fib}, \mathrm{Weq})$ as defined in \eqref{eq_Frobenius} is an exact weak classical model structure on $\mathcal{F}$ and the homotopy category $\mathrm{Ho}(\mathcal{F})=\mathcal{F}/_{\sim}$ is the stable category $\underline{\mathcal{F}}$.

\vskip5pt

Moreover, it is a closed model structure if and only if $\mathcal{F}$ is weakly idempotent complete.
\end{thm}
\begin{proof} By Proposition~\ref{prop_Frobenius_projective_objects} and Proposition~\ref{prop_Frobenius_two_of_three_proj}, one sees that $(\mathcal{F},\mathcal{F},\mathcal{I})$ is a Hovey-triple. Thus, by Theorem~\ref{thm_Hovey_Correspond_extri_cat} and Remark~\ref{rem_weakly_classical_model_structure}, to prove that $(\mathrm{CoFib}, \mathrm{Fib}, \mathrm{Weq})$ is an exact weak classical model structure, it suffices to prove the following \textbf{Claim 1.}

\vskip5pt

\textbf{Claim 1.} $\mathrm{Weq} =\{pi\mid i \ \text{is an $\mathbb{E}$-inflation}, \mathrm{Cone}(i)\in \mathcal{I}, \ p\ \text{is an $\mathbb{E}$-deflation},  \mathrm{CoCone}(p)\in \mathcal{I}\}.$

\vskip5pt

Let $i:A\longrightarrow B$ be an $\mathbb{E}$-inflation with $\mathrm{Cone}(i)\in \mathcal{I}$, $p:B\longrightarrow C$ be an $\mathbb{E}$-deflation with $\mathrm{CoCone}(p)\in \mathcal{I}$. 
Since $\mathbb{E}(\mathrm{Cone}(i),A)=0$, $i$ is a splitting $\mathbb{E}$-inflation. 
By Lemma~\ref{lem_Frobenius_trivial_morphisms}, $i \in \mathrm{CoFib}\cap \mathrm{Weq}$, and hence $\underline{i}$ is an isomorphism in $\underline{\mathcal{F}}$.
Since $\mathbb{E}(C,\mathrm{CoCone}(p))=0$, $p$ is a splitting $\mathbb{E}$-deflation. 
By Lemma~\ref{lem_Frobenius_trivial_morphisms}, $p \in \mathrm{Fib}\cap \mathrm{Weq}$, and hence $\underline{p}$ is an isomorphism in $\underline{\mathcal{F}}$.
Therefore $\underline{p\circ i}=\underline{p}\circ \underline{i}$ is an isomorphism in $\underline{\mathcal{F}}$, that is, $pi \in \mathrm{Weq}$.

\vskip5pt

Conversely, suppose that $f:A\longrightarrow B$ is in $\mathrm{Weq}$. 
Since $\mathcal{F}$ has enough projectives, there is an $\mathbb{E}$-triangle $K \longrightarrow P \overset{\pi}{\longrightarrow} B\dashrightarrow$ such that $P \in \mathrm{Proj}(\mathcal{F})$.
Factor $f$ as $f=(f,\pi)\binom{1}{0}$, see 
\[\xymatrix@R=0.4cm{A \ar[rr]^f \ar[rd]_-{\binom{1}{0}} && B \\ & A \oplus P \ar[ru]_-{(f,\pi)}&} \]
Since $\binom{1}{0}$ is a splitting $\mathbb{E}$-inflation and $\mathrm{Cone}(i)=P\in \mathrm{Proj}(\mathcal{F})$, by Lemma~\ref{lem_Frobenius_trivial_morphisms}, $\underline{\binom{1}{0}}$ is an isomorphism in $\underline{\mathcal{F}}$. 
Since $\underline{f}\in \mathrm{Weq}$, $\underline{(f,\pi)}$ is an isomorphism in $\underline{\mathcal{F}}$.
Since $\pi$ is an $\mathbb{E}$-deflation, it follows from Corollary~\ref{cor_inflation_and_deflation_matrix} that $(f,\pi)$ is an $\mathbb{E}$-deflation. 
Therefore $\mathrm{CoCone}(f,\pi) \in \mathcal{I}$ by Lemma~\ref{lem_Frobenius_trivial_morphisms}. This completes the proof of \textbf{Claim 1.}

\vskip5pt

Next we prove $\mathrm{Ho}(\mathcal{F})=\underline{\mathcal{F}}$. By Theorem~\ref{thm_FTOCMS}, one has $\mathrm{Ho}(\mathcal{F})=\mathcal{F}/_{\sim}$, where $\sim$ is the homotopy relation on $\mathcal{F}$. It follows from Theorem~\ref{thm_factor_through_CFW} that $f \sim g$ if and only if $f-g$ factors through an object in $\mathcal{I}$. Therefore $\mathrm{Ho}(\mathcal{F})=\underline{\mathcal{F}}$.

\vskip5pt

Finally, it remains to prove that $(\mathrm{CoFib}, \mathrm{Fib}, \mathrm{Weq})$ is a closed model structure if and only if $\mathcal{F}$ is weakly idempotent complete.

\vskip5pt

If $\mathcal{F}$ is weakly idempotent complete, since $(\mathcal{F},\mathcal{F},\mathcal{I})$ is a Hovey-triple, it follows from \cite[Section~5.3]{NP} that the model structure is closed.

\vskip5pt

If $(\mathrm{CoFib}, \mathrm{Fib}, \mathrm{Weq})$ is a closed model structure, then $\mathrm{CoFib}=\{f\mid f\text{ is an } \mathbb{E}\text{-inflation}\}$ is closed under retract. 
It follows from Proposition~\ref{prop_WIC_condition} that $\mathcal{F}$ is weakly idempotent complete.

\vskip5pt

This completes the proof.
\end{proof}

\subsection{\bf A weak classical model structure which is not classical}\label{sec_Frobenius} \ In this subsection, we construct a Frobenius extriangulated category $\mathcal{F}$ such that the model structure $(\mathrm{CoFib}, \mathrm{Fib}, \mathrm{Weq})$ in Theorem~\ref{thm_Frobenius_extri_cat} on $\mathcal{F}$ is weak classical but not classical.

\vskip5pt

Let $R$ be a nonzero ring, and $C^b(R\text{-}\mathrm{Mod})$  the category of bounded complexes of left $R$-modules. Denote by $K^b(R\text{-}\mathrm{Mod})$ the bounded homotopy category of left $R$-modules, and by $[X,Y]$ the Hom sets of $K^b(R\text{-}\mathrm{Mod})$. 
Then $C^b(R\text{-}\mathrm{Mod})$, together with the class $\mathcal{S}$ of degreewise split short exact sequences, is a Frobenius exact category.
The $\mathcal{S}$-projective objects and $\mathcal{S}$-injective objects in $C^b(R\text{-}\mathrm{Mod})$ coincide and are precisely the bounded contractible complexes.

\vskip5pt

Let $\mathcal{E}=\{X \in C^b(R\text{-}\mathrm{Mod})\mid \text{ If }d_X^0:X^0\longrightarrow X^1\text{ is monic, then }d_X^0\text{ is an isomorphism}\}$.
Then $\mathcal{E}\subseteq C^b(R\text{-}\mathrm{Mod})$ is closed under $\mathcal{S}$-extensions, and hence is an exact category. 
Denote also by $\mathcal{S}$ the class of degreewise split short exact sequences in $\mathcal{E}$.

\vskip5pt

Indeed, for any degreewise split short exact sequence $0\longrightarrow X\longrightarrow Y\longrightarrow Z\longrightarrow 0$ in $C^b(R\text{-}\mathrm{Mod})$ with $X,\ Z \in \mathcal{E}$, we will show that $Y \in \mathcal{E}$. Consider the following commutative diagram of short exact sequences in $R\text{-}\mathrm{Mod}$
$$\xymatrix@R=0.4cm{0 \ar[r] & X^0 \ar[r] \ar[d]_{d_X^0}& Y^0 \ar[r] \ar[d]_{d_Y^0} & Z^0 \ar[r] \ar[d]_{d_Z^0} & 0 \\
0 \ar[r] & X^1 \ar[r]& Y^1 \ar[r] & Z^1 \ar[r]& 0}$$
If $d_Y^0$ is monic, then by the Snake Lemma, one has $\mathrm{ker}~d_X^0=0$. Since $X \in \mathcal{E}$, $d_X^0$ is an isomorphism. Hence $\mathrm{ker}~d_Z^0=0$ by the Snake Lemma. Since $Z \in \mathcal{E}$, $d_Z^0$ is an isomorphism. Thus, $d_Y^0$ is an isomorphism, and hence $Y \in \mathcal{E}$.

\vskip5pt

We will prove that $(\mathcal{E}, \mathcal{S})$ is a Frobenius exact category. 

\vskip5pt

Denote by $D$ the contractible complex with $R\overset{1}{\longrightarrow}R$ in degree $0$ and $1$ and zero elsewhere. 
Clearly, $D \in \mathcal{E}$.
Note that for any complex $M \in C^b(R\text{-}\mathrm{Mod})$, one has $M \oplus D[1] \in \mathcal{E}$ since $d_{M \oplus D[1]}^0=(d_M^0,0)$ is not monic. This property is useful in the rest.

\vskip5pt

First we claim that the $\mathcal{S}$-projective objects in $\mathcal{E}$ are precisely the contractible complexes in $\mathcal{E}$. 
If $P$ is an $\mathcal{S}$-projective object in $\mathcal{E}$, then $\mathrm{Ext}^1_{dw}(P,X)=[P,X[1]]=0$ for any $X \in \mathcal{E}$. Let $X=P[-1]\oplus D[1] \in \mathcal{E}$. Then one has $0=[P,X[1]]=[P,P\oplus D[2]]=[P,P]$ since $D[2]$ is a contractible complex. Thus $\mathrm{Id}_P \sim 0$. 
Therefore $P$ is a contractible complex. Conversely, if $P$ is a contractible complex, then $\mathrm{Ext}^1_{dw}(P,X)=[P,X[1]]=0$ for any $X\in \mathcal{E}$, and hence $P$ is an $\mathcal{S}$-projective object in $\mathcal{E}$. Similarly, the $\mathcal{S}$-injective objects in $\mathcal{E}$ are precisely the contractible complexes in $\mathcal{E}$.

\vskip5pt

Next we show that $\mathcal{E}$ has enough $\mathcal{S}$-projective objects and enough $\mathcal{S}$-injective objects.
For any $X\in \mathcal{E}$, there is a degreewise split short exact sequence in $C^b(R\text{-}\mathrm{Mod})$
\[0\longrightarrow X \overset{\binom{0}{1}}{\longrightarrow} \mathrm{Cone}(\mathrm{Id}_X)\overset{(1,0)}{\longrightarrow} X[1]\longrightarrow 0\]
Taking the direct sum of the above short exact sequence and $D[1]\overset{1}{\longrightarrow}D[1]$, one has the degreewise split short exact sequence in $\mathcal{E}$
$$0\longrightarrow X \longrightarrow \mathrm{Cone}(\mathrm{Id}_X)\oplus D[1]\longrightarrow X[1]\oplus D[1]\longrightarrow 0$$ 
Since $\mathrm{Cone}(\mathrm{Id}_X)\oplus D[1]$ is a contractible complex, $\mathcal{E}$ has enough $\mathcal{S}$-projective objects. Similarly, one can show that $\mathcal{E}$ has enough $\mathcal{S}$-injective objects. Therefore $(\mathcal{E},\mathcal{S})$ is a Frobenius exact category.

\vskip5pt

By~\cite[Proposition 3.30]{NP}, the ideal quotient category
\[\mathcal{F}=\mathcal{E}/\mathrm{add}(D)\]
is an extriangulated category, which we denote by $(\mathcal{F},\mathbb{E},\mathfrak{s})$, and the extriangulated structure is induced from that of $\mathcal{E}$. 

\vskip5pt

Hence it is not difficult to see that $\mathcal{F}$ is a Frobenius extriangulated category and the projective objects in $\mathcal{F}$ are precisely the contractible complexes in $\mathcal{E}$.
By Theorem~\ref{thm_Frobenius_extri_cat}, $\mathcal{F}$ admits an exact weak classical model structure $(\mathrm{CoFib},\mathrm{Fib},\mathrm{Weq})$, where
\begin{equation*}
\begin{aligned}
\mathrm{CoFib}&=\{f\mid f\text{ is an }\mathbb{E}\text{-inflation}\}.\\
\mathrm{Fib}&=\{f\mid f\text{ is an }\mathbb{E}\text{-deflation}\}.\\
\mathrm{Weq}&=\{f\mid \underline{f}\text{ is an isomorphism in }\underline{\mathcal{F}}\}.
\end{aligned}
\end{equation*}

Next we prove that $(\mathrm{CoFib}, \mathrm{Fib}, \mathrm{Weq})$ is not a classical model structure (see Definition~\ref{defn_classical_model_structure}). 
We claim that $\mathrm{CoFib}$ is not closed under pushout. 
Denote by $S$ the stalk complex with $R$ concentrated in degree $0$.
One has the degreewise split short exact sequence in $C^b(R\text{-}\mathrm{Mod})$
\[0\longrightarrow S[-1]\longrightarrow D \longrightarrow S\longrightarrow 0\]
Taking the direct sums with $D[1]\overset{1}{\longrightarrow}D[1]\longrightarrow 0$ and $0\longrightarrow S[-1]\overset{1}{\longrightarrow}S[-1]$, one has the degreewise split short exact sequence in $\mathcal{E}$
$$0\longrightarrow D[1]\oplus S[-1]\longrightarrow D[1]\oplus D \oplus S[-1] \longrightarrow S\oplus S[-1]\longrightarrow 0$$
It induces an $\mathbb{E}$-triangle in $\mathcal{F}=\mathcal{E}/\mathrm{add}(D)$
$$D[1]\oplus S[-1]\overset{\left(\begin{smallmatrix} 1&0\\0&0 \end{smallmatrix}\right)}{\longrightarrow} D[1]\oplus S[-1] \overset{\left(\begin{smallmatrix} 0&0\\0&1 \end{smallmatrix}\right)}{\longrightarrow} S\oplus S[-1]\dashrightarrow$$
Hence the first row of the following commutative diagram in $\mathcal{F}=\mathcal{E}/\mathrm{add}(D)$ is an $\mathbb{E}$-inflation. 
$$
\xymatrix@R=0.6cm{D[1]\oplus S[-1]\ar[r]^{\left(\begin{smallmatrix}1&0\\0&0\end{smallmatrix}\right)}\ar[d]_{0}& D[1]\oplus S[-1]\ar[d]^{\left(\begin{smallmatrix}0&0\\0&1\end{smallmatrix}\right)} \\
D[1]\ar[r]^-{\binom{1}{0}}& D[1]\oplus S[-1]}$$
It is easy to see that the above is a pushout square in $\mathcal{F}$.
Since $S[-1]\notin \mathcal{E}$, the morphism $\binom{1}{0}:D[1]\longrightarrow D[1]\oplus S[-1]$ in $\mathcal{F}$ is not an $\mathbb{E}$-inflation. Hence $\mathrm{CoFib}=\{f\mid f\text{ is an }\mathbb{E}\text{-inflation}\}$ is not closed under pushout. Therefore $(\mathrm{CoFib}, \mathrm{Fib}, \mathrm{Weq})$ is not a classical model structure.

\vskip5pt

Actually the Frobenius extriangulated category $\mathcal{F}=\mathcal{E}/\mathrm{add}(D)$ is not weakly idempotent complete, since $\binom{1}{0}:D[1]\longrightarrow D[1]\oplus S[-1]$ is a section but not an $\mathbb{E}$-inflation.

\vskip5pt

Finally, we prove that $\underline{\mathcal{F}}\cong K^b(R\text{-}\mathrm{Mod})$ as triangulated categories.
By \cite[Corollary~4.15]{FMP}, one has an equivalence   $\underline{\mathcal{F}}\cong \underline{\mathcal{E}}$ of triangulated categories. 
Consider the embedding functor $\underline{\mathcal{E}}\hookrightarrow K^b(R\text{-}\mathrm{Mod})$. 
Note that for any complex $M \in K^b(R\text{-}\mathrm{Mod})$, one has $M \oplus D[1] \in \mathcal{E}$. Since $M \cong M \oplus D[1]$ in $K^b(R\text{-}\mathrm{Mod})$, the functor $\underline{\mathcal{E}}\hookrightarrow K^b(R\text{-}\mathrm{Mod})$ is dense. Thus, there is an equivalence $\underline{\mathcal{E}}\cong K^b(R\text{-}\mathrm{Mod})$ of triangulated categories. This completes the proof. 

\section*{\bf Disclosure Statement}

The authors state that there are no competing interests to declare.

\end{document}